\documentclass[11pt]{amsart}

\usepackage[margin=1.1in]{geometry}
\usepackage{amsmath,amssymb,amsthm,mathtools}
\usepackage{booktabs}
\usepackage{array}
\usepackage{enumitem}
\usepackage{alltt}
\usepackage{graphicx}
\usepackage[hidelinks,hypertexnames=false]{hyperref}
\hypersetup{pdftitle={The Erd\H{o}s Matching Conjecture for families with no three pairwise disjoint sets: all n for sufficiently large r}, pdfauthor={Daniel-Antoniu Bence-Muk}}

\newtheorem{theorem}{Theorem}[section]
\newtheorem{lemma}[theorem]{Lemma}
\newtheorem{proposition}[theorem]{Proposition}
\newtheorem{corollary}[theorem]{Corollary}
\newtheorem{fact}[theorem]{Fact}
\theoremstyle{definition}
\newtheorem{definition}[theorem]{Definition}
\theoremstyle{remark}
\newtheorem{remark}[theorem]{Remark}

\numberwithin{equation}{section}
\newcommand{\cA}{\mathcal{A}}
\newcommand{\cB}{\mathcal{B}}
\newcommand{\cD}{\mathcal{D}}
\newcommand{\cF}{\mathcal{F}}
\newcommand{\cL}{\mathcal{L}}
\newcommand{\cM}{\mathcal{M}}
\newcommand{\cQ}{\mathcal{Q}}
\newcommand{\cU}{\mathcal{U}}
\newcommand{\E}{\mathbb{E}}
\newcommand{\Prob}{\mathbb{P}}
\newcommand{\R}{\mathbb{R}}

\newcommand{\ind}{\mathbf{1}}
\newcommand{\Var}{\operatorname{Var}}
\newcommand{\Av}{\operatorname{Av}}
\newcommand{\st}{\operatorname{st}}
\newcommand{\Bin}{\operatorname{Bin}}
\newcommand{\hG}{\widehat G}
\newcommand{\hH}{\widehat H}
\newcommand{\hY}{\widehat Y}
\newcommand{\hPsi}{\widehat \Psi}
\newcommand{\tG}{\widetilde G}
\newcommand{\eh}{\tilde h}
\newcommand{\Dom}{\Delta}

\title[No three pairwise disjoint sets]{The Erd\H{o}s Matching Conjecture for families\\ with no three pairwise disjoint sets:\\ all $n$ for sufficiently large~$r$}

\author{Daniel-Antoniu Bence-Muk}
\email{bencemukdaniel@gmail.com}

\date{December 10, 2026}


\begin{document}

\begin{abstract}
Let $\cF$ be a family of $r$-element subsets of an $n$-element set with no three pairwise disjoint members. We prove that
$|\cF| \le \binom{n}{r} - \binom{n-2}{r}$ for every $r$ and every $n \ge 3r + 10\sqrt{r}$, and for every $n \ge 3r+1$ provided $r$ is sufficiently large; in both
cases equality holds only for the families of all $r$-sets meeting a fixed pair of points. Together with Kleitman's theorem for $n=3r$, this settles the
case of matching number two of the Erd\H{o}s Matching Conjecture for all sufficiently large $r$. The previous best range for general $r$ was $n \ge 5r-2$, due
to Frankl. We also prove the $p$-biased version on its full range: if $\cA$ is a family of non-empty subsets of a finite set with no three pairwise disjoint
members, then $\mu_p(\cA) \le 1-(1-p)^2$ for all $0<p\le 1/3$, with equality only for the analogous two-point families. This settles a case of a conjecture of
Cs\'oka on optimal stakes in simultaneous bets. The proofs are based on an induction over coordinates in which a shifted family is
described by the measures of its link and its deletion at the first coordinate; the inclusion between the two halves forced by shifting turns the influence
of the next coordinate into a supermartingale. The induction is closed by explicit polynomial potentials, and the near-extremal range is handled by a
spectral argument on the Johnson scheme together with a discrete induction on slices. The finitely many numerical inequalities on which the proofs rely
are verified in exact integer arithmetic; the proofs of the main theorems have in addition been formalised in the Lean~4 proof assistant.
\end{abstract}

\maketitle

\section{Introduction}\label{sec:intro}

\subsection{The problem}

For a family $\cF$ of sets, the \emph{matching number} $\nu(\cF)$ is the largest number of pairwise disjoint members of $\cF$. In 1965
Erd\H{o}s~\cite{Erdos1965} asked for the largest size of a family $\cF \subseteq \binom{[n]}{r}$ with $\nu(\cF) \le s$, and conjectured that for
$n \ge (s+1)r$
\begin{equation}\label{eq:EMC}
  |\cF| \le \max\left\{ \binom{(s+1)r-1}{r},\; \binom{n}{r} - \binom{n-s}{r} \right\}.
\end{equation}
Both bounds are attained: by all $r$-subsets of a fixed $((s+1)r-1)$-set, and by the \emph{$s$-star}, the family of all $r$-sets meeting a fixed $s$-set.
This is the \emph{Erd\H{o}s Matching Conjecture}. For $s = 1$ it is the Erd\H{o}s--Ko--Rado theorem~\cite{EKR1961}. Erd\H{o}s~\cite{Erdos1965} proved
\eqref{eq:EMC} for $n \ge n_0(r,s)$, and the range was improved to $n \ge 2r^3 s$ by Bollob\'as, Daykin and Erd\H{o}s~\cite{BDE1976}, to $n \ge 3r^2 s$ by
Huang, Loh and Sudakov~\cite{HLS2012}, and to $n \ge (2s+1)r - s$ by Frankl~\cite{Frankl2013}. Frankl and Kupavskii~\cite{FK2022} proved it for
$n \ge \frac53 sr - \frac23 s$ when $s$ is sufficiently large. Recent preprints prove~\eqref{eq:EMC} for $n \ge (r+1)s$ when $s \ge s_0(r)$~\cite{CLZ2026},
and for every fixed $r \ge 3$, all sufficiently large $s$ and all $n \ge (s+1)r$~\cite{CSW2026}; see also~\cite{KS2026} for a complementary regime.
These results require $s$ to be large and do not apply to $s = 2$. For $r \le 3$ the conjecture is known for all $n$: the case $r=2$ is due to Erd\H{o}s and
Gallai~\cite{EG1959} and the case $r=3$ to Frankl~\cite{Frankl2017}.

The first open case beyond the Erd\H{o}s--Ko--Rado theorem is $s = 2$: families with no three pairwise disjoint members. Here Kleitman~\cite{Kleitman1968}
proved \eqref{eq:EMC} for $n = 3r$, where the first term of the maximum is the larger one. For $n \ge 3r+1$ and $r \ge 2$ the second term is the larger one,
and the conjecture asserts that
\begin{equation}\label{eq:EMC2}
  \nu(\cF) \le 2 \implies |\cF| \le \binom{n}{r} - \binom{n-2}{r} \qquad (\cF \subseteq \tbinom{[n]}{r},\ n \ge 3r+1).
\end{equation}
For general $r$, the best range known so far was Frankl's $n \ge 5r - 2$. Recently, \eqref{eq:EMC2} was verified for $r \in \{4,5,6\}$ and all $n$ with the
help of a computer~\cite{BenceMuk2026r456}.

\subsection{Main results}

A \emph{$2$-star} in $\binom{[n]}{r}$ is a family $\{S \in \binom{[n]}{r} : S \cap \{u,v\} \ne \emptyset\}$ with $u \ne v$; it has
$\binom{n}{r} - \binom{n-2}{r}$ members and no three pairwise disjoint ones.

\begin{theorem}\label{thm:U1}
Let $r \ge 1$ and $n \ge 3r + 10\sqrt{r}$. Every family $\cF \subseteq \binom{[n]}{r}$ with $\nu(\cF) \le 2$ satisfies
$|\cF| \le \binom{n}{r} - \binom{n-2}{r}$. For $r \ge 2$, equality holds if and only if $\cF$ is a $2$-star.
\end{theorem}

For $r = 1$ the equality statement holds trivially: a family of singletons with $\nu(\cF) \le 2$ has at most two members, and two singletons form a
$2$-star.

\begin{theorem}\label{thm:U2}
There is an integer $r_0$ such that for all $r \ge r_0$ and $n \ge 3r+1$, every family $\cF \subseteq \binom{[n]}{r}$ with $\nu(\cF) \le 2$ satisfies
$|\cF| \le \binom{n}{r} - \binom{n-2}{r}$, with equality if and only if $\cF$ is a $2$-star.
\end{theorem}

The constants in the proof of Theorem~\ref{thm:U2} are computable in principle, so $r_0$ is effective (see the remark at the end of
Section~\ref{sec:U2}); but its value is astronomically large, and we make no attempt to compute it. For $n \le 3r-1$ the condition $\nu(\cF) \le 2$ is void, and for $n = 3r$ Kleitman's theorem applies. Hence:

\begin{corollary}\label{cor:EMC2}
The Erd\H{o}s Matching Conjecture holds for $s = 2$ and all $r \ge r_0$, for every $n$.
\end{corollary}

The range $n \ge 3r+1$ in Theorem~\ref{thm:U2} is best possible, since for $n = 3r$ and $r \ge 2$ the family $\binom{[3r-1]}{r}$ is larger than the $2$-star.

Theorems~\ref{thm:U1} and~\ref{thm:U2} are proved by way of the $p$-biased version of the problem. For $0 < p < 1$ let $\mu_p$ be the product measure on
$2^{[m]}$, $\mu_p(\cA) = \sum_{S \in \cA} p^{|S|}(1-p)^{m-|S|}$. A $2$-star in $2^{[m]}$ is a family $\{S \subseteq [m] : S \cap \{u,v\} \ne \emptyset\}$
with $u \ne v$; its measure is $1 - (1-p)^2$.

\begin{theorem}\label{thm:M}
Let $\cA \subseteq 2^{[m]}$ be a family of non-empty sets with $\nu(\cA) \le 2$, and let $0 < p \le 1/3$. Then
\[
  \mu_p(\cA) \le 1 - (1-p)^2,
\]
with equality if and only if $\cA$ is a $2$-star.
\end{theorem}

The range of $p$ is best possible: for $p > 1/3$ the family $\{S \subseteq [m] : |S| > m/3\}$ has no three pairwise disjoint members, and its measure tends
to $1$ as $m \to \infty$. By a standard limiting argument, Frankl's theorem implies the inequality of Theorem~\ref{thm:M} for $p < 1/5$; see~\cite{FMP2023}.

Theorem~\ref{thm:M} has two immediate consequences. Cs\'oka~\cite{Csoka2015} considered the following question: a gambler distributes a unit budget over
independent bets, each won with probability $p$; how large can the probability be that the total winnings reach $t$? Let
\[
  \pi(p,t) := \sup\Bigl\{ \Prob\Bigl(\sum_{i=1}^n c_i \xi_i \ge t\Bigr) : n \ge 1,\ c_i \ge 0,\ \sum_{i=1}^n c_i = 1 \Bigr\},
\]
where $\xi_1, \xi_2, \dots$ are independent Bernoulli$(p)$ variables. Fokkink, Meester and Pelekis~\cite{FMP2023} determined $\pi(p,1/2)$ for all
$p \le 1/2$ and, using Frankl's theorem, $\pi(p,t)$ for $1/3 < t \le 1/2$ and $p < 1/5$.

\begin{corollary}\label{cor:csoka}
For $0 < p \le 1/3$ and $1/3 < t \le 1/2$ we have $\pi(p,t) = 1-(1-p)^2$. For a finite stake vector the supremum is attained if and only if at least two
stakes are at least $t$. The upper bound also holds for countably many stakes $c_i \ge 0$ with $\sum_i c_i = 1$.
\end{corollary}

\begin{proof}
Let $c_1,\dots,c_n \ge 0$ with $\sum c_i = 1$, and put $\cA = \{S \subseteq [n] : \sum_{i \in S} c_i \ge t\}$. Since $t > 1/3$, $\cA$ has no three pairwise
disjoint members, and $\emptyset \notin \cA$. Theorem~\ref{thm:M} gives $\Prob(\sum c_i\xi_i \ge t) = \mu_p(\cA) \le 1 - (1-p)^2$. Equality holds if and only
if $\cA$ is a $2$-star $\{S : S \cap \{u,v\} \ne \emptyset\}$; then $\{u\}, \{v\} \in \cA$, that is, $c_u, c_v \ge t$. Conversely, if $c_u, c_v \ge t$ for
some $u \ne v$, then $\cA$ contains the $2$-star on $\{u,v\}$, and equality follows from the upper bound. Since $t \le 1/2$, the vector
$(\frac12, \frac12)$ attains the bound. For countably many stakes, choose $N$ with $\sum_{i > N} c_i < t - \frac13$. If $\sum_i c_i \xi_i \ge t$ then
$\sum_{i \le N} c_i \xi_i > \frac13 \ge \frac13 \sum_{i \le N} c_i$. The family $\{S \subseteq [N] : \sum_{i \in S} c_i > \frac13 \sum_{i \le N} c_i\}$
does not contain $\emptyset$ and has no three pairwise disjoint members, so by Theorem~\ref{thm:M} the last event has probability at most $1-(1-p)^2$.
\end{proof}

\begin{corollary}\label{cor:frac}
Let $\cA \subseteq 2^{[m]}$ have fractional matching number $\nu^*(\cA) < 3$, and let $0 < p \le 1/3$. Then $\mu_p(\cA) \le 1 - (1-p)^2$.
\end{corollary}

\begin{proof}
A family containing $\emptyset$ has unbounded fractional matching number, and $\nu(\cA) \le \nu^*(\cA) < 3$. Apply Theorem~\ref{thm:M}.
\end{proof}

\subsection{The method}

Shifting (Section~\ref{sec:prelim}) reduces all three theorems to families that are \emph{shifted}: replacing an element of a member by a smaller element
gives again a member. For the $p$-biased problem we may also assume that the family is an up-set. We work with $p = 1/3$ and write $\mu = \mu_{1/3}$; the
case $p < 1/3$ follows from the case $p = 1/3$ by the Bollob\'as--Thomason inequality.

\emph{The potential method.} Let $\cA \subseteq 2^{[m]}$ be an up-set with $\emptyset \notin \cA$ and $\nu(\cA) \le 2$, and split it at the point $1$ into its link
$\cA^1 = \{X \subseteq [2,m] : X \cup \{1\} \in \cA\}$ and its deletion $\cA^0 = \{X \subseteq [2,m] : X \in \cA\}$. The triple $(\cA,\cA,\cA)$ has no
pairwise disjoint members; neither have the triples $(\cA^0,\cA^0,\cA^0)$ and $(\cA^1,\cA^0,\cA^0)$. This suggests an induction on $m$ for triples of
families without pairwise disjoint members, controlled by a potential: a strictly increasing function $H: [0,1] \to [-2,1]$ with $H(0) = -2$ and $H(1) = 1$ such that
$H(\mu(\cL_1)) + H(\mu(\cL_2)) + H(\mu(\cL_3)) \le 0$ for all such triples. If such an $H$ exists with $H(5/9) = 0$, then $\mu(\cA) \le 5/9$. However, in our
numerical experiments no function of the measure alone satisfied the closure condition that such an induction requires; the obstruction comes from
fictitious splitting patterns that are small near the root and star-like at the leaves.

Shiftedness excludes these patterns. For a shifted up-set, splitting $\cA^1$ and $\cA^0$ at the point $2$ gives four families with
\[
  \cA^{11} \supseteq \cA^{10} \supseteq \cA^{01} \supseteq \cA^{00},
\]
where the middle inclusion is the shiftedness. In particular the influence $\mu(\cA^1) - \mu(\cA^0)$ of the first coordinate cannot increase on average
along the splitting. Accordingly we describe a family by its \emph{state} $(a,b) = (\mu(\cA^1), \mu(\cA^0))$ rather than by its measure $(a+2b)/3$, and
use a potential $\Psi(a,b) = H(Y(a,b))$, where $Y$ is the minimum of three affine functions and $H$ is the inverse of an explicit polynomial $G$ of
degree~$8$. The single numerical condition that makes the induction work is the closure inequality~(K) of Section~\ref{sec:potential}. It yields
$\mu(\cA) \le G(0) = 5/9$, and hence Theorem~\ref{thm:M}. The same induction works for functions $g: 2^{[m]} \to [0,1]$ in place of indicator
functions; this is essential for the uniform results.

\emph{The uniform problem.} Let $\cF \subseteq \binom{[n]}{r}$ be shifted with $\nu(\cF) \le 2$ and $|\cF| \ge \binom{n}{r} - \binom{n-2}{r}$, and let
$\cD$ be the set of members of $\cF$ that avoid the points $1$ and $2$. If $\cD = \emptyset$, then $\cF$ is the $2$-star on $\{1,2\}$; we show that
$\cD \ne \emptyset$ is impossible. A second potential $(\hG,\hY)$, with $\hG(0) < 5/9$, gives a stability theorem (Proposition~\ref{prop:stab}): a
shifted increasing function $g$ whose triple $(g,g,g)$ is dependent in the sense of the potential, and whose mean is close to $5/9$, is close to the
$2$-star. The Near-Star Lemma (Lemma~\ref{lem:nearstar}) shows that a family close to the $2$-star with $\cD \ne \emptyset$ is smaller than the $2$-star;
its proof bounds the variance of an averaging operator on the Johnson scheme by its second singular value, which is about $1/4$ near $n = 3r$, together
with a level-one inequality on the slice. When $n \ge 3r + 10\sqrt{r}$, the up-closure of $\cF$ has $\mu$-measure at least $5/9 - 1/1250$ by the
Kruskal--Katona theorem, and Theorem~\ref{thm:U1} follows. Close to $n = 3r$ the up-closure loses too much. Here we split the ground set into a short
front and a long remainder and prove a \emph{Slice End Lemma} (Lemma~\ref{lem:sliceend}), a version of the potential method for functions on slices
$\binom{[N]}{k}$ which removes the \emph{last} point at each step. This is where $n \ge 3r+1$ enters: three disjoint $r$-sets leave at least one point
uncovered. The lemma turns the uniform family into a function on the subsets of the front to which the stability theorem applies, and
Theorem~\ref{thm:U2} follows.

\subsection{Computer assistance}

The proofs depend on finitely many explicit inequalities: polynomial inequalities in one or two variables on explicit intervals, rectangles and
triangles; linear inequalities between the planes of the potentials; and finitely many inequalities between integers (sums of table entries and binomial
tails). Each polynomial inequality is verified by writing the polynomial in the Bernstein basis of the domain and checking that all coefficients are
non-negative, in exact integer arithmetic. The statements are collected as Facts in Sections~\ref{sec:potential}--\ref{sec:stability} and~\ref{sec:sliceend}, and the data in
Appendix~\ref{app:data}. In addition, Lemmas~\ref{lem:onestep} and~\ref{lem:rootbounds} rest on linear inequalities between planes, the proof of
Proposition~\ref{prop:E} on further polynomial and integer inequalities given by a certificate, and the proof of Lemma~\ref{lem:tails} on an integer
computation. All of these verifications have been carried out in the Lean~4 proof assistant~\cite{Lean4}, the large ones inside its kernel. Beyond this, Theorems~\ref{thm:U1}, \ref{thm:U2} and~\ref{thm:M}, Corollaries~\ref{cor:EMC2}, \ref{cor:csoka} and~\ref{cor:frac}, all
lemmas on which their proofs rely, the remark after the Slice End Lemma, and the reduction and the counterexample in Section~\ref{sec:remarks} have
been formalised in Lean~4 with Mathlib~\cite{mathlib}, from the definitions and following the structure of the arguments of this paper; see
Appendix~\ref{app:lean}. Not formalised are the effectivity of $r_0$ and a few side remarks: the optimality of the ranges of $p$ and $n$ (of which
only the comparison of binomial coefficients is formalised), the remark at the end of Section~\ref{sec:nearstar}, the extension of the potential
lemma to $s \ge 3$, and the remarks on earlier results. The paper itself is meant to be read without reference to the
formalisation.

\subsection{Organisation}

Section~\ref{sec:prelim} collects preliminaries. Section~\ref{sec:potential} sets up the potential method, and Section~\ref{sec:closure} proves the closure
inequality for the two potentials. Section~\ref{sec:thmM} proves Theorem~\ref{thm:M}. Sections~\ref{sec:stability}--\ref{sec:U1} prove the stability
theorem, the Near-Star Lemma and Theorem~\ref{thm:U1}. Section~\ref{sec:sliceend} proves the Slice End Lemma and Section~\ref{sec:U2} Theorem~\ref{thm:U2}.
Section~\ref{sec:remarks} contains concluding remarks.

\section{Preliminaries}\label{sec:prelim}

\subsection{Notation}

We write $[m] = \{1,\dots,m\}$ and $[i,j] = \{i, i+1, \dots, j\}$. For a finite set $X$, $2^X$ is its power set and $\binom{X}{k}$ the set of its
$k$-element subsets. Throughout, $\mu = \mu_{1/3}$, and for $g: 2^{[m]} \to \R$
\[
  \E g = \sum_{S \subseteq [m]} 3^{-|S|} (2/3)^{m - |S|}\, g(S)
\]
is the mean of $g$ with respect to $\mu$; for $m = 0$, $\E g = g(\emptyset)$. For $f: 2^{[N]} \to \R$ and $0 \le k \le N$,
\[
  \Av_k f = \binom{N}{k}^{-1} \sum_{Z \in \binom{[N]}{k}} f(Z)
\]
is the mean of $f$ over the $k$-subsets of $[N]$. We write $\Bin(N,q)$ for a binomial random variable. A function is \emph{increasing} if it is
non-decreasing.

\subsection{Shifting and up-closures}

For $1 \le i < j \le n$ and $X \subseteq [n]$ let $S_{ij}(X) = (X \setminus \{j\}) \cup \{i\}$ if $j \in X$ and $i \notin X$, and $S_{ij}(X) = X$
otherwise. For $\cF \subseteq 2^{[n]}$ the \emph{shift} $S_{ij}(\cF)$ replaces every $X \in \cF$ by $S_{ij}(X)$, unless $S_{ij}(X) \in \cF$ already. A family
is \emph{shifted} if $S_{ij}(\cF) = \cF$ for all $i < j$, that is, if $X \in \cF$, $j \in X$, $i \notin X$ and $i < j$ imply
$(X \setminus \{j\}) \cup \{i\} \in \cF$.

\begin{lemma}[see \cite{Frankl1987}]\label{lem:shift}
Let $\cF \subseteq 2^{[n]}$ and $i < j$. Then $S_{ij}(\cF)$ has the same number of members of each size as $\cF$, and $\nu(S_{ij}(\cF)) \le \nu(\cF)$.
If $S_{ij}(\cF) \ne \cF$, then $\sum_{X \in S_{ij}(\cF)} \sum_{x \in X} x < \sum_{X \in \cF} \sum_{x \in X} x$. Consequently, every family can be
transformed into a shifted family by finitely many shifts, without changing the number of members of each size and without increasing $\nu$.
\end{lemma}

The \emph{up-closure} of $\cF$ is $\cF^\uparrow = \{S : X \subseteq S \text{ for some } X \in \cF\}$. If $\cF$ is shifted, so is $\cF^\uparrow$. If
$\emptyset \notin \cF$ then $\emptyset \notin \cF^\uparrow$, and $\nu(\cF^\uparrow) = \nu(\cF)$ when $\emptyset \notin \cF$, since pairwise disjoint
members of $\cF^\uparrow$ contain pairwise disjoint, hence distinct, members of $\cF$.

A function $g: 2^{[m]} \to \R$ is \emph{shifted increasing} if $g(S) \le g(S \cup \{x\})$ for all $S$ and $x$, and
$g(S) \le g((S \setminus \{j\}) \cup \{i\})$ whenever $i < j$, $j \in S$ and $i \notin S$. The indicator function of a shifted up-set is shifted
increasing.

\begin{lemma}[Domination]\label{lem:dominate}
Let $g: 2^{[n]} \to \R$ be shifted increasing, and let $R, R' \subseteq [n]$ satisfy $|R \cap [x]| \le |R' \cap [x]|$ for every $x$. Then
$g(R) \le g(R')$.
\end{lemma}

\begin{proof}
Let $R = \{y_1 < \dots < y_k\}$ and let $z_1 < \dots < z_k$ be the $k$ smallest elements of $R'$ (note $|R'| \ge |R|$). Since
$|R' \cap [y_i]| \ge |R \cap [y_i]| \ge i$, we have $z_i \le y_i$ for all $i$. Put $Z = \{z_1, \dots, z_k\}$; then $g(Z) \le g(R')$ because $g$ is
increasing. We show $g(R) \le g(Z)$ by induction on $\sum_i (y_i - z_i)$. If $R \ne Z$, let $i$ be the least index with $y_i \ne z_i$, so $y_i > z_i$ and
$y_l = z_l < z_i$ for $l < i$. Then $z_i \notin R$, and the set $R_1 = (R \setminus \{y_i\}) \cup \{z_i\}$ has elements
$y_1 < \dots < y_{i-1} < z_i < y_{i+1} < \dots < y_k$, still dominating $Z$ elementwise, with a smaller sum. Since $g(R) \le g(R_1)$ by shiftedness, the
induction hypothesis gives $g(R) \le g(R_1) \le g(Z)$.
\end{proof}

\subsection{Splitting at the first point}

For $g: 2^{[m]} \to \R$ with $m \ge 1$ define its \emph{link} and \emph{deletion} at the point $1$ by
\[
  g^1(X) = g(X \cup \{1\}), \qquad g^0(X) = g(X) \qquad (X \subseteq [2,m]).
\]
We regard $g^1$ and $g^0$ as functions on $2^{[m-1]}$ by the order-preserving bijection $[2,m] \to [m-1]$. If $g$ is shifted increasing, so are $g^1$ and
$g^0$, and $g^0 \le g^1$. For a family $\cA$ we write $\cA^1$, $\cA^0$ for the families whose indicator functions are $(\ind_\cA)^1$, $(\ind_\cA)^0$.
Clearly
\begin{equation}\label{eq:Esplit}
  \E g = \tfrac13 \E g^1 + \tfrac23 \E g^0 .
\end{equation}
The \emph{state} of $g$ is $\st(g) = (\E g^1, \E g^0)$ if $m \ge 1$, and $\st(g) = (g(\emptyset), g(\emptyset))$ if $m = 0$. If $\st(g) = (a,b)$, then
$\E g = (a+2b)/3$ in both cases. Let
\[
  \Dom = \{(a,b) \in \R^2 : 0 \le b \le a \le 1\}.
\]

\begin{lemma}[The chain]\label{lem:chain}
Let $g: 2^{[m]} \to [0,1]$ be shifted increasing, $m \ge 1$, and let $(a^1,b^1) = \st(g^1)$ and $(a^0,b^0) = \st(g^0)$. Then
\[
  1 \ge a^1 \ge b^1 \ge a^0 \ge b^0 \ge 0 \qquad\text{and}\qquad \st(g) = \Bigl(\frac{a^1+2b^1}{3},\, \frac{a^0+2b^0}{3}\Bigr).
\]
In particular $\st(g) \in \Dom$ for every shifted increasing $g$.
\end{lemma}

\begin{proof}
The formula for $\st(g)$ is \eqref{eq:Esplit} applied to $g^1$ and $g^0$. If $m = 1$, then $a^1 = b^1 = g(\{1\})$ and $a^0 = b^0 = g(\emptyset)$, and the
chain holds because $g$ is increasing. If $m \ge 2$, then for a $\mu$-random $X \subseteq [3,m]$
\[
  a^1 = \E g(X \cup \{1,2\}),\quad b^1 = \E g(X \cup \{1\}),\quad a^0 = \E g(X \cup \{2\}),\quad b^0 = \E g(X).
\]
The inequalities $a^1 \ge b^1$ and $a^0 \ge b^0$ hold because $g$ is increasing, and $b^1 \ge a^0$ holds because $g(X \cup \{2\}) \le g(X \cup \{1\})$
by shiftedness.
\end{proof}

The inequality $b^1 \ge a^0$ is the only place where shiftedness enters the potential method. For a shifted up-set $\cA$ it says
$\cA^{10} \supseteq \cA^{01}$.

\subsection{Dependent triples}

Let $H: [0,1] \to [-2,1]$ be an increasing bijection; then $H(0) = -2$ and $H(1) = 1$.

\begin{definition}
Functions $g_1, g_2, g_3: 2^{[m]} \to [0,1]$ form an \emph{$H$-dependent triple} if
\[
  H(g_1(S_1)) + H(g_2(S_2)) + H(g_3(S_3)) \le 0 \qquad \text{for all pairwise disjoint } S_1, S_2, S_3 \subseteq [m].
\]
\end{definition}

\begin{lemma}\label{lem:dep}
\begin{enumerate}[label=(\alph*)]
\item Let $\cA_1, \cA_2, \cA_3 \subseteq 2^{[m]}$ be such that there are no pairwise disjoint $X_j \in \cA_j$. Then
$(\ind_{\cA_1}, \ind_{\cA_2}, \ind_{\cA_3})$ is $H$-dependent for every $H$. This applies to $\cA_1 = \cA_2 = \cA_3 = \cA$ if $\emptyset \notin \cA$ and
$\nu(\cA) \le 2$.
\item If $(g_1,g_2,g_3)$ is $H$-dependent on $2^{[m]}$, $m \ge 1$, then so are $(g_1^0, g_2^0, g_3^0)$ and the three triples obtained from it by replacing one
$g_j^0$ by $g_j^1$.
\item If $m = 0$ and $(g_1,g_2,g_3)$ is $H$-dependent, then $\sum_j H(g_j(\emptyset)) \le 0$.
\end{enumerate}
\end{lemma}

\begin{proof}
(a) For pairwise disjoint $S_j$ some $\ind_{\cA_j}(S_j)$ vanishes, so the sum is at most $-2+1+1 = 0$. If $\emptyset \notin \cA$, three pairwise disjoint
members of $\cA$ are distinct. (b) If $S_1, S_2, S_3 \subseteq [2,m]$ are pairwise disjoint, so are $S_1 \cup \{1\}, S_2, S_3$. (c) Take
$S_1 = S_2 = S_3 = \emptyset$.
\end{proof}

\subsection{Slices}

\begin{lemma}\label{lem:slice}
Let $f, f_1, f_2, f_3, u, v: 2^{[N]} \to \R$.
\begin{enumerate}[label=(\alph*)]
\item (Splitting.) For $1 \le k \le N$ and any point $x \in [N]$,
$\Av_k f = \frac{k}{N} \Av_{k-1} f^{x,1} + \bigl(1 - \frac{k}{N}\bigr) \Av_k f^{x,0}$, where $f^{x,1}(Z) = f(Z \cup \{x\})$ and $f^{x,0}(Z) = f(Z)$ for
$Z \subseteq [N] \setminus \{x\}$, and the averages on the right are over subsets of $[N] \setminus \{x\}$ (for $k = N$ the second term has weight $0$ and is omitted).
\item (Disjoint sets.) If $k_1 + k_2 + k_3 \le N$ and $f_1(Z_1) + f_2(Z_2) + f_3(Z_3) \le c$ for all pairwise disjoint $Z_j \in \binom{[N]}{k_j}$, then
$\Av_{k_1} f_1 + \Av_{k_2} f_2 + \Av_{k_3} f_3 \le c$.
\item (Comparison of levels.) If $j \le k \le N$ and $u(Y) \le v(Z)$ whenever $Y \subseteq Z$, $|Y| = j$, $|Z| = k$, then $\Av_j u \le \Av_k v$. The
same holds with all inequalities reversed.
\end{enumerate}
\end{lemma}

\begin{proof}
(a) A uniform $k$-subset contains $x$ with probability $k/N$, and conditionally on this event (or its complement) it is uniform. (b) A uniformly random
triple of pairwise disjoint sets of sizes $k_1, k_2, k_3$ has uniform marginals. (c) A uniformly random pair $Y \subseteq Z$ with $|Y| = j$, $|Z| = k$ has
uniform marginals.
\end{proof}

Part (c) applied to the indicator function of an up-set $\cU \subseteq 2^{[N]}$ gives \emph{local LYM}: the density
$|\cU \cap \binom{[N]}{j}| / \binom{N}{j}$ is increasing in $j$. Consequently
\begin{equation}\label{eq:LYMmeasure}
  \mu(\cU) \ge \frac{|\cU \cap \binom{[N]}{k}|}{\binom{N}{k}}\, \Prob\bigl(\Bin(N,\tfrac13) \ge k\bigr) \qquad (0 \le k \le N).
\end{equation}

We use the Kruskal--Katona theorem~\cite{Kruskal1963,Katona1968} in Lov\'asz's form~\cite[Ex.~13.31]{Lovasz1979}: if $\cB \subseteq \binom{[n]}{j}$,
$j \ge 1$, and $|\cB| = \binom{x}{j}$ with real $x \ge j$, then its shadow $\partial\cB = \{T : |T| = j-1,\ T \subseteq B \text{ for some } B \in \cB\}$ has
at least $\binom{x}{j-1}$ members.

\begin{lemma}\label{lem:KK}
Let $\cU \subseteq 2^{[n]}$ be an up-set, $1 \le r \le n$, and let $M \ge 0$ be an integer. If at most $\binom{M}{r}$ sets of size $r$ lie outside $\cU$, then for every
$j \ge r$ at most $\binom{M}{j}$ sets of size $j$ lie outside $\cU$.
\end{lemma}

\begin{proof}
Let $\cB_j$ be the set of $j$-sets outside $\cU$. Since $\cU$ is an up-set, $\partial \cB_{j} \subseteq \cB_{j-1}$. Suppose $|\cB_j| > \binom{M}{j}$ for some
$j > r$, and write $|\cB_j| = \binom{x}{j}$. Then $x > M$, so $|\cB_{j-1}| \ge |\partial\cB_j| \ge \binom{x}{j-1} > \binom{M}{j-1}$ (if $M < j-1$ the last
binomial coefficient vanishes and the inequality is trivial since $|\cB_j| > 0$ forces $\cB_{j-1} \ne \emptyset$). By induction we reach
$|\cB_r| > \binom{M}{r}$, a contradiction.
\end{proof}

\subsection{A moment bound on the slice}

\begin{lemma}\label{lem:mgf}
Let $c_1, \dots, c_N$ be reals with $\sum_i c_i = 0$ and $Q = \sum_i c_i^2$, let $0 \le k \le N$, and let $X$ be a uniformly random $k$-subset of $[N]$.
Then $\E \exp\bigl(t \sum_{i \in X} c_i\bigr) \le \exp(t^2 Q / 4)$ for every real $t$.
\end{lemma}

\begin{proof}
For $0 \le i < N$ let $m_i$ be the mean of $c_{i+1}, \dots, c_N$, so $m_0 = 0$ and $(N-i+1) m_{i-1} = c_i + (N-i) m_i$. Let $\ell = \sum_{j \in X} c_j$ and
$K_i = k - |X \cap [i]|$, and let $\mathcal{G}_i$ be the $\sigma$-algebra generated by $X \cap [i]$. Given $\mathcal{G}_i$, the set $X \cap [i+1,N]$ is a
uniform $K_i$-subset of $[i+1,N]$, so $\E[\ell \mid \mathcal{G}_i] = \sum_{j \in X \cap [i]} c_j + K_i m_i$ for $i < N$. For $1 \le i \le N-1$ the increment
$D_i = \E[\ell \mid \mathcal{G}_i] - \E[\ell \mid \mathcal{G}_{i-1}]$ equals
\[
  D_i = (c_i - m_i)\Bigl(\ind[i \in X] - \frac{K_{i-1}}{N-i+1}\Bigr),
\]
as one checks using $K_i = K_{i-1} - \ind[i \in X]$ and $m_i - m_{i-1} = (m_i - c_i)/(N-i+1)$. Moreover $\ell = \E[\ell \mid \mathcal{G}_{N-1}]$, because
$\ind[N \in X] = K_{N-1}$ is determined by $\mathcal{G}_{N-1}$, and $\E[\ell \mid \mathcal{G}_0] = k m_0 = 0$. Given $\mathcal{G}_{i-1}$, $D_i$ has mean
zero and takes two values whose difference is $|c_i - m_i|$, so Hoeffding's lemma~\cite{Hoeffding1963} gives
$\E[e^{t D_i} \mid \mathcal{G}_{i-1}] \le \exp(t^2 (c_i - m_i)^2/8)$. Hence $\log \E e^{t\ell} \le \frac{t^2}{8} \sum_{i=1}^{N-1} (c_i - m_i)^2$.

Let $T_i = \sum_{j > i} c_j^2 - (N-i) m_i^2$. A direct computation using $(N-i+1) m_{i-1} = c_i + (N-i) m_i$ gives
$T_{i-1} - T_i = \frac{N-i}{N-i+1} (c_i - m_i)^2$. Since $T_0 = Q$ and $T_{N-1} = 0$, summing over $i = 1, \dots, N-1$ yields
$\sum_{i=1}^{N-1} \frac{N-i}{N-i+1}(c_i - m_i)^2 = Q$, and as $\frac{N-i}{N-i+1} \ge \frac12$ we get $\sum_{i=1}^{N-1} (c_i - m_i)^2 \le 2Q$.
\end{proof}

\begin{corollary}\label{cor:segtail}
Let $0 \le k \le N$, $1 \le M \le N$, $\kappa \in \R$ and $\beta \ge 0$ with $k/N \ge \kappa + \beta$. A uniformly random $k$-subset $X$ of $[N]$ satisfies
$\Prob(|X \cap [M]| < \kappa M) \le e^{-\beta^2 M}$.
\end{corollary}

\begin{proof}
Apply Lemma~\ref{lem:mgf} to $c_i = \ind[i \le M] - M/N$, for which $Q = M(1 - M/N) \le M$ and $\sum_{i \in X} c_i = |X \cap [M]| - kM/N$. The event in
question implies $\sum_{i \in X} c_i \le -\beta M$, so by Markov's inequality its probability is at most $e^{-t\beta M + t^2 M/4}$ for $t \ge 0$. Take
$t = 2\beta$.
\end{proof}

\section{The potential method}\label{sec:potential}

\subsection{Potentials and the closure inequality}

\begin{definition}\label{def:potential}
A \emph{potential} is a pair $(G, Y)$ consisting of a continuous strictly increasing bijection $G: [-2,1] \to [0,1]$ and a function
$Y: \Dom \to [0,1]$ with $Y(z,z) \le z$ for $0 \le z \le 1$. We write $H = G^{-1}: [0,1] \to [-2,1]$ and
\[
  \Psi = H \circ Y : \Dom \to [-2,1].
\]
The potential has the \emph{closure property}~(K) if the following holds for all reals $a_j^1, b_j^1, a_j^0, b_j^0$ ($j = 1,2,3$) with
$1 \ge a_j^1 \ge b_j^1 \ge a_j^0 \ge b_j^0 \ge 0$: if
\begin{equation}\label{eq:Khyp}
  \sum_{j=1}^3 \Psi(a_j^0, b_j^0) \le 0 \qquad\text{and}\qquad \Psi(a_j^1, b_j^1) + \sum_{i \ne j} \Psi(a_i^0, b_i^0) \le 0 \quad (j = 1,2,3),
\end{equation}
then
\begin{equation}\label{eq:Kconc}
  \sum_{j=1}^3 \Psi\Bigl(\frac{a_j^1 + 2b_j^1}{3},\, \frac{a_j^0 + 2 b_j^0}{3}\Bigr) \le 0. \tag{K}
\end{equation}
\end{definition}

The point is that \eqref{eq:Kconc} is required only for chains $a^1 \ge b^1 \ge a^0 \ge b^0$, which by Lemma~\ref{lem:chain} are the only ones that occur
for shifted increasing functions.

\begin{theorem}[Potential lemma]\label{thm:potential}
Let $(G,Y)$ be a potential with the closure property~(K). If $g_1, g_2, g_3: 2^{[m]} \to [0,1]$ are shifted increasing and $(g_1,g_2,g_3)$ is
$H$-dependent, then
\[
  \Psi(\st(g_1)) + \Psi(\st(g_2)) + \Psi(\st(g_3)) \le 0.
\]
\end{theorem}

\begin{proof}
Induction on $m$. For $m = 0$ we have $\st(g_j) = (z_j, z_j)$ with $z_j = g_j(\emptyset)$, so $\Psi(\st(g_j)) = H(Y(z_j,z_j)) \le H(z_j)$, and
$\sum_j H(z_j) \le 0$ by Lemma~\ref{lem:dep}(c).

Let $m \ge 1$, and let $(a_j^1, b_j^1) = \st(g_j^1)$ and $(a_j^0, b_j^0) = \st(g_j^0)$. The functions $g_j^1, g_j^0$ are shifted increasing on
$2^{[m-1]}$. By Lemma~\ref{lem:dep}(b) the triple $(g_1^0, g_2^0, g_3^0)$ and the triples obtained by replacing one $g_j^0$ by $g_j^1$ are $H$-dependent,
so by the induction hypothesis the numbers $a_j^1, b_j^1, a_j^0, b_j^0$ satisfy~\eqref{eq:Khyp}. By Lemma~\ref{lem:chain} they form chains
$1 \ge a_j^1 \ge b_j^1 \ge a_j^0 \ge b_j^0 \ge 0$, and $\st(g_j) = ((a_j^1 + 2b_j^1)/3, (a_j^0 + 2b_j^0)/3)$. Now \eqref{eq:Kconc} is the claim.
\end{proof}

\begin{corollary}\label{cor:potential}
Let $(G,Y)$ be a potential with the closure property, and let $g: 2^{[m]} \to [0,1]$ be shifted increasing with $(g,g,g)$ $H$-dependent. Then
$Y(\st(g)) \le G(0)$.
\end{corollary}

\begin{proof}
Theorem~\ref{thm:potential} gives $3\Psi(\st(g)) \le 0$, that is, $H(Y(\st(g))) \le 0$.
\end{proof}

\subsection{The two potentials}

Both potentials have the form $Y = \min(Y_0, Y_1, Y_2)$ with three affine functions $Y_i$, and $G$ is a polynomial. The plane $Y_0$ is the measure
$(a+2b)/3$, possibly reduced by a multiple of the influence $a - b$. The planes $Y_1$ and $Y_2$ are smaller than $Y_0$ only on thin strips
along the edge $b = 0$ of $\Dom$ (see the proof of Lemma~\ref{lem:root}), which contain the states $(1,0)$ and $(1/3, 0)$ of the families
$\{S : 1 \in S\}$ and $\{S : \{1,2\} \subseteq S\}$; their purpose is to make the potential of such families smaller than a function of the measure
alone would allow.

\emph{The main potential} $(G,Y)$. Put $x = s + 2$ and
\begin{align}
  9 \cdot 10^6\, G(s) ={}& 269394\,x + 466349\,x^2 + 179541\,x^3 - 457488\,x^4 + 1029078\,x^5 \notag\\
  & - 642420\,x^6 + 157851\,x^7 - 13833\,x^8, \label{eq:G}\\[2pt]
  Y_0(a,b) ={}& \tfrac13 a + \tfrac23 b, \notag\\
  Y_1(a,b) ={}& G(-\tfrac12) - 0.2437\,(1-a) + 1.1333\, b, \qquad G(-\tfrac12) = \tfrac{73466241}{256000000}, \notag\\
  Y_2(a,b) ={}& 0.00532 + 0.3135\, a + 0.9543\, b. \notag
\end{align}

\emph{The gapped potential} $(\hG, \hY)$. Put $x = s+2$, $w = 0.0101$ and
\begin{align}
  3 \cdot 10^6\, \hG(s) ={}& 71188\,x + 117679\,x^2 + 186735\,x^3 - 317583\,x^4 + 459124\,x^5 \notag\\
  & - 258681\,x^6 + 61360\,x^7 - 5300\,x^8, \label{eq:hG}\\[2pt]
  \hY_0(a,b) ={}& \tfrac13 a + \tfrac23 b - w\,(a-b), \notag\\
  \hY_1(a,b) ={}& 0.0349 + 0.247\, a + 1.1436\, b, \notag\\
  \hY_2(a,b) ={}& 0.003 + 0.31\, a + 0.951\, b. \notag
\end{align}

\begin{fact}\label{fact:G}
The derivatives $G'$ and $\hG'$ are positive on $[-2,1]$. Moreover $G(-2) = \hG(-2) = 0$, $G(1) = \hG(1) = 1$, $G(0) = 5/9$ and
$\hG(0) = 414827/750000 = 0.55310\ldots$.
\end{fact}

The values are direct evaluations; positivity of the derivatives is checked by Bernstein coefficients (Section~\ref{sec:verify}). On $\Dom$ all six planes
are non-negative and $Y_0 \le 1$, $\hY_0 \le 1$, while $Y(z,z) \le Y_0(z,z) = z$ and $\hY(z,z) \le \hY_0(z,z) = z$. Hence $(G,Y)$ and $(\hG,\hY)$ are
potentials. We write $H$, $\Psi$ and $\hH$, $\hPsi$ for the corresponding inverses and potentials.

\begin{theorem}\label{thm:K}
Both $(G,Y)$ and $(\hG,\hY)$ have the closure property~(K).
\end{theorem}

The proof occupies Section~\ref{sec:closure}. We note two simple facts about the planes that will be used later.

\begin{lemma}\label{lem:root}
Let $(a,b) \in \Dom$. If $Y(a,b) \le 5/9$, then $(a+2b)/3 \le 5/9$. If $(a+2b)/3 = 5/9$, then $Y(a,b) = 5/9$.
\end{lemma}

\begin{proof}
If $Y = Y_0$ there is nothing to prove. If $Y = Y_1 \le Y_0$, then
$(1.1333 - \frac23)\, b \le (\frac13 - 0.2437)\, a - (G(-\frac12) - 0.2437) < 0.09 - 0.04$, so $b < 0.11$ and $(a+2b)/3 < 0.41 < 5/9$. If
$Y = Y_2 \le Y_0$, then $(0.9543 - \frac23)\, b + 0.00532 \le (\frac13 - 0.3135)\, a < 0.02$, so $b < 0.07$ and again $(a+2b)/3 < 5/9$. For the second
statement, the same computations show that $Y_1 < Y_0$ or $Y_2 < Y_0$ force $(a+2b)/3 < 5/9$.
\end{proof}

\section{Proof of the closure property}\label{sec:closure}

In this section we prove Theorem~\ref{thm:K}. The argument is the same for both potentials; only the numerical data differ. We write it for $(G,Y)$
and indicate the data for $(\hG,\hY)$ in brackets.

\subsection{Reduction to one slot}

Let $1 \ge a_j^1 \ge b_j^1 \ge a_j^0 \ge b_j^0 \ge 0$ ($j = 1,2,3$) satisfy~\eqref{eq:Khyp}. Put
\[
  s_j = \Psi(a_j^0, b_j^0), \qquad r = -(s_1 + s_2 + s_3) \ge 0, \qquad u_j = \min(1, s_j + r).
\]
Since $\Psi \le 1$ and $\Psi(a_j^1, b_j^1) \le -\sum_{i \ne j} s_i = s_j + r$, we have $\Psi(a_j^1,b_j^1) \le u_j$; in terms of $Y$,
\begin{equation}\label{eq:slotdata}
  Y(a_j^1, b_j^1) \le G(u_j), \qquad Y(a_j^0, b_j^0) = G(s_j), \qquad -2 \le s_j \le u_j \le 1.
\end{equation}
Let $y_j = Y\bigl((a_j^1 + 2b_j^1)/3, (a_j^0 + 2b_j^0)/3\bigr)$ be the value of $Y$ at the $j$-th parent. To prove~\eqref{eq:Kconc} it suffices to find
$t_1, t_2, t_3 \in [-2,1]$ with
\begin{equation}\label{eq:goal}
  y_j \le G(t_j) \quad (j = 1,2,3) \qquad\text{and}\qquad t_1 + t_2 + t_3 \le 0,
\end{equation}
because then $\Psi(\text{parent}_j) = H(y_j) \le t_j$. Each $y_j$ depends only on the $j$-th chain, and the three chains are coupled only through $r$. We
first bound $y_j$ in terms of $u_j$ and $s_j$.

\emph{Kinds.} For $(a,b) \in \Dom$ let $\kappa(a,b) \in \{0,1,2\}$ be an index with $Y(a,b) = Y_{\kappa}(a,b) \le Y_0(a,b)$ (take $\kappa = 0$ if
$Y = Y_0$). The \emph{kind} of a chain $1 \ge a^1 \ge b^1 \ge a^0 \ge b^0 \ge 0$ is the pair $(\kappa(a^1,b^1), \kappa(a^0,b^0))$.

\begin{lemma}[One-step bounds]\label{lem:onestep}
Let $1 \ge a^1 \ge b^1 \ge a^0 \ge b^0 \ge 0$, let $u_1, u_0 \in [-2,1]$ with $Y(a^1,b^1) \le G(u_1)$ and $Y(a^0,b^0) \le G(u_0)$, and let
$y = Y((a^1+2b^1)/3, (a^0+2b^0)/3)$. Then the kind of the chain is one of
\[
  \kappa_0 = (0,0),\quad \kappa_1 = (0,1),\quad \kappa_2 = (0,2),\quad \kappa_3 = (1,0),\quad \kappa_4 = (2,0),
\]
and
\begin{equation}\label{eq:bound}
  y \le \alpha\, G(u_1) + \beta\, G(u_0) + \gamma
\end{equation}
for every triple $(\alpha,\beta,\gamma)$ in the list $\cB_i$ of the kind $\kappa_i$ given in Table~\ref{tab:bounds} [Table~\ref{tab:hbounds}].
\end{lemma}

\begin{proof}
Let $(\kappa^1, \kappa^0)$ be the kind. At a state $(a,b) \in \Dom$ the condition $Y_1 \le Y_0$ reads
$(1.1333 - \frac23)\, b + (G(-\frac12) - 0.2437) \le (\frac13 - 0.2437)\, a$; as $G(-\frac12) - 0.2437 > 0.0432$ and $\frac13 - 0.2437 < 0.0897$, it
forces $a > 0.48$ (put $b \ge 0$) and $b < 0.11$ (put $a \le 1$). Similarly $Y_2 \le Y_0$ reads $(0.9543 - \frac23)\, b + 0.00532 \le
(\frac13 - 0.3135)\, a$, and as $\frac13 - 0.3135 < 0.0199$ it forces $a > 0.26$ and $b < 0.07$. [For $\hY$ the same computation applies:
$\hY_1 \le \hY_0$ reads $(1.1436 - \frac23 - w)\, b + 0.0349 \le (\frac13 - w - 0.247)\, a$, which forces $b < 0.09$ and $a > 0.45$; and
$\hY_2 \le \hY_0$ reads $(0.951 - \frac23 - w)\, b + 0.003 \le (\frac13 - w - 0.31)\, a$, which forces $b < 0.04$ and $a > 0.22$.] If both $\kappa^1$ and $\kappa^0$ were non-zero, then $a^0 > 0.22 > b^1$, contradicting the chain. So the kind is one of the five
listed.

Each entry of Table~\ref{tab:bounds} is a quadruple $(i, \alpha, \beta, \gamma)$ with $\alpha, \beta \ge 0$, and it asserts that
\begin{equation}\label{eq:affine}
  Y_i\Bigl(\frac{a^1+2b^1}{3}, \frac{a^0+2b^0}{3}\Bigr) \le \alpha\, Y_{\kappa^1}(a^1,b^1) + \beta\, Y_{\kappa^0}(a^0,b^0) + \gamma
\end{equation}
for all $(a^1, b^1, a^0, b^0)$ in the polytope $P$ defined by the chain inequalities together with $Y_{\kappa^1}(a^1,b^1) \le Y_0(a^1,b^1)$ (if
$\kappa^1 \ne 0$) and $Y_{\kappa^0}(a^0,b^0) \le Y_0(a^0,b^0)$ (if $\kappa^0 \ne 0$). Given~\eqref{eq:affine}, the bound~\eqref{eq:bound} follows from
$y \le Y_i(\text{parent})$, $Y_{\kappa^1}(a^1,b^1) = Y(a^1,b^1) \le G(u_1)$, $Y_{\kappa^0}(a^0,b^0) = Y(a^0,b^0) \le G(u_0)$ and
$\alpha, \beta \ge 0$. Both sides of~\eqref{eq:affine} are affine functions of $(a^1,b^1,a^0,b^0)$, so it suffices to verify~\eqref{eq:affine} at the
vertices of $P$. For each of the five kinds, $P$ is a $4$-simplex with five explicit rational vertices; for $\kappa_0$ they are $0$, $e_1$, $e_1+e_2$,
$e_1+e_2+e_3$, $e_1+e_2+e_3+e_4$. The verification is a finite computation in rational arithmetic.
\end{proof}

For the plain kind $\kappa_0$ the bounds are transparent. For $(G,Y)$, both children satisfy $Y = Y_0$, i.e. their measures are at most $G(u_1)$ and
$G(u_0)$, and we get, for example, $y \le Y_0(\text{parent}) \le \frac13 G(u_1) + \frac23 G(u_0)$.
For $(\hG,\hY)$ the influence term causes no loss either: the influence of the parent satisfies
\[
  \frac{a^1 + 2b^1}{3} - \frac{a^0 + 2b^0}{3} = \frac{(a^1 - b^1) + 2(a^0 - b^0)}{3} + (b^1 - a^0) \ge \frac{(a^1 - b^1) + 2(a^0 - b^0)}{3},
\]
so $\hY_0(\text{parent}) \le \frac13 \hY_0(a^1,b^1) + \frac23 \hY_0(a^0,b^0)$. Here again only the inequality $b^1 \ge a^0$ is used.

We say that a real $y$ \emph{satisfies the slot condition} for $(u_1,u_0)$, and write $y \in \mathrm{Slot}(u_1,u_0)$, if \eqref{eq:bound} holds for all
$(\alpha,\beta,\gamma)$ of at least one of the five lists $\cB_0, \dots, \cB_4$. By Lemma~\ref{lem:onestep} and~\eqref{eq:slotdata},
\begin{equation}\label{eq:yslot}
  y_j \in \mathrm{Slot}(u_j, s_j) \qquad (j = 1,2,3).
\end{equation}
The rest of the proof uses only~\eqref{eq:yslot} and $s_1 + s_2 + s_3 = -r$. We distinguish small steps $r \le 1/2$ and large steps $r > 1/2$.

\subsection{Small steps}

The first list $\cB_0$ contains the triple $(\frac13, \frac23, 0)$; this is the bound for plain children. The next lemma shows that for small steps the
special kinds are not better than plain children.

\begin{fact}\label{fact:seg}
For each $i \in \{1,2,3,4\}$, the triple $(\alpha_i, \beta_i, \gamma_i) \in \cB_i$ marked in Table~\ref{tab:bounds} [Table~\ref{tab:hbounds}] satisfies
$\alpha_i \ge \frac13$ and
\[
  \bigl(\tfrac13 - \alpha_i\bigr)\, G\bigl(\min(1, u + \tfrac12)\bigr) + \bigl(\tfrac23 - \beta_i\bigr)\, G(u) - \gamma_i \ge 0 \qquad (-2 \le u \le 1).
\]
\end{fact}

\begin{lemma}\label{lem:slotsmall}
Let $-2 \le u_0 \le u_1 \le 1$ with $u_1 \le u_0 + \frac12$. If $y \in \mathrm{Slot}(u_1,u_0)$, then $3y \le G(u_1) + 2G(u_0)$.
\end{lemma}

\begin{proof}
If $y$ satisfies the bounds of $\cB_0$, this is the bound $(\frac13,\frac23,0)$. Otherwise $y$ satisfies the marked bound of some $\cB_i$, $i \ge 1$, and
since $\alpha_i \ge \frac13$ and $u_1 \le \min(1, u_0 + \frac12)$,
\[
  y \le \tfrac13 G(u_1) + \tfrac23 G(u_0) + \Bigl[(\alpha_i - \tfrac13) G\bigl(\min(1,u_0 + \tfrac12)\bigr) + (\beta_i - \tfrac23) G(u_0) + \gamma_i\Bigr],
\]
and the bracket is non-positive by Fact~\ref{fact:seg}.
\end{proof}

For $0 \le r \le \frac12$ let $\lambda(r) = 1 - k(r)\, r^2$, where $k(r) = \frac{77}{400}$ for $r \le \frac14$ and $k(r) = \frac{19}{100}$ for $r > \frac14$
[for $\hG$: $k(r) = 0.1961$ and $0.1937$].

\begin{fact}\label{fact:small}
For $0 \le r \le \frac12$ and $-2 \le s \le 1 - r$,
\[
  G(s + r) + 2G(s) \le 3\, G\bigl(\lambda(r)\,(s + r/3)\bigr).
\]
\end{fact}

For $r = 0$ both sides agree, and the content of Fact~\ref{fact:small} is the second-order behaviour in $r$: the first-order terms cancel because the
weights $\frac13, \frac23$ match the slopes $1, 0$ of $s+r$ and $s$ with respect to $r$, and the factor $\lambda(r) < 1$ is paid for by the curvature of
$G$.

\begin{lemma}\label{lem:lammono}
For $0 \le s \le 1$, the function $r \mapsto \lambda(r)(s + r/3)$ is increasing on $[0, \frac12]$.
\end{lemma}

\begin{proof}
On each of the intervals $[0,\frac14]$ and $(\frac14, \frac12]$ the derivative is
$\frac13 (1 - k r^2) - 2kr(s + \frac r3) \ge \frac13(1 - \frac{0.2}{4}) - 0.2\,(1 + \frac16) > 0$, and at $r = \frac14$ the function jumps upwards
because $k$ decreases.
\end{proof}

\begin{proposition}\label{prop:small}
If $r \le \frac12$, then $t_j = \min\bigl(1, \lambda(r)(s_j + r/3)\bigr)$ satisfies~\eqref{eq:goal}.
\end{proposition}

\begin{proof}
First $t_1 + t_2 + t_3 \le \lambda(r)(s_1 + s_2 + s_3 + r) = 0$. Next $t_j \ge -2$, because $0 < \lambda(r) \le 1$ and $s_j + r/3 \ge -2$. Fix $j$. If
$t_j = 1$, then $y_j \le 1 = G(t_j)$. Otherwise $t_j = \lambda(r)(s_j + r/3) < 1$. Since $s_j \le u_j \le \min(1, s_j + \frac12)$,
Lemma~\ref{lem:slotsmall} and~\eqref{eq:yslot} give $3y_j \le G(u_j) + 2G(s_j)$. If $s_j + r \le 1$, then $u_j = s_j + r$ and Fact~\ref{fact:small} gives
$y_j \le G(t_j)$. If $s_j + r > 1$, put $r' = 1 - s_j \in [0, r)$; then $s_j \ge \frac12$ and $u_j = 1 = s_j + r'$. By Lemma~\ref{lem:lammono},
$\lambda(r')(s_j + r'/3) \le t_j < 1$, so Fact~\ref{fact:small} for $r'$ and the monotonicity of $G$ on $[-2,1]$ give
$3y_j \le 3G(\lambda(r')(s_j + r'/3)) \le 3G(t_j)$.
\end{proof}

\subsection{Large steps}

For large steps we use a table. In the coordinates
\[
  X = 8(s+2) \in [0,24], \qquad U = 8(u + 2),
\]
the certificate consists of integers $T_{a,k} \in [0, 3 \cdot 2^{18}]$ for integers $0 \le a \le 24$ and $\min(a+4, 24) \le k \le 24$; they are
listed in Appendix~\ref{app:data}. We extend them by $T_{a,k} = T_{a,24}$ for $k > 24$. Let $\mathcal{T}$ be the triangulation of the region
$\{(X,U) : 0 \le X \le 24,\ U \ge X + 4\}$ into the triangles
\[
  \{(a,k), (a,k+1), (a+1,k+1)\} \ \ (k \ge a+4) \qquad\text{and}\qquad \{(a,k), (a+1,k), (a+1,k+1)\} \ \ (k \ge a+5),
\]
and let $\Phi(X,U)$ be the piecewise linear interpolation of $T$ on $\mathcal{T}$. Note that every point with $U - X > 4$ and $0 \le X \le 24$ lies in
$\mathcal{T}$, and that for $U \ge 24$ the value $\Phi(X,U)$ is the linear interpolation in $X$ of $T_{a,24}$ and $T_{a+1,24}$, $a \le X \le a+1$. Define
\[
  \varphi_T(s,u) = 2^{-18}\, \Phi\bigl(8(s+2), 8(u+2)\bigr) - 2 \in [-2,1].
\]

\begin{fact}\label{fact:cells}
Let $(s,u)$ with $-2 \le s \le 1$ and $u > s + \frac12$, and let $\bar u = \min(1,u)$. If $y \in \mathrm{Slot}(\bar u, s)$, then
$y \le G(\varphi_T(s,u))$.
\end{fact}

\begin{fact}\label{fact:sums}
\begin{enumerate}[label=(\roman*)]
\item For all integers $0 \le a,b,c \le 24$ with $a + b + c \le 44$:
$T_{a,48-b-c} + T_{b,48-a-c} + T_{c,48-a-b} \le 6 \cdot 2^{18}$.
\item For all integers $0 \le a,b,c \le 23$ with $a+b+c \le 42$:
$\sum_{(x,y,z)} \bigl(T_{x,47-y-z} + T_{x+1,47-y-z}\bigr) \le 12 \cdot 2^{18}$, where $(x,y,z)$ runs over the three cyclic rotations of $(a,b,c)$.
\end{enumerate}
\end{fact}

Fact~\ref{fact:cells} is a statement about each triangle of $\mathcal{T}$ (and, for $U \ge 24$, about the segments from $(a,24)$ to $(a+1,24)$). On a
triangle $\Delta$, the functions $s$, $\bar u$ and $\varphi_T$ are affine, and $y \in \mathrm{Slot}(\bar u,s)$ means that one of the five lists is satisfied.
For each triangle and each of the five lists the certificate names one bound $(\alpha,\beta,\gamma)$ of the list, or a subdivision of $\Delta$ into two or
three triangles with one bound for each, such that
\begin{equation}\label{eq:cellpoly}
  G(\varphi_T) - \alpha\, G(\bar u) - \beta\, G(s) - \gamma \ge 0
\end{equation}
on the triangle. This is a polynomial inequality of degree $8$ in barycentric coordinates.

\begin{proposition}\label{prop:large}
If $r > \frac12$, then $t_j = \varphi_T(s_j, s_j + r)$ satisfies~\eqref{eq:goal}.
\end{proposition}

\begin{proof}
Since $u_j = \min(1, s_j + r)$ and $s_j + r > s_j + \frac12$, Fact~\ref{fact:cells} and~\eqref{eq:yslot} give $y_j \le G(t_j)$. It remains to show
$\sum_j \varphi_T(s_j, s_j + r) \le 0$. Put $X_j = 8(s_j + 2) \in [0,24]$. Then $8(s_j + r + 2) = 48 - X_k - X_l$ for $\{j,k,l\} = \{1,2,3\}$, and the
condition $r > \frac12$ reads $X_1 + X_2 + X_3 < 44$. Thus we must show that
\[
  \mathcal{S}(X_1,X_2,X_3) = \Phi(X_1, 48 - X_2 - X_3) + \Phi(X_2, 48 - X_1 - X_3) + \Phi(X_3, 48 - X_1 - X_2) \le 6 \cdot 2^{18}
\]
on $R = \{X \in [0,24]^3 : X_1 + X_2 + X_3 < 44\}$.

Consider a unit cube $(a,b,c) + [0,1]^3$ with integers $0 \le a,b,c \le 23$, write $X = (a,b,c) + (f_1,f_2,f_3)$, and put $\Sigma = f_1 + f_2 + f_3$. The
first term of $\mathcal S$ is $\Phi$ at the point $(a + f_1,\, k + 2 - f_2 - f_3)$ with $k = 46 - b - c$. If $f_2 + f_3 \le 1$, this point lies in the
square $[a,a+1] \times [k+1,k+2]$ with fractional coordinates $(f_1, 1 - f_2 - f_3)$, and it lies in the upper or lower triangle of the square
according as $1 - \Sigma \ge 0$ or $\le 0$. If $f_2 + f_3 \ge 1$, it lies in $[a,a+1] \times [k,k+1]$ with fractional coordinates $(f_1, 2 - f_2 - f_3)$,
in the upper or lower triangle according as $2 - \Sigma \ge 0$ or $\le 0$. Hence the first term is affine in $f$ on each region into which the cube is
cut by the planes $\Sigma = 1$, $\Sigma = 2$ and $f_2 + f_3 = 1$; similarly for the other two terms with the planes $f_1 + f_3 = 1$ and $f_1 + f_2 = 1$.
The planes $\Sigma = 1$ and $\Sigma = 2$ cut the cube into the tetrahedra $\{\Sigma \le 1\}$ and $\{\Sigma \ge 2\}$ and the octahedron
$\{1 \le \Sigma \le 2\}$. The planes $f_i + f_j = 1$ do not meet the interiors of the two tetrahedra, and each of them meets the octahedron in a square
through four of its vertices and its centre $(\frac12,\frac12,\frac12)$; together they cut the octahedron into eight tetrahedra, each spanned by the
centre and a face of the octahedron. On each of these ten tetrahedra $\mathcal S$ is affine, so its maximum over the tetrahedron is attained at a vertex,
that is, at a vertex of the cube or at its centre.

The region $R$ meets the cube only if $a + b + c \le 43$, and since $X_1 + X_2 + X_3 = a + b + c + \Sigma$, the intersection consists of whole tetrahedra
of our subdivision (up to boundary points): all ten if $a + b + c \le 41$, the corner $\{\Sigma \le 1\}$ and the octahedron if $a+b+c = 42$, and the
corner $\{\Sigma \le 1\}$ if $a+b+c = 43$. The vertices of these tetrahedra are integer points with coordinate sum at most $44$, where
$\mathcal S \le 6\cdot 2^{18}$ by Fact~\ref{fact:sums}(i), and centres of cubes with $a + b + c \le 42$. At such a centre each argument
$(a + \frac12, 47 - b - c)$ of $\Phi$ is the midpoint of the edge from $(a, 47-b-c)$ to $(a+1, 47-b-c)$ of $\mathcal{T}$, so $2\mathcal S$ is the sum in
Fact~\ref{fact:sums}(ii), and $\mathcal S \le 6 \cdot 2^{18}$ again. As $\Phi$ is continuous, $\mathcal S \le 6 \cdot 2^{18}$ on $R$.
\end{proof}

\begin{proof}[Proof of Theorem~\ref{thm:K}]
By Propositions~\ref{prop:small} and~\ref{prop:large}, numbers $t_j$ with~\eqref{eq:goal} exist in all cases.
\end{proof}

\subsection{Verification of the Facts}\label{sec:verify}

Every Fact in this paper is an evaluation of an explicit polynomial at a rational point, a polynomial identity, an inequality between explicit
rationals, or the non-negativity of an explicit polynomial on an explicit interval, rectangle or triangle; only the last kind requires a substantial
computation. Polynomial inequalities are verified with Bernstein's criterion~\cite{Farouki2012}: a polynomial of degree at most $d$ on a
triangle with vertices $v_1, v_2, v_3$ is written as a homogeneous form of degree $d$ in the barycentric coordinates $(\lambda_1,\lambda_2,\lambda_3)$, and
if all its coefficients are non-negative, the polynomial is non-negative on the triangle. On a rectangle one uses the tensor product of two such
representations, and on an interval the binary version. In each case the polynomial is built from the polynomials $G$, $\hG$, $\tG$ and their derivatives,
composed with polynomials in the barycentric coordinates with rational coefficients (affine in Facts~\ref{fact:seg} and~\ref{fact:cells}, of degree
three in Fact~\ref{fact:small}), and from further explicit polynomials with rational coefficients (for instance affine slack terms). After clearing
denominators all coefficients are integers and the check is exact. Where necessary, the domain is first subdivided; the subdivisions
are part of the certificate.

For the main potential the computation comprises: the positivity of $G'$; ten one-variable checks for Fact~\ref{fact:seg} (the cases $u \le \frac12$
and $u \ge \frac12$ of the marked bounds, partly on subintervals); thirteen rectangles in the variables $(s, r)$ or $(s + r, r)$ for Fact~\ref{fact:small};
the $400$ triangles of $\mathcal{T}$ with $k \le 23$ and the $24$ segments at $U = 24$, each for the five lists, for Fact~\ref{fact:cells}; the
integer inequalities of Fact~\ref{fact:sums}; and, for the equality case, four one-variable checks for Fact~\ref{fact:diag}. The gapped potential requires
the analogous checks with its own data (with twelve rectangles for Fact~\ref{fact:small}), and in addition the one-variable checks of
Fact~\ref{fact:stab} (the concavity of $\hG$, the inequality~(ii), and the five root bounds of~(iv) on six intervals). The end potential requires the
checks described in the proof of Proposition~\ref{prop:E} and the inequalities of Fact~\ref{fact:Gend}. The integer computation in the proof of
Lemma~\ref{lem:tails} is of the same nature. The numerical data are given in Appendix~\ref{app:data}; the complete certificates, including the
subdivisions and the choice of a bound for each triangle and kind, are contained in the files \texttt{lean\_p\_biased/Certificate.lean},
\texttt{lean\_uniform/Certificate.lean} and \texttt{lean\_uniform/EndCertificate.lean} of the formalisation, which are among the ancillary files.

The Bernstein checks and the integer inequalities were carried out inside the kernel of the Lean~4 proof assistant, by programs whose correctness
(the soundness of Bernstein's criterion and of the polynomial arithmetic) is itself proved in Lean; the few evaluations and identities are checked by
Lean's \texttt{norm\_num} and \texttt{ring}. See Appendix~\ref{app:lean}. They take between one and one and a half minutes for each potential.

\section{The \texorpdfstring{$p$}{p}-biased theorem}\label{sec:thmM}

\subsection{The bound for \texorpdfstring{$p = 1/3$}{p = 1/3}}

\begin{proposition}\label{prop:third}
Let $\cA \subseteq 2^{[m]}$ with $\emptyset \notin \cA$ and $\nu(\cA) \le 2$. Then $\mu(\cA) \le 5/9$.
\end{proposition}

\begin{proof}
By Lemma~\ref{lem:shift} there is a shifted family $\cB$ with the same number of members of each size as $\cA$, so that $\mu(\cB) = \mu(\cA)$,
$\emptyset \notin \cB$ and $\nu(\cB) \le 2$. Its up-closure $\cB^\uparrow$ is a shifted up-set with $\emptyset \notin \cB^\uparrow$,
$\nu(\cB^\uparrow) \le 2$ and $\mu(\cB^\uparrow) \ge \mu(\cA)$. The function $g = \ind_{\cB^\uparrow}$ is shifted increasing and $(g,g,g)$ is $H$-dependent
by Lemma~\ref{lem:dep}(a). By Theorem~\ref{thm:K} and Corollary~\ref{cor:potential}, $Y(\st(g)) \le G(0) = 5/9$, and Lemma~\ref{lem:root} gives
$\mu(\cB^\uparrow) = \E g \le 5/9$.
\end{proof}

\subsection{Equality for \texorpdfstring{$p = 1/3$}{p = 1/3}}

The marked bounds of Fact~\ref{fact:seg} also control the equality case.

\begin{fact}\label{fact:diag}
For each $i \in \{1,2,3,4\}$ the marked bound $(\alpha_i, \beta_i, \gamma_i)$ of Table~\ref{tab:bounds} satisfies $\beta_i > 0$ and
\[
  \alpha_i\, G(2t) + \beta_i\, G(-t) + \gamma_i < \tfrac59 \quad (\tfrac18 \le t < \tfrac12), \qquad
  \alpha_i\, G(1) + \beta_i\, G(-\tfrac12) + \gamma_i \le \tfrac59 .
\]
Moreover, for all $t$,
\begin{multline}\label{eq:plaindiag}
  15 \cdot 10^6 - 9 \cdot 10^6 \bigl(G(2t) + 2G(-t)\bigr) \\
  = t^2\bigl(21246 + t\,(8979714 - 11470140\,t^2 - 1201068\,t^3) + 118584\,t^2 + 7998102\,t^5 + 3568914\,t^6\bigr).
\end{multline}
\end{fact}

The identity~\eqref{eq:plaindiag} is checked by expanding~\eqref{eq:G}. For $0 < t \le \frac12$ the expression in the inner parentheses is at least
$8979714 - 11470140/4 - 1201068/8 > 0$, so
\begin{equation}\label{eq:plaindiag2}
  G(2t) + 2G(-t) < \tfrac53 \qquad (0 < t \le \tfrac12).
\end{equation}

\begin{lemma}\label{lem:diag}
Let $-2 \le s \le 0$ and suppose that $y = 5/9$ lies in $\mathrm{Slot}(\min(1,-2s), s)$. Then $s = 0$ or $s = -\frac12$.
\end{lemma}

\begin{proof}
Suppose $s \notin \{0, -\frac12\}$ and put $u = \min(1, -2s)$. We first show $\frac53 > G(u) + 2G(s)$. For $-\frac12 < s < 0$ this is
\eqref{eq:plaindiag2} with $t = -s$; for $s < -\frac12$ we have $G(1) + 2G(s) < 1 + 2G(-\frac12) < \frac53$. Hence $5/9$ violates the plain bound
$(\frac13, \frac23, 0) \in \cB_0$, so $5/9$ does not satisfy the list $\cB_0$. If $-\frac18 < s < 0$, then $u = -2s \le s + \frac12$, and
Lemma~\ref{lem:slotsmall} shows that $5/9$ would satisfy the plain bound, a contradiction. If $s \le -\frac18$, then $5/9$ satisfies the marked bound of
some $\cB_i$ with $i \ge 1$: $\frac59 \le \alpha_i G(u) + \beta_i G(s) + \gamma_i$. For $-\frac12 < s \le -\frac18$ this contradicts Fact~\ref{fact:diag}
with $t = -s$. For $s < -\frac12$ we have $u = 1$ and $\beta_i G(s) < \beta_i G(-\frac12)$, which contradicts the second inequality of
Fact~\ref{fact:diag}.
\end{proof}

\begin{proposition}\label{prop:shiftedeq}
Let $\cA \subseteq 2^{[m]}$ be a shifted up-set with $\emptyset \notin \cA$, $\nu(\cA) \le 2$ and $\mu(\cA) = 5/9$. Then $m \ge 2$ and
$\{1\}, \{2\} \in \cA$.
\end{proposition}

\begin{proof}
We prove, by induction on $m$, that such an $\cA$ satisfies $\mu(\cA^1) = 1$ and $\{1\}, \{2\} \in \cA$. For $m = 0$ there is no such family, since
$\cA \subseteq \{\emptyset\}$ and $\emptyset \notin \cA$ force $\mu(\cA) = 0$. Let $m \ge 1$, $g = \ind_\cA$, and let $(a^1,b^1) = \st(g^1)$,
$(a^0,b^0) = \st(g^0)$. By Lemma~\ref{lem:dep}(b) the triples $(g^0,g^0,g^0)$ and $(g^1,g^0,g^0)$ are $H$-dependent, so Theorem~\ref{thm:potential}
gives $s := \Psi(a^0,b^0) \le 0$ and $\Psi(a^1,b^1) \le -2s$. Thus $Y(a^1,b^1) \le G(\min(1,-2s))$ and $Y(a^0,b^0) = G(s)$, and by
Lemma~\ref{lem:onestep} the value $y = Y(\st(g))$ lies in $\mathrm{Slot}(\min(1,-2s), s)$. Since $\E g = 5/9$, Lemma~\ref{lem:root} gives $y = 5/9$, and
Lemma~\ref{lem:diag} gives $s \in \{0, -\frac12\}$.

Suppose $s = 0$. Then $Y(a^0,b^0) \le 5/9$ and $Y(a^1,b^1) \le 5/9$, so by Lemma~\ref{lem:root} both $\mu(\cA^1) = (a^1+2b^1)/3$ and
$\mu(\cA^0) = (a^0 + 2b^0)/3$ are at most $5/9$. As $\frac13\mu(\cA^1) + \frac23\mu(\cA^0) = 5/9$, both equal $5/9$. Now $\cA^0$ is a shifted up-set on
$m - 1$ points with $\emptyset \notin \cA^0$ and $\nu(\cA^0) \le 2$, so by the induction hypothesis (which for $m = 1$ says that no such family exists, so that this case cannot occur) $m - 1 \ge 1$ and
$a^0 = \mu((\cA^0)^1) = 1$. The chain
$1 \ge a^1 \ge b^1 \ge a^0$ then gives $\mu(\cA^1) = 1$, a contradiction.

Hence $s = -\frac12$, that is, $Y(a^0,b^0) = G(-\frac12)$. Put $x^e = (a^e + 2b^e)/3$, so that $x^1 + 2x^0 = 5/3$ and therefore $x^0 \ge 1/3$. If
$Y(a^0,b^0) = Y_0(a^0,b^0)$, then $x^0 = G(-\frac12) < 0.29$, which is impossible. If $Y(a^0,b^0) = Y_2(a^0,b^0)$, then
$0.3135\, a^0 + 0.9543\, b^0 = G(-\frac12) - 0.00532$, and maximising $x^0$ under this constraint and $0 \le b^0 \le a^0 \le 1$ gives $x^0 < 0.3 < 1/3$, again
impossible. So $Y(a^0,b^0) = Y_1(a^0,b^0)$, that is, $0.2437\,(1 - a^0) = 1.1333\, b^0$. Then $x^0 = \frac13(1 - (1.1333/0.2437 - 2)\, b^0) \le \frac13$, so
$b^0 = 0$, $a^0 = 1$, $x^0 = \frac13$ and $x^1 = 1$, whence $a^1 = b^1 = 1$.

So $\mu(\cA^1) = 1$, which means $\emptyset \in \cA^1$, i.e. $\{1\} \in \cA$. If $m = 1$, then $a^0 = b^0$ by definition of the state, contradicting
$a^0 = 1$, $b^0 = 0$. So $m \ge 2$, and $a^0 = \mu((\cA^0)^1) = 1$ gives $\emptyset \in (\cA^0)^1$, i.e. $\{2\} \in \cA$.
\end{proof}

\begin{theorem}\label{thm:third-eq}
Let $\cA \subseteq 2^{[m]}$ with $\emptyset \notin \cA$, $\nu(\cA) \le 2$ and $\mu(\cA) = 5/9$. Then $\cA$ is a $2$-star.
\end{theorem}

\begin{proof}
First, $\cA$ is an up-set: by Proposition~\ref{prop:third}, $\mu(\cA^\uparrow) \le 5/9 = \mu(\cA)$, and every set has positive measure. Let $\cB$ be a
shifted family obtained from $\cA$ by shifts (Lemma~\ref{lem:shift}). It satisfies the same hypotheses, hence is an up-set by the same argument, and
Proposition~\ref{prop:shiftedeq} shows that $\cB$ contains two singletons. Shifts preserve the number of members of each size, so $\cA$ contains two
singletons $\{u\}, \{v\}$. As $\cA$ is an up-set, it contains the $2$-star on $\{u,v\}$, which has measure $5/9$; hence $\cA$ is this $2$-star.
\end{proof}

\subsection{Smaller \texorpdfstring{$p$}{p}}

We use the inequality of Bollob\'as and Thomason~\cite{BT1987}: for an up-set $\cU \subseteq 2^{[m]}$ and $0 < q_1 \le q_2 < 1$,
\begin{equation}\label{eq:BT}
  \mu_{q_1}(\cU) \le \mu_{q_2}(\cU)^{\log q_1 / \log q_2}.
\end{equation}

\begin{proof}[Proof of Theorem~\ref{thm:M}]
The $2$-stars have measure $1-(1-p)^2$ and satisfy the hypotheses, so it suffices to show that $\mu_p(\cA) \le 1 - (1-p)^2$, with equality only for
$2$-stars. For $p = \frac13$ this is Proposition~\ref{prop:third} and Theorem~\ref{thm:third-eq}. Let $0 < p < \frac13$. Since $\mu_p(\cA^\uparrow) \ge \mu_p(\cA)$,
with equality only if $\cA = \cA^\uparrow$, we may assume that $\cA$ is an up-set. Its dual $\cU = \{S \subseteq [m] : [m] \setminus S \notin \cA\}$ is an
up-set with $\mu_{1-q}(\cU) = 1 - \mu_q(\cA)$ for all $q$. Apply~\eqref{eq:BT} with $q_1 = \frac23$, $q_2 = 1-p$ and
$\theta = \log\frac23 / \log(1-p) > 1$:
\[
  1 - \mu_{1/3}(\cA) = \mu_{2/3}(\cU) \le \mu_{1-p}(\cU)^{\theta} = \bigl(1 - \mu_p(\cA)\bigr)^{\theta}.
\]
Since $1 - \mu_{1/3}(\cA) \ge \frac49 = (\frac23)^2$, we get $1 - \mu_p(\cA) \ge (\frac23)^{2/\theta} = (1-p)^2$. If $\cA$ is not a $2$-star, then
$1 - \mu_{1/3}(\cA) > \frac49$ by Theorem~\ref{thm:third-eq}, and the inequality is strict.
\end{proof}

\section{Stability}\label{sec:stability}

In this section we use the gapped potential $(\hG,\hY)$. Since $\hG(0) < 5/9$, Corollary~\ref{cor:potential} applied to it gives a bound below $5/9$
for every state at which $\hY$ is close to the measure. The $2$-star escapes because its state $(1,\frac13)$ has large influence: the penalty
$w(a-b) = \frac23 w$ in $\hY_0$ exceeds $\frac59 - \hG(0)$. Quantifying this yields the following stability statement for functions.

For $g: 2^{[m]} \to [0,1]$ with $m \ge 2$ and a $\mu$-random $X \subseteq [3,m]$ write
\[
  g_{12} = \E g(X \cup \{1,2\}), \quad g_1 = \E g(X \cup \{1\}), \quad g_2 = \E g(X \cup \{2\}), \quad d = \E g(X),
\]
so that $\E g = (g_{12} + 2g_1 + 2g_2 + 4d)/9$, and put $u = 2 - g_1 - g_2$. For the $2$-star on $\{1,2\}$ we have $u = 0$ and $d = 0$.

\begin{proposition}\label{prop:stab}
Let $g: 2^{[m]} \to [0,1]$, $m \ge 2$, be shifted increasing with $(g,g,g)$ $\hH$-dependent.
\begin{enumerate}[label=(\alph*)]
\item If $u \le \frac{3}{20}$, then $d \le u/5$.
\item If $u \ge \frac{3}{20}$, then $\E g \le \frac59 - \frac{1}{1250}$.
\end{enumerate}
\end{proposition}

\begin{corollary}\label{cor:stab}
Under the hypotheses of Proposition~\ref{prop:stab}, if $\E g \ge \frac59 - \theta$ with $0 \le \theta < \frac{1}{1250}$, then $d \le \frac32 \theta$.
\end{corollary}

\begin{proof}
By (b), $u < \frac3{20}$, so $d \le u/5$ by (a). Since $g_{12} \le 1$, $\frac59 - \theta \le \E g \le (5 - 2u + 4d)/9$, so $2u - 4d \le 9\theta$, and with
$u \ge 5d$ we get $6d \le 9\theta$.
\end{proof}

\subsection{Ingredients}

Let $c_+ = 1 + \frac32 w = \frac{20303}{20000}$ and $c_- = 1 - 3w = \frac{9697}{10000}$.

\begin{lemma}\label{lem:Ybounds}
Let $(a,b) \in \Dom$ and $x = (a+2b)/3$.
\begin{enumerate}[label=(\roman*)]
\item If $x \ge \frac{17}{20}$, then $\hY(a,b) \ge 1 - c_+(1-x)$.
\item If $0 \le v \le \frac1{30}$ and $x \ge v$, then $\hY(a,b) \ge c_- v$.
\end{enumerate}
\end{lemma}

\begin{proof}
Substituting $a = 3x - 2b$ gives $a - b = \frac32(a - x) \le \frac32(1-x)$, $\hY_1 = 0.0349 + 0.741\,x + 0.6496\,b$ and
$\hY_2 = 0.003 + 0.93\,x + 0.331\,b$.
(i) We have $\hY_0 = x - w(a-b) \ge x - \frac32 w (1-x) = 1 - c_+(1-x)$. Since $a \le 1$ we have $b \ge (3x-1)/2$, hence
$\hY_1 \ge -0.2899 + 1.7154\,x$ and $\hY_2 \ge -0.1625 + 1.4265\,x$, and both exceed $1 - c_+(1-x) = -0.01515 + 1.01515\,x$ for $x \ge 0.4$.
(ii) Since $b \ge 0$ we have $a \le 3x$, so $\hY_0 \ge x - wa \ge c_- x \ge c_- v$. Further $\hY_1 \ge 0.0349 > c_-/30$ and
$\hY_2 \ge 0.003 + 0.93\, v \ge c_- v$ because $v \le \frac1{30}$.
\end{proof}

\begin{fact}\label{fact:stab}
\begin{enumerate}[label=(\roman*)]
\item $\hG'' \le 0$ on $[0,1]$; equivalently, with $x = s+2$, the polynomial
$296800x^6 - 2577120x^5 + 7760430x^4 - 9182480x^3 + 3810996x^2 - 1120410x - 235358$ is non-negative on $[2,3]$.
\item $101515\, \hG(-2 + 2t) \le 38788\, \bigl(1 - \hG(1-t)\bigr)$ for $0 \le t \le \frac{17}{64}$.
\item $\hG(\frac{47}{64}) < 1 - \frac{3}{40}c_+$.
\item For each of the five triples $(A,B,K)$ of Table~\ref{tab:root} and all $0 \le x \le \frac12$:
$A\,\hG(2x) + B\,\hG(-x) + K \le \frac59 - \frac1{1250}$.
\end{enumerate}
\end{fact}

Note that $\frac{38788}{101515} \cdot \frac{c_+}{2} = \frac{c_-}{5}$ exactly.

\begin{lemma}[Root bounds]\label{lem:rootbounds}
Let $1 \ge a^1 \ge b^1 \ge a^0 \ge b^0 \ge 0$ with $b^1 + a^0 \le 2 - \frac3{20}$, and let $(\kappa^1,\kappa^0)$ be the kind of this chain
(Section~\ref{sec:closure}), taken with respect to the planes $\hY_0, \hY_1, \hY_2$; it is one of $\kappa_0, \dots, \kappa_4$. Then the triple $(A,B,K)$ of Table~\ref{tab:root} for this kind satisfies $A,B \ge 0$
and
\[
  \frac13 \cdot \frac{a^1 + 2b^1}{3} + \frac23 \cdot \frac{a^0 + 2b^0}{3} \le A\, \hY(a^1,b^1) + B\, \hY(a^0,b^0) + K.
\]
\end{lemma}

\begin{proof}
As in the proof of Lemma~\ref{lem:onestep}: on the polytope of the kind, intersected with the half-space $b^1 + a^0 \le \frac{37}{20}$, both sides are affine
with $\hY(a^e,b^e) = \hY_{\kappa^e}(a^e,b^e)$, and the inequality is checked at the vertices of this polytope (at most nine) in rational arithmetic.
\end{proof}

\subsection{Proof of Proposition~\ref{prop:stab}}

\begin{proof}[Proof of (a)]
Let $g', g'', g''' : 2^{[3,m]} \to [0,1]$ be $g'(X) = g(X \cup \{1\})$, $g''(X) = g(X \cup \{2\})$ and $g'''(X) = g(X)$. They are shifted increasing, and
$(g',g'',g''')$ is $\hH$-dependent, because $X_1 \cup \{1\}$, $X_2 \cup \{2\}$, $X_3$ are pairwise disjoint whenever $X_1, X_2, X_3 \subseteq [3,m]$ are.
By Theorem~\ref{thm:potential} (with $m - 2 \ge 0$ points),
\begin{equation}\label{eq:pqc}
  p + q + c \le 0, \qquad p = \hPsi(\st(g')),\ q = \hPsi(\st(g'')),\ c = \hPsi(\st(g''')).
\end{equation}
Suppose $d > u/5$, and let $v = \min(\frac1{30}, d)$; then $v > u/5$, because $u/5 \le \frac{3}{100}$. As $u \le \frac3{20}$ we have
$\E g' = g_1 \ge \frac{17}{20}$ and $\E g'' = g_2 \ge \frac{17}{20}$, so Lemma~\ref{lem:Ybounds} gives
\[
  \hG(p) \ge 1 - c_+(1 - g_1), \qquad \hG(q) \ge 1 - c_+(1 - g_2), \qquad \hG(c) \ge c_- v.
\]
In particular $\hG(p), \hG(q) \ge 1 - \frac3{20}c_+ > \frac45 > \hG(0)$, so $p, q \in (0,1]$. Write $\frac{p+q}{2} = 1 - \tau$ with $\tau \ge 0$. By
Fact~\ref{fact:stab}(i), $\hG$ is concave on $[0,1]$, so $2\hG(1-\tau) \ge \hG(p) + \hG(q) \ge 2 - c_+ u$, that is,
\begin{equation}\label{eq:tipbound}
  1 - \hG(1-\tau) \le \tfrac12 c_+ u \le \tfrac3{40} c_+.
\end{equation}
By Fact~\ref{fact:stab}(iii) this forces $1 - \tau > \frac{47}{64}$, so $\tau \le \frac{17}{64}$. By~\eqref{eq:pqc}, $c \le -p-q = -2 + 2\tau$. Using
Fact~\ref{fact:stab}(ii) and~\eqref{eq:tipbound},
\[
  c_- \frac{u}{5} < c_- v \le \hG(c) \le \hG(-2+2\tau) \le \frac{38788}{101515}\bigl(1 - \hG(1-\tau)\bigr) \le \frac{38788}{101515}\cdot\frac{c_+ u}{2}
  = c_-\frac{u}{5},
\]
a contradiction.
\end{proof}

\begin{proof}[Proof of (b)]
Let $(a^1,b^1) = \st(g^1)$ and $(a^0,b^0) = \st(g^0)$, where $g^1, g^0$ are the halves of $g$ at the point $1$. Then $a^1 = g_{12}$, $b^1 = g_1$,
$a^0 = g_2$, $b^0 = d$, so $b^1 + a^0 = 2 - u \le \frac{37}{20}$, and $\E g = \frac13\cdot\frac{a^1+2b^1}{3} + \frac23 \cdot \frac{a^0+2b^0}{3}$. By
Lemma~\ref{lem:dep}(b) and Theorem~\ref{thm:potential} applied to $(g^0,g^0,g^0)$ and $(g^1,g^0,g^0)$, the number $s = \hPsi(a^0,b^0)$ satisfies
$s \le 0$ and $\hPsi(a^1,b^1) \le -2s$, so that
\[
  \hY(a^1,b^1) \le \hG\bigl(\min(1,-2s)\bigr), \qquad \hY(a^0,b^0) = \hG(s).
\]
By Lemma~\ref{lem:rootbounds}, $\E g \le A\,\hG(\min(1,-2s)) + B\, \hG(s) + K$ for the triple $(A,B,K)$ of the kind of the chain. If
$-\frac12 \le s \le 0$, Fact~\ref{fact:stab}(iv) with $x = -s$ gives $\E g \le \frac59 - \frac1{1250}$. If $s < -\frac12$, then
$\E g \le A\,\hG(1) + B\,\hG(-\frac12) + K$, and Fact~\ref{fact:stab}(iv) with $x = \frac12$ gives the same bound.
\end{proof}

\section{The Near-Star Lemma}\label{sec:nearstar}

Let $\cF \subseteq \binom{[n]}{r}$, and fix two points, which after relabelling are $1$ and $2$. Let $W = [3,n]$, $N = n - 2 = |W|$, and
\[
  \cD = \Bigl\{S \in \cF : S \cap \{1,2\} = \emptyset\Bigr\}, \qquad
  \cM_i = \Bigl\{X \in \tbinom{W}{r-1} : X \cup \{i\} \notin \cF\Bigr\} \quad (i = 1,2).
\]
The $r$-sets $X \cup \{1\}$ ($X \in \cM_1$) and $X \cup \{2\}$ ($X \in \cM_2$) are distinct and lie outside $\cF$, and the $r$-subsets of $W$ outside $\cD$
lie outside $\cF$ as well. Hence
\begin{equation}\label{eq:bookkeeping}
  |\cF| \le \binom{n}{r} - \binom{n-2}{r} + |\cD| - |\cM_1| - |\cM_2|.
\end{equation}
Put $\varphi = |\cD| / \binom{N}{r}$ and $e = (|\cM_1| + |\cM_2|)/\binom{N}{r-1}$.

\begin{lemma}[Near-Star Lemma]\label{lem:nearstar}
Let $r \ge 2$, $n \ge 3r + 1$, and let $\cF \subseteq \binom{[n]}{r}$ satisfy $\nu(\cF) \le 2$. If $\cD \ne \emptyset$ and $e \le \frac{2}{25}$, then
$|\cD| < |\cM_1| + |\cM_2|$, and consequently $|\cF| < \binom{n}{r} - \binom{n-2}{r}$.
\end{lemma}

The lemma needs no shiftedness. Its proof uses two facts about functions on a slice. For a function $f$ on $\binom{W}{k}$ we write $\|f\|^2$ for the mean
of $f^2$ with respect to the uniform measure, and $\langle \cdot,\cdot \rangle$ for the corresponding inner product. We say that $f$ has \emph{degree at
least two} if it is orthogonal to the constant function and to all functions $\chi_x(X) = \ind[x \in X]$, $x \in W$. The span of the constants and the
$\chi_x$ consists of the functions $X \mapsto c_0 + \sum_{x \in X} c_x$.

\subsection{The second singular value}

\begin{lemma}\label{lem:contract}
Let $1 \le k \le j \le N - 2$, let $f: \binom{W}{k} \to \R$ have degree at least two, and let $Af(Z)$ be the mean of $f$ over $\binom{Z}{k}$, for
$Z \in \binom{W}{j}$. Then $Af$ has degree at least two and
\[
  \|Af\|^2 \le \sigma^2\, \|f\|^2, \qquad \sigma^2 = \frac{k(k-1)(N-j)(N-j-1)}{j(j-1)(N-k)(N-k-1)}
\]
(with $\sigma = 0$ if $k = 1$).
\end{lemma}

\begin{proof}
In this proof we use unnormalised sums: for functions $g$ on $\binom{W}{i}$ let $|g|^2 = \sum_{|S| = i} g(S)^2$. Define
$(\mathrm{up}\, g)(Z) = \sum_{z \in Z} g(Z \setminus \{z\})$ for $|Z| = i+1$ and $(\mathrm{dn}\, g)(Y) = \sum_{x \notin Y} g(Y \cup \{x\})$ for $|Y| = i-1$. These
operators are adjoint to each other, and a direct computation gives the commutation relation
\[
  \mathrm{dn}\,\mathrm{up}\, g - \mathrm{up}\,\mathrm{dn}\, g = (N - 2i)\, g \qquad (g \text{ on } \tbinom{W}{i}).
\]
Both operators map functions of the form $c_0 + \sum_{x} c_x \chi_x$ to functions of this form, so by adjointness both preserve the property of having degree
at least two. Let $\Lambda_i$ be the supremum of $|\mathrm{up}\, g|^2 / |g|^2$ over non-zero $g$ on $\binom{W}{i}$ of degree at least two. A function of degree
at least two on $\binom{W}{1}$ vanishes, so $\Lambda_1 = 0$. For $i \ge 2$ and $g$ of degree at least two,
\[
  |\mathrm{dn}\, g|^2 = \langle \mathrm{up}\,\mathrm{dn}\, g, g \rangle \le \sqrt{\Lambda_{i-1}}\, |\mathrm{dn}\, g|\, |g|,
\]
so $|\mathrm{dn}\, g|^2 \le \Lambda_{i-1}|g|^2$, and $|\mathrm{up}\, g|^2 = \langle \mathrm{dn}\,\mathrm{up}\, g, g\rangle = |\mathrm{dn}\, g|^2 + (N-2i)|g|^2$. Hence
$\Lambda_i \le \Lambda_{i-1} + N - 2i$, and by induction $\Lambda_i \le (i-1)(N-i-2)$. Now $Af = \mathrm{up}^{\,j-k} f \,/\, \bigl((j-k)!\binom{j}{k}\bigr)$, so
\[
  \|Af\|^2 = \frac{|Af|^2}{\binom{N}{j}} \le \frac{\prod_{i=k}^{j-1} (i-1)(N-i-2)}{(j-k)!^2 \binom{j}{k}^2 \binom{N}{j}}\, |f|^2
  = \frac{\prod_{i=k}^{j-1} (i-1)(N-i-2)\, \binom{N}{k}}{(j-k)!^2 \binom{j}{k}^2 \binom{N}{j}}\, \|f\|^2,
\]
and the factor simplifies to $\sigma^2$.
\end{proof}

\subsection{A level-one inequality}

\begin{lemma}\label{lem:level1}
Let $1 \le k \le N-1$ and let $f: \binom{W}{k} \to [0,2]$ have mean $e \in (0, 2)$. Let $f_1$ be the orthogonal projection of $f$ onto the space of functions
$X \mapsto \sum_{x \in X} c_x$ with $\sum_x c_x = 0$. Then
\[
  \|f_1\|^2 \le e^2 \log(2/e)\, \frac{N(N-1)}{k(N-k)}.
\]
\end{lemma}

\begin{proof}
Write $f_1(X) = \ell(X) = \sum_{x \in X} c_x$ with $\sum c_x = 0$, and let $Q = \sum c_x^2$; we may assume $Q > 0$. Expanding the square gives
$\|\ell\|^2 = Q\,\frac{k(N-k)}{N(N-1)}$. Let $\rho = f/e$, a probability density with respect to the uniform measure, with $\rho \le 2/e$. For every
function $Z$, Jensen's inequality gives $\E[\rho Z] - \E[\rho\log\rho] \le \log \E[\exp(Z)]$, and $\E[\rho\log\rho] \le \log(2/e)$. With $Z = t\ell$,
$t > 0$, and Lemma~\ref{lem:mgf},
\[
  t\, \E[f \ell] \le e\bigl(\log(2/e) + t^2 Q/4\bigr).
\]
Choosing $t = 2\sqrt{\log(2/e)/Q}$ gives $\E[f\ell] \le e\sqrt{Q \log(2/e)}$. Since $\|f_1\|^2 = \langle f, f_1 \rangle = \E[f\ell]$ and
$Q = \|f_1\|^2 N(N-1)/(k(N-k))$, the claim follows.
\end{proof}

\subsection{Proof of the Near-Star Lemma}

Let $k = r - 1$ and $f = \ind_{\cM_1} + \ind_{\cM_2}$ on $\binom{W}{k}$; then $0 \le f \le 2$ and the mean of $f$ is $e$. For $E \in \binom{W}{r}$ let
$(Tf)(E)$ be the mean of $f$ over the $k$-subsets of $W \setminus E$, a set of size $N - r \ge 2r - 1$.

\emph{Step 1: $Tf \ge 1$ on $\cD$.} Let $E \in \cD$, and let $X, Y$ be uniformly random disjoint $k$-subsets of $W \setminus E$; they exist since
$N - r \ge 2k$. The sets $E$, $X \cup \{1\}$, $Y \cup \{2\}$ are pairwise disjoint, $E \in \cF$ and $\nu(\cF) \le 2$, so $X \in \cM_1$ or $Y \in \cM_2$. As
$X$ and $Y$ are both uniform on the $k$-subsets of $W \setminus E$, taking expectations gives $(Tf)(E) \ge 1$. In particular $e > 0$, as $\cD \ne \emptyset$.

\emph{Step 2: Chebyshev.} For a uniformly random $E \in \binom{W}{r}$ we have $\E\,Tf(E) = e$, so
\begin{equation}\label{eq:cheb}
  \varphi \le \Prob\bigl(Tf(E) \ge 1\bigr) \le \frac{\Var(Tf)}{(1-e)^2}.
\end{equation}

\emph{Step 3: the variance.} Write $f = e + f_1 + f_2$ with $f_1$ as in Lemma~\ref{lem:level1} and $f_2$ of degree at least two. The operator $T$ is the
composition of the averaging operator $A$ of Lemma~\ref{lem:contract} (with $j = N - r$) and the map $Z \mapsto W \setminus Z$, which preserves norms and
the space $\{c_0 + \sum c_x \chi_x\}$ and its orthogonal complement. Hence $Tf_2$ has degree at least two, while
$(Tf_1)(E) = \frac{k}{N-r}\sum_{x \notin E} c_x = -\frac{k}{N-r}\sum_{x \in E} c_x$ is linear. So $\Var(Tf) = \|Tf_1\|^2 + \|Tf_2\|^2$. The formula for
$\|\ell\|^2$ in the proof of Lemma~\ref{lem:level1}, on the slices of size $k$ and $r$, gives $\|Tf_1\|^2 = \sigma_1^2 \|f_1\|^2$ with
$\sigma_1^2 = \frac{r(r-1)}{(N-r)(N-r+1)}$. Lemma~\ref{lem:contract} with $j = N - r \le N - 2$ gives $\|Tf_2\|^2 \le \sigma_2^2 \|f_2\|^2$ with
\[
  \sigma_2^2 = \frac{r(r-1)^2(r-2)}{(N-r)^2(N-r-1)(N-r+1)},
\]
and $\|f_2\|^2 \le \|f - e\|^2 \le \E f^2 \le 2e$. With Lemma~\ref{lem:level1} we obtain
\[
  \Var(Tf) \le \sigma_1^2\, e^2\log(2/e)\, \frac{N(N-1)}{(r-1)(N-r+1)} + 2\sigma_2^2\, e .
\]

\emph{Step 4: conclusion.} Since $\binom{N}{r} / \binom{N}{r-1} = (N-r+1)/r$, we have
$|\cD| / (|\cM_1| + |\cM_2|) = (\varphi/e)(N-r+1)/r$. Combining with~\eqref{eq:cheb} and Step~3,
\[
  \frac{|\cD|}{|\cM_1| + |\cM_2|} \le \frac{a_1\, e \log(2/e) + a_2}{(1-e)^2}, \qquad a_1 = \frac{N(N-1)}{(N-r)(N-r+1)}, \quad
  a_2 = \frac{2(r-1)^2(r-2)}{(N-r)^2(N-r-1)}.
\]
Both $a_1$ and $a_2$ decrease in $N$, and $N \ge 3r - 1$. At $N = 3r-1$ we have $a_1 = \frac{9r^2 - 9r + 2}{4r^2 - 2r} < \frac94$ and
$a_2 = \frac{(r-1)(r-2)}{(2r-1)^2} < \frac14$. Hence $|\cD| < \Gamma(e) (|\cM_1| + |\cM_2|)$ with
\[
  \Gamma(e) = \frac{\frac14 + \frac94\, e\log(2/e)}{(1-e)^2}.
\]
The function $e \mapsto e\log(2/e)$ is increasing on $(0, 2\exp(-1)]$, so $\Gamma$ is increasing on $(0, \frac{2}{25}]$, and
$\Gamma(\frac2{25}) = (0.25 + 0.18\log 25)/0.8464 < 0.98$. Thus $|\cD| < |\cM_1| + |\cM_2|$, and~\eqref{eq:bookkeeping} gives the claim.
\qed

\begin{remark}
Using only the first singular value $\sigma_1$, which equals $1/2 + o(1)$ near $n = 3r$, the same argument proves the lemma only for $e$ very small, and the
resulting version of Theorem~\ref{thm:U1} needs $n \ge 3r + C\sqrt{r\log r}$. The level-one inequality shows that a function concentrated on a set of
density $e$ has only an $O(e^2\log(1/e))$ fraction of its mass on level one; the remaining mass is contracted by $\sigma_2^2 \approx \frac{1}{16}$.
\end{remark}

\section{Proof of Theorem~\ref{thm:U1}}\label{sec:U1}

\subsection{Binomial tails}

For $N \ge 0$ and an integer $k$ write $P_N(k) = \Prob(\Bin(N, \frac13) < k)$.

\begin{lemma}\label{lem:tails}
Let $r \ge 2$, $n \ge 3r + 10\sqrt{r}$ and $N = n - 2$. Then
\[
  \text{(i)}\ \ P_N(r-1) < \frac{36}{25000}, \qquad \text{(ii)}\ \ N\, P_N(r-1) \le \frac{468}{25000}\, r, \qquad \text{(iii)}\ \ P_N(r) \le \frac12.
\]
\end{lemma}

\begin{proof}
We use two monotonicity properties. First, $P_{N+1}(k) \le P_N(k)$, since $\Bin(N+1,\frac13)$ stochastically dominates $\Bin(N,\frac13)$. Second,
$N P_N(k)$ is non-increasing in $N$ for $N \ge 3k - 1$: let $b(i) = \Prob(\Bin(N,\frac13) = i)$; for $i \le k-1$ we have
$b(i-1)/b(i) = 2i/(N-i+1) \le q := 2(k-1)/(N-k+2) < 1$, so $P_N(k) \le b(k-1)/(1-q) = b(k-1)\frac{N-k+2}{N-3k+4} \le \frac{N+1}{3} b(k-1)$, and
therefore $(N+1)P_{N+1}(k) = (N+1)\bigl(P_N(k) - \frac13 b(k-1)\bigr) \le N P_N(k)$.

Let $n_*$ be the least integer with $n_* \ge 3r + 10\sqrt r$, and $N_* = n_* - 2$. By the monotonicity properties it suffices to prove (i) and (ii) for
$N = N_*$. For $2 \le r \le 70$, (i) is a finite computation with integers: $25000 \sum_{i < r-1} \binom{N_*}{i} 2^{N_* - i} < 36 \cdot 3^{N_*}$.
For $r \ge 71$ we use the Chernoff--Hoeffding bound~\cite{Hoeffding1963} $\Prob(\Bin(N,p) \le qN) \le \exp(-N D(q\|p))$ for $q \le p$, together with
$D(q\|p) \ge (p-q)^2/(2p(1-p))$ for $q \le p \le \frac12$, which gives $\Prob(\Bin(N,\frac13) \le m) \le \exp(-(N-3m)^2/(4N))$ for $3m \le N$. With
$m = r-2$ and $10\sqrt r + 4 \le N_* - 3m$, $N_* \le 3r + 10\sqrt r - 1$, the exponent is at least
$(10\sqrt r + 4)^2 / (4(3r + 10\sqrt r - 1))$, which increases with $r$ and exceeds $6.55$ at $r = 71$; and $\exp(-6.55) < 36/25000$. This proves (i).
For (ii), $N_* \le 3r + 10\sqrt r - 1 \le 13 r$, so $N_* P_{N_*}(r-1) \le 13r \cdot \frac{36}{25000}$. For (iii), note that
$2(r-1)\, b(r-1) = (N - r + 2)\, b(r-2) \le N P_N(r-1)$, so by (ii) $b(r-1) \le \frac{468}{25000} \cdot \frac{r}{2(r-1)} \le \frac{468}{25000}$, and
$P_N(r) = P_N(r-1) + b(r-1) < \frac{504}{25000}$.
\end{proof}

\begin{lemma}\label{lem:KKmeasure}
Let $2 \le r \le n$, $n \ge 3$, and let $\cF \subseteq \binom{[n]}{r}$ with $|\cF| \ge \binom{n}{r} - \binom{n-2}{r}$. Then
$\mu(\cF^\uparrow) \ge \frac59 - \frac59 P_{n-2}(r-1)$.
\end{lemma}

\begin{proof}
At most $\binom{n-2}{r}$ sets of size $r$ lie outside $\cF^\uparrow$. By Lemma~\ref{lem:KK}, for every $j \ge r$ at most $\binom{n-2}{j}$ sets of size $j$ lie
outside $\cF^\uparrow$, so $\cF^\uparrow$ contains at least as many $j$-sets as there are $j$-sets meeting $\{1,2\}$. Hence
\[
  \mu(\cF^\uparrow) \ge \mu\bigl(\{S : S \cap \{1,2\} \ne \emptyset,\ |S| \ge r\}\bigr) = \tfrac59 - \mu\bigl(\{S : S \cap \{1,2\} \ne \emptyset,\ |S| < r\}\bigr).
\]
A set $S$ in the last family satisfies $|S \cap [3,n]| \le r - 2$, and by independence its measure is at most $\frac59 P_{n-2}(r-1)$.
\end{proof}

\subsection{Shifted families}

\begin{proposition}\label{prop:U1shifted}
Let $r \ge 2$ and $n \ge 3r + 10\sqrt r$, and let $\cF \subseteq \binom{[n]}{r}$ be shifted with $\nu(\cF) \le 2$ and
$|\cF| \ge \binom{n}{r} - \binom{n-2}{r}$. Then $\cF$ is the $2$-star on $\{1,2\}$.
\end{proposition}

\begin{proof}
Let $\cD$, $\cM_1$, $\cM_2$, $\varphi$, $e$ be as in Section~\ref{sec:nearstar} for the points $1,2$, and suppose that $\cD \ne \emptyset$. Let
$\cU = \cF^\uparrow$ and $g = \ind_\cU$. Then $\cU$ is a shifted up-set with $\nu(\cU) \le 2$ and $\emptyset \notin \cU$, so $g$ is shifted increasing and
$(g,g,g)$ is $\hH$-dependent (Lemma~\ref{lem:dep}). Let $N = n - 2$ and $\theta = \frac59 P_N(r-1)$. By Lemmas~\ref{lem:KKmeasure} and~\ref{lem:tails}(i),
$\E g \ge \frac59 - \theta$ with $\theta < \frac{1}{1250}$, so Corollary~\ref{cor:stab} gives $d \le \frac32\theta$, where $d$ is the $\mu$-measure of the
up-set $\cU_{00} = \{X \subseteq [3,n] : X \in \cU\}$ on the ground set $[3,n]$. Since $\cU_{00} \supseteq \cD$, inequality~\eqref{eq:LYMmeasure} and
Lemma~\ref{lem:tails}(iii) give $d \ge \varphi\,(1 - P_N(r)) \ge \varphi/2$. Hence $\varphi \le 3\theta = \frac53 P_N(r-1)$.

By~\eqref{eq:bookkeeping}, $|\cF| \ge \binom{n}{r} - \binom{n-2}{r}$ implies $|\cM_1| + |\cM_2| \le |\cD|$, so
\[
  e \le \frac{|\cD|}{\binom{N}{r-1}} = \varphi\, \frac{N-r+1}{r} \le \frac{5}{3} \cdot \frac{N P_N(r-1)}{r} \le \frac53 \cdot \frac{468}{25000} < \frac{2}{25}
\]
by Lemma~\ref{lem:tails}(ii). Now the Near-Star Lemma gives $|\cF| < \binom{n}{r} - \binom{n-2}{r}$, a contradiction. Hence $\cD = \emptyset$, so $\cF$ is
contained in the $2$-star on $\{1,2\}$, and by the bound on $|\cF|$ it equals this $2$-star.
\end{proof}

\subsection{General families}

\begin{lemma}\label{lem:pullback}
Let $r \ge 2$, $n \ge 3r$, $i < j$, and let $\cF \subseteq \binom{[n]}{r}$ satisfy $\nu(\cF) \le 2$. If $S_{ij}(\cF)$ is a $2$-star, then $\cF$ is a
$2$-star.
\end{lemma}

\begin{proof}
Let $S_{ij}(\cF) = \mathcal{S}$ be the $2$-star with centres $x \ne y$. For an $r$-set $Z$ containing exactly one of $i, j$, let $Z'$ be the set obtained by
exchanging $i$ and $j$. The shift does not change the number of members of $\cF$ in each pair $\{Z, Z'\}$, and it does not change membership of sets
containing both or neither of $i, j$.

If $\{i,j\} = \{x,y\}$ or $\{i,j\} \cap \{x,y\} = \emptyset$, then $\mathcal{S}$ contains both or neither set of each pair, hence so does $\cF$, and
$\cF = \mathcal{S}$. If $j \in \{x,y\}$ and $i \notin \{x,y\}$, say $j = x$, take an $(r-1)$-set $Q$ avoiding $i, j, y$ (possible as $n \ge r+2$); then
$Q \cup \{j\} \in \mathcal S$ and $Q \cup \{i\} \notin \mathcal S$, which is impossible, since the family $S_{ij}(\cF)$ is invariant under $S_{ij}$ (if $X \in S_{ij}(\cF)$, $j \in X$ and $i \notin X$, then $S_{ij}(X) \in S_{ij}(\cF)$).

It remains to consider $i = x$ and $j \notin \{x, y\}$ (the case $i = y$ is symmetric). Let $V = [n] \setminus \{i,j,y\}$. Pairs $\{Z, Z'\}$ with $y \in Z$
lie in $\mathcal S$, hence in $\cF$. For $Q \in \binom{V}{r-1}$ exactly one of $Q \cup \{i\}$, $Q \cup \{j\}$ lies in $\mathcal S$, hence exactly one lies in
$\cF$; let $\cQ$ be the set of those $Q$ for which it is $Q \cup \{i\}$. Every other $r$-set is in $\cF$ if and only if it is in $\mathcal{S}$. Suppose
$Q \in \cQ$ and $Q' \in \binom{V}{r-1} \setminus \cQ$ are disjoint. Then $Q \cup \{i\}$ and $Q' \cup \{j\}$ are disjoint members of $\cF$, and since
$|V \setminus (Q \cup Q')| = n - 2r - 1 \ge r - 1$, there is an $r$-set $R \ni y$ disjoint from both; $R$ avoids $i$ and $j$ and contains $y$, so
$R \in \mathcal S$ and $R \in \cF$, contradicting $\nu(\cF) \le 2$. So whenever $Q \in \cQ$, every $Q' \in \binom{V}{r-1}$ disjoint from $Q$ lies in $\cQ$.
Since $|V| = n - 3 \ge 2(r-1) + 1$, the Kneser graph on $\binom{V}{r-1}$ is connected (two sets differing in one element have a common disjoint
neighbour, as their union has $r$ elements and $|V| - r \ge r - 1$). Hence $\cQ$ is empty or all of $\binom{V}{r-1}$, and $\cF$ is the $2$-star with
centres $\{j, y\}$ or $\{i, y\}$.
\end{proof}

\begin{proof}[Proof of Theorem~\ref{thm:U1}]
For $r = 1$ a family of singletons with $\nu \le 2$ has at most $2 = \binom{n}{1} - \binom{n-2}{1}$ members. Let $r \ge 2$ and let $\cF$ satisfy
$\nu(\cF) \le 2$ and $|\cF| \ge \binom{n}{r} - \binom{n-2}{r}$. By Lemma~\ref{lem:shift} there are shifts $\cF = \cF_0, \cF_1 = S_{i_1j_1}(\cF_0), \dots,
\cF_t$ with $\cF_t$ shifted; all $\cF_s$ have the same size and matching number at most $2$. By Proposition~\ref{prop:U1shifted}, $\cF_t$ is a $2$-star,
so $|\cF| = \binom{n}{r} - \binom{n-2}{r}$, and by Lemma~\ref{lem:pullback}, applied $t$ times, $\cF$ is a $2$-star.
\end{proof}

\section{The Slice End Lemma}\label{sec:sliceend}

Close to $n = 3r$, the up-closure of a uniform family loses too much measure, and we work with uniform families directly. The potential method of
Section~\ref{sec:potential} removes the \emph{first} point at each step, and for an up-set the link at the first point is the larger half. For a family of
sets of a fixed size the situation at the \emph{last} point is reversed: a shifted family on a slice prefers sets that do \emph{not} contain the last point.
In this section we run an induction that removes the last point. It needs a third potential and a hypothesis that is available only for $n \ge 3r+1$.

\subsection{The end potential}

Put $x = t + 2$ and
\begin{align*}
  3 \cdot 10^9\, \tG(t) ={}& 19229857\,x + 87378808\,x^2 - 1041110761\,x^3 + 4049570330\,x^4 \\
  & - 7400330333\,x^5 + 7344881598\,x^6 - 4021127419\,x^7 \\
  & + 1220819090\,x^8 - 193670278\,x^9 + 12574912\,x^{10}.
\end{align*}

\begin{fact}\label{fact:Gend}
$\tG(-2) = 0$, $\tG(1) = 1$, and $\tG' \ge \frac1{400}$ on $[-2,1]$. Moreover $t \le 1.83\,(\tG(t) - \frac23) + 0.4$ for $-2 \le t \le 1$.
\end{fact}

Thus $\tG$ is an increasing bijection $[-2,1] \to [0,1]$; let $\eh = \tG^{-1}$. Then $\eh(y) \le \eh(x) + 400(y-x)$ for $0 \le x \le y \le 1$. Let $L_0$ be a
Lipschitz constant of $\tG$ and $L_1$ a Lipschitz constant of $\tG'$ on $[-2,1]$ (both exist since $\tG$ is a polynomial). We have $\tG(0) = 0.5523\ldots$.

\begin{proposition}\label{prop:E}
Let $t_1, t_2, t_3 \in [-2,1]$.
\begin{enumerate}[label=\textup{(E\arabic*)}, start=0]
\item If $t_1 + t_2 + t_3 \le 0$, then $\tG(t_1) + \tG(t_2) + \tG(t_3) \le 2$.
\item[\textup{(E2)}] Let $\rho, E \ge 0$ with $t_1 + t_2 + t_3 = \rho + E$, $t_j - \rho \ge -2$ for all $j$, and $\tG(t_1) + \tG(t_2) + \tG(t_3) \le 2$. Then
\[
  \sum_{j=1}^3 \eh\Bigl(\frac{\tG(t_j - \rho) + 2\tG(t_j)}{3}\Bigr) \le E - \frac{3\rho^2}{1000}.
\]
\item[\textup{(E3)}] If $t_1 + t_2 + t_3 \le 0$, then $\hH(\tG(t_1)) + \hH(\tG(t_2)) + \hH(\tG(t_3)) \le 0$. Equivalently: if $x_1, x_2, x_3 \in [0,1]$
satisfy $\sum_j \eh(x_j) \le 0$, then $\sum_j \hH(x_j) \le 0$.
\end{enumerate}
\end{proposition}

(We keep the labels used in the formalisation; there is no (E1).) (E0) says that functions that are dependent for $\eh$ have total mean at most $2$; (E3) compares $\eh$ with the potential $\hH$ of the stability
theorem; (E2) is the closure inequality for the induction below. The important feature of (E2) is that an error $E$ already present is not amplified,
and a gain of order $\rho^2$ is made.

\begin{proof}
(E0) and (E3) rest on two tables of $25$ integers, $Z_0, \dots, Z_{24}$ and $X_0, \dots, X_{24}$ (Appendix~\ref{app:data}), on the mesh $\frac18$. For
$T \in [0,24]$ let $\bar Z(T)$ and $\bar X(T)$ be the piecewise linear interpolations with $\bar Z(i) = 2^{-18} Z_i$ and
$\bar X(i) = 2^{-18}X_i - 2$. The certificate asserts:
\begin{enumerate}[label=(\alph*)]
\item $\tG(t) \le \bar Z(8(t+2))$ and $\tG(t) \le \hG(\bar X(8(t+2)))$ for $-2 \le t \le 1$, and $\bar X \in [-2,1]$;
\item $Z_i + Z_j + Z_k \le 2 \cdot 2^{18}$ and $X_i + X_j + X_k \le 6 \cdot 2^{18}$ for all integers $0 \le i,j,k \le 24$ with $i+j+k = 48$.
\end{enumerate}
Part (a) consists of one-variable polynomial inequalities on the $24$ cells of the mesh, and (b) of integer inequalities. Given $t_j$ with
$\sum t_j \le 0$, we may increase two of them so that $\sum t_j = 0$, since $\tG$ and $\hH \circ \tG$ are increasing. Put $T_j = 8(t_j + 2)$, so
$\sum T_j = 48$, and write $T_j = i_j + f_j$ with integers $0 \le i_j \le 23$ and $f_j \in [0,1]$ (taking $i_j = 23$, $f_j = 1$ if $T_j = 24$). Then
$\sigma = \sum_j f_j = 48 - \sum_j i_j$ is an integer, and the function $(f_1,f_2,f_3) \mapsto \sum_j \bigl((1-f_j)\bar Z(i_j) + f_j \bar Z(i_j+1)\bigr)$,
which at our point equals $\sum_j \bar Z(T_j)$, is affine on the polytope $\{f \in [0,1]^3 : \sum_j f_j = \sigma\}$, whose vertices are $0/1$-vectors. At a
vertex the numbers $i_j + f_j$ are integers in $[0,24]$ with sum $48$, so (b) gives
$\sum_j \bar Z(T_j) \le 2$, and (a) gives (E0). In the same way $\sum_j \bar X(T_j) \le 0$, and (a) gives $\hH(\tG(t_j)) \le \bar X(T_j)$, whence (E3).
The equivalent form follows with $t_j = \eh(x_j)$.

(E2) By Fact~\ref{fact:Gend}, $\rho + E = \sum t_j \le 1.83(\sum_j \tG(t_j) - 2) + 1.2 \le 1.2$, so $0 \le \rho \le \frac65$. The certificate provides,
for each $\rho \in [0, \frac65]$, numbers $k, \nu \ge 0$ with the following property: for every $t \in [-2,1]$ with $t - \rho \ge -2$ there is a number
$\ell \le \tG(t) - \frac23$ such that
\begin{equation}\label{eq:good}
  \psi := (1 - k\rho^2)\Bigl(t - \frac{\rho}{3}\Bigr) + \nu\ell - \frac{\rho^2}{1000} \ \ge\ -2 \qquad\text{and}\qquad \tG(t-\rho) + 2\tG(t) \le 3\tG(\psi),
\end{equation}
where $\tG$ denotes the polynomial, also beyond $1$. Then $\eh\bigl((\tG(t-\rho) + 2\tG(t))/3\bigr) \le \psi$: if $\psi \le 1$ this follows from the
monotonicity of $\tG$ on $[-2,1]$, and if $\psi > 1$ it is trivial. Apply this to $t_1, t_2, t_3$ with the same $k, \nu$ and the
corresponding $\ell_j$, $\psi_j$. Since $\sum_j \ell_j \le \sum_j \tG(t_j) - 2 \le 0$,
\[
  \sum_j \psi_j = (1 - k\rho^2)\Bigl(\sum_j t_j - \rho\Bigr) + \nu\sum_j \ell_j - \frac{3\rho^2}{1000} \le (1 - k\rho^2) E - \frac{3\rho^2}{1000}
  \le E - \frac{3\rho^2}{1000}.
\]
The data are as follows. The interval $[0, \frac65]$ is divided into six slabs; on each slab $k$ is constant and $\nu$ is a quadratic polynomial in $\rho$
(Table~\ref{tab:E2}). In each slab the region $\{(\rho, t) : t - \rho \ge -2,\ t \le 1\}$ is covered by finitely many boxes, which are rectangles in the
coordinates $(\rho, t)$ or $(\rho, t - \rho)$, and on each box $\ell$ is an explicit affine function of $t$. On each box the certificate checks that
$\ell \le \tG - \frac23$ (a one-variable polynomial inequality), that $\psi \ge -2$, and that $3\tG(\psi) - \tG(t-\rho) - 2\tG(t) \ge 0$ (a two-variable
polynomial inequality).
\end{proof}

\subsection{Changing the weights}

In the induction the weights of the two halves are $k_j/(N+1)$ and $1 - k_j/(N+1)$ instead of $\frac13$ and $\frac23$.

\begin{lemma}\label{lem:weights}
Let $C = 400L_1$. For all $t \le 1$, $\rho \ge 0$ with $t - \rho \ge -2$, and all $\delta$ with $0 \le \frac13 + \delta \le 1$,
\[
  \eh\Bigl(\bigl(\tfrac13 + \delta\bigr)\tG(t-\rho) + \bigl(\tfrac23 - \delta\bigr)\tG(t)\Bigr) \le \eh\Bigl(\frac{\tG(t-\rho) + 2\tG(t)}{3}\Bigr) - \delta\rho + C|\delta|\rho^2.
\]
\end{lemma}

\begin{proof}
Let $z$ and $z_0$ be the left-hand side and the first term on the right; both lie in $[t-\rho, t]$. Then
$\tG(z) - \tG(z_0) = -\delta\,(\tG(t) - \tG(t-\rho))$. By the mean value theorem there are $\xi, \zeta \in [t - \rho, t]$ with
$\tG'(\xi)(z - z_0) = -\delta\rho\, \tG'(\zeta)$, that is,
$\tG'(\xi)(z - z_0 + \delta\rho) = \delta\rho\,(\tG'(\xi) - \tG'(\zeta)) \le L_1|\delta|\rho^2$. As $\tG'(\xi) \ge \frac1{400}$, the claim follows.
\end{proof}

\begin{lemma}[One step]\label{lem:onestep-slice}
Let $x_j, y_j \in [0,1]$ with $y_j \le x_j$ ($j = 1,2,3$) and $x_1 + x_2 + x_3 \le 2$. Let $p_j \in [0,1]$ with $p_1 + p_2 + p_3 = 1 - a$ and
$C\sum_j |p_j - \frac13| \le \frac{3}{2000}$, and let $E \ge 0$ with
\begin{equation}\label{eq:stepIH}
  \eh(y_j) + \sum_{i \ne j} \eh(x_i) \le E \qquad (j = 1,2,3).
\end{equation}
Then $\sum_j \eh\bigl(p_j y_j + (1 - p_j)x_j\bigr) \le E + \frac{500}{3}a^2$.
\end{lemma}

\begin{proof}
Let $t_j = \eh(x_j)$ and $\rho = t_1 + t_2 + t_3 - E$. If $\rho \le 0$, then each term is at most $\eh(x_j) = t_j$ (as $y_j \le x_j$), and the sum is at
most $\rho + E \le E$. Let $\rho > 0$. By~\eqref{eq:stepIH}, $\eh(y_j) \le t_j - \rho$, so $t_j - \rho \ge -2$ and $y_j \le \tG(t_j - \rho)$. With
$\delta_j = p_j - \frac13$, Lemma~\ref{lem:weights} gives
\[
  \eh\bigl(p_j y_j + (1-p_j)x_j\bigr) \le \eh\bigl(p_j\tG(t_j-\rho) + (1-p_j)\tG(t_j)\bigr)
  \le \eh\Bigl(\frac{\tG(t_j - \rho) + 2\tG(t_j)}{3}\Bigr) - \delta_j\rho + C|\delta_j|\rho^2 .
\]
Summing, using (E2) (note $\sum \tG(t_j) = \sum x_j \le 2$) and $\sum_j \delta_j = -a$,
\[
  \sum_j \eh\bigl(p_j y_j + (1-p_j)x_j\bigr) \le E - \frac{3\rho^2}{1000} + a\rho + \frac{3}{2000}\rho^2 = E + a\rho - \frac{3}{2000}\rho^2
  \le E + \frac{500}{3}a^2. \qedhere
\]
\end{proof}

\subsection{The lemma}

Let $N_0 \le N$. A function $f : 2^{[N]} \to [0,1]$ is \emph{shifted} if $f(Z) \le f((Z \setminus \{j\}) \cup \{i\})$ whenever $i < j$, $j \in Z$ and
$i \notin Z$; it is \emph{blind on $[N_0]$} if $f(Z) = f(Z')$ whenever $|Z| = |Z'|$ and $Z \cap [N_0+1, N] = Z' \cap [N_0 + 1, N]$. For integers
$k_1, k_2, k_3 \ge 0$, a triple $(f_1,f_2,f_3)$ is \emph{$(k_1,k_2,k_3)$-dependent} if
\[
  \eh(f_1(Z_1)) + \eh(f_2(Z_2)) + \eh(f_3(Z_3)) \le 0 \qquad \text{for all pairwise disjoint } Z_j \in \tbinom{[N]}{k_j}.
\]

\begin{lemma}[Slice End Lemma]\label{lem:sliceend}
There is $\omega < \frac13$ such that for every $\varepsilon > 0$ there is $N_1$ with the following property. Let $N \ge N_0 \ge N_1$, $c \in \{1,2,3\}$,
and let $k_1 + k_2 + k_3 = N - c$ with $k_j \ge \omega N$. If $f_1, f_2, f_3: 2^{[N]} \to [0,1]$ are shifted, blind on $[N_0]$, and $(f_1,f_2,f_3)$ is
$(k_1,k_2,k_3)$-dependent, then
\[
  \eh(\Av_{k_1} f_1) + \eh(\Av_{k_2} f_2) + \eh(\Av_{k_3} f_3) \le \varepsilon.
\]
\end{lemma}

The hypothesis $c \ge 1$, that is $k_1 + k_2 + k_3 < N$, is essential: it allows pairwise disjoint sets of sizes $k_1, k_2, k_3$ that avoid the last
point. For $c = 0$ the lemma is false: the functions $f_j(Z) = \ind[N \notin Z]$ are $(k_1,k_2,k_3)$-dependent when $k_1+k_2+k_3 = N$, and their means
are close to $\frac23$.

\begin{proof}
Let $C$ be as in Lemma~\ref{lem:weights}, $\delta = 1/(4000(C+1))$ and $\omega_0 = \frac13 - \delta$; then $6C\delta \le \frac3{2000}$. Call
$Z \subseteq [N]$ \emph{typical} if $|Z \cap [M]| \ge \omega_0 M$ for all $M$ with $N_0 \le M \le N$, and call $f: 2^{[N]} \to [0,1]$ \emph{admissible} if it is
shifted, blind on $[N_0]$, and vanishes on all sets that are not typical.

\emph{Claim.} Let $N_0 \ge 1$, $N \ge N_0$, $c \in \{1,2,3\}$ and $k_1 + k_2 + k_3 + c = N$. If $f_1, f_2, f_3$ are admissible and
$(f_1,f_2,f_3)$ is $(k_1,k_2,k_3)$-dependent, then $\sum_j \eh(\Av_{k_j} f_j) \le E_N := 1500\,(\frac1{N_0} - \frac1N)$.

We prove the claim by induction on $N$. For $N = N_0$ the functions are blind on all points, so each $f_j$ is constant on $\binom{[N]}{k_j}$. Choosing
pairwise disjoint $Z_j \in \binom{[N]}{k_j}$ we get $\sum_j \eh(\Av_{k_j}f_j) = \sum_j \eh(f_j(Z_j)) \le 0$.

Let $N \ge N_0$, and let $f_1,f_2,f_3$ on $2^{[N+1]}$ satisfy the hypotheses with $k_1 + k_2 + k_3 + c = N+1$. For $Z \subseteq [N]$ put
$f_j^1(Z) = f_j(Z \cup \{N+1\})$ and $f_j^0(Z) = f_j(Z)$. These functions on $2^{[N]}$ are admissible: shiftedness and blindness are inherited, and a set
$Z \subseteq [N]$ that is not typical in $[N]$ has $|Z \cap [M]| < \omega_0 M$ for some $N_0 \le M \le N$, so neither $Z$ nor $Z \cup \{N+1\}$ is typical in
$[N+1]$.

If $k_j < \omega_0(N+1)$ for some $j$, then no set of size $k_j$ is typical in $[N+1]$ (take $M = N+1$), so $\Av_{k_j} f_j = 0$, $\eh(\Av_{k_j}f_j) = -2$, and
the sum is at most $-2 + 1 + 1 = 0 \le E_{N+1}$. Otherwise $k_j \ge \omega_0(N+1) > 0$ for all $j$, hence
$k_j \le N + 1 - 2\omega_0(N+1) = (\frac13 + 2\delta)(N+1)$, so $p_j = k_j/(N+1)$ satisfies $|p_j - \frac13| \le 2\delta$ and
$C \sum_j |p_j - \frac13| \le 6C\delta \le \frac{3}{2000}$. Also $\sum_j p_j = 1 - a$ with $a = c/(N+1)$. By Lemma~\ref{lem:slice}(a) at the point $N+1$,
\[
  \Av_{k_j} f_j = p_j\, y_j + (1 - p_j)\, x_j, \qquad y_j = \Av_{k_j - 1} f_j^1, \quad x_j = \Av_{k_j} f_j^0 .
\]
We verify the hypotheses of Lemma~\ref{lem:onestep-slice} with $E = E_N \ge 0$.
\begin{itemize}
\item $y_j \le x_j$: if $Y \subseteq Z \subseteq [N]$ with $Z = Y \cup \{z\}$, then $f_j(Y \cup \{N+1\}) \le f_j(Y \cup \{z\})$ because $f_j$ is shifted and
$z < N+1$; apply Lemma~\ref{lem:slice}(c).
\item $x_1 + x_2 + x_3 \le 2$: the triple $(f_1^0, f_2^0, f_3^0)$ is $(k_1,k_2,k_3)$-dependent on $[N]$, and $k_1 + k_2 + k_3 = N + 1 - c \le N$. By (E0),
$\sum_j f_j^0(Z_j) \le 2$ for pairwise disjoint $Z_j \in \binom{[N]}{k_j}$, and Lemma~\ref{lem:slice}(b) gives the claim. \emph{This is the only place where
$c \ge 1$ is used.}
\item \eqref{eq:stepIH}: the triple $(f_1^1, f_2^0, f_3^0)$ is $(k_1 - 1, k_2, k_3)$-dependent on $[N]$, because $Z_1 \cup \{N+1\}, Z_2, Z_3$ are pairwise
disjoint if $Z_1, Z_2, Z_3 \subseteq [N]$ are. The sizes satisfy $(k_1 - 1) + k_2 + k_3 + c = N$, so the induction hypothesis gives
$\eh(y_1) + \eh(x_2) + \eh(x_3) \le E_N$; similarly for $j = 2, 3$.
\end{itemize}
Lemma~\ref{lem:onestep-slice} gives $\sum_j \eh(\Av_{k_j}f_j) \le E_N + \frac{500}{3}\frac{c^2}{(N+1)^2} \le E_N + \frac{1500}{(N+1)^2} \le E_{N+1}$,
since $\frac{1}{(N+1)^2} \le \frac1N - \frac1{N+1}$. This proves the claim.

\emph{Removing the typicality condition.} Let $\beta = \delta/2$ and $\omega = \omega_0 + \beta < \frac13$, let $q = e^{-\beta^2}$, and choose
$N_1 \ge 1$ such that $1500/N_1 + 1200\, q^{N_1}/(1-q) < \varepsilon$. Let $f_1, f_2, f_3$ be as in the lemma, and let $\bar f_j = f_j \cdot \ind[\text{typical}]$.
The functions $\bar f_j$ are admissible: typicality is preserved when an element of a set is replaced by a smaller one, and it depends only on $|Z|$ and
$Z \cap [N_0+1,N]$. Since $\bar f_j \le f_j$ and $\eh$ is increasing, $(\bar f_1, \bar f_2, \bar f_3)$ is $(k_1,k_2,k_3)$-dependent. By the claim,
$\sum_j \eh(\Av_{k_j}\bar f_j) \le 1500/N_0$. On the other hand, $k_j/N \ge \omega_0 + \beta$, so by Corollary~\ref{cor:segtail} a uniformly random
$k_j$-subset of $[N]$ is not typical with probability at most $\sum_{M \ge N_0} e^{-\beta^2 M} \le q^{N_0}/(1-q)$. Hence
$\Av_{k_j} f_j \le \Av_{k_j}\bar f_j + q^{N_0}/(1-q)$, and as $\eh$ is $400$-Lipschitz,
\[
  \sum_j \eh(\Av_{k_j} f_j) \le \frac{1500}{N_0} + 1200\,\frac{q^{N_0}}{1-q} < \varepsilon. \qedhere
\]
\end{proof}

\section{Proof of Theorem~\ref{thm:U2}}\label{sec:U2}

\subsection{Two comparisons}

\begin{lemma}\label{lem:Exshift}
Let $m \ge 1$, $i \ge 0$, and let $u, v: 2^{[m]} \to [0,1]$ satisfy $u(S) \le v(T)$ whenever $S \subseteq T$ and $|T| = |S| + i$. Then
$\E u \le \E v + 3i/\sqrt{2m}$.
\end{lemma}

\begin{proof}
For $i = 0$ we have $u \le v$, and there is nothing to prove. Let $i = 1$. Let $w(S) = 3^{-|S|}(2/3)^{m-|S|}$, so that $w(S \cup \{x\}) = w(S)/2$
for $x \notin S$. Counting the pairs $(S, S \cup \{x\})$,
\begin{align*}
  \sum_S w(S)\,\frac{m - |S|}{2}\, u(S) &= \sum_S \sum_{x \notin S} w(S \cup \{x\})\, u(S) \\
  &\le \sum_S \sum_{x \notin S} w(S \cup \{x\})\, v(S \cup \{x\}) = \sum_T w(T)\, |T|\, v(T),
\end{align*}
that is, $\E[\frac{m - |S|}{2} u] \le \E[|S| v]$. Write $\frac{m-|S|}{2} = \frac m3 + \frac{m - 3|S|}{6}$ and $|S| = \frac m3 - \frac{m - 3|S|}{3}$. Since
$0 \le u, v \le 1$, we get $\frac m3 \E u \le \frac m3 \E v + \frac12 \E|m - 3|S||$, and $\E|m - 3|S|| \le (\E(m - 3|S|)^2)^{1/2} = \sqrt{2m}$. This is the
case $i = 1$. For $i \ge 2$ let $u'(T) = \max\{u(S) : S \subseteq T,\ |S| = |T| - i + 1\}$ (and $u'(T) = 0$ if $|T| < i - 1$). Then $u$ and $u'$ satisfy
the hypothesis with $i - 1$, and $u'(T) \le v(T \cup \{x\})$ for $x \notin T$; induction on $i$ completes the proof.
\end{proof}

For the second comparison let $M, N, r$ be integers with $0 \le M \le r \le N$, and identify $[N+M]$ with the disjoint union of a \emph{front} $[M]$ and a
\emph{rest}, the points $M+1, \dots, M+N$, which we identify with $[N]$. For $S \subseteq [M]$ and $Z \subseteq [N]$ let
$J(S,Z) = S \cup \{M + z : z \in Z\}$. For $a: 2^{[N+M]} \to [0,1]$ let
\[
  a_S(Z) = a(J(S,Z)), \qquad d_a(S) = \Av_{r - |S|}\, a_S \qquad (S \subseteq [M]),
\]
the mean of $a$ over the $r$-sets with trace $S$ on the front.

\begin{lemma}\label{lem:AvEx}
Let $\eta' \ge 0$ and suppose that $\bigl|\frac{r-j}{N+i} - \frac13\bigr| \le \eta'$ for all integers $1 \le i \le M$ and $0 \le j \le M$. Then
$\Av_r a \le \E d_a + M\eta'$, where $\Av_r$ is taken over $\binom{[N+M]}{r}$ and $\E$ over $S \subseteq [M]$.
\end{lemma}

\begin{proof}
Induction on $M$; for $M = 0$ both sides are equal. For $M \ge 1$, split at the point $1$. By Lemma~\ref{lem:slice}(a),
$\Av_r a = p\, x + (1-p)\, y$ with $p = r/(N+M)$, $x = \Av_{r-1} a^1$ and $y = \Av_r a^0$, where $a^1, a^0$ are the link and the deletion of $a$ at
the point $1$, functions on a ground set with front $[2,M]$ of size $M - 1$. By~\eqref{eq:Esplit}, $\E d_a = \frac13 \E d_{a^1} + \frac23 \E d_{a^0}$,
where $d_{a^1}$ is formed with $r - 1$ in place of $r$. The hypothesis holds for $a^1$ (with $r - 1$) and for $a^0$, so by induction
$x \le \E d_{a^1} + (M-1)\eta'$ and $y \le \E d_{a^0} + (M-1)\eta'$. Finally $|p - \frac13| \le \eta'$ (take $i = M$, $j = 0$) and $|x - y| \le 1$, so
$px + (1-p)y \le \frac13 x + \frac23 y + \eta'$.
\end{proof}

\subsection{Blind functions on the front}

Let $a: 2^{[N+M]} \to \{0,1\}$ be the indicator function of a shifted up-set, and let $N_0 \le N$. For $Z, Z' \subseteq [N]$ write $Z' \sim Z$ if
$|Z'| = |Z|$ and $Z' \cap [N_0+1,N] = Z \cap [N_0+1,N]$, i.e.\ if $Z'$ arises from $Z$ by rearranging its points inside $[N_0]$. Define
\[
  \mathrm{bl}(S,Z) = \min_{Z' \sim Z} a(J(S,Z')), \qquad g(S) = \Av_{r - |S|}\, \mathrm{bl}(S, \cdot) \qquad (S \subseteq [M],\ Z \subseteq [N]).
\]

\begin{lemma}\label{lem:blind}
\begin{enumerate}[label=(\alph*)]
\item If $S \subseteq T \subseteq [M]$, $Y \subseteq Z \subseteq [N]$ and $|S| + |Z| = |T| + |Y|$, then $\mathrm{bl}(S,Z) \le \mathrm{bl}(T,Y)$.
\item If moreover $|T| = |S| + N_0$, then $a(J(S,Z)) \le \mathrm{bl}(T,Y)$.
\item For every $S$, the function $Z \mapsto \mathrm{bl}(S,Z)$ on $2^{[N]}$ is shifted and blind on $[N_0]$.
\item $g$ is shifted increasing on $2^{[M]}$.
\item If $S \subseteq T \subseteq [M]$ and $|T| = |S| + N_0$, then $d_a(S) \le g(T)$.
\end{enumerate}
\end{lemma}

\begin{proof}
We use Lemma~\ref{lem:dominate}: $a(R) \le a(R')$ whenever every initial segment $[x]$ of $[N+M]$ contains at least as many points of $R'$ as of $R$.

(a) Let $Y' \sim Y$. Choose $Z' \sim Z$ with $Y' \subseteq Z'$: put $Z' \cap [N_0+1, N] = Z \cap [N_0+1, N]$, and let $Z' \cap [N_0]$ be any set of size
$|Z \cap [N_0]| \ge |Y' \cap [N_0]|$ containing $Y' \cap [N_0]$. Initial segments inside the front contain at least as many points of $J(T,Y')$ as of
$J(S,Z')$, because $S \subseteq T$. For $x = M + z$ the difference is
$(|T| + |Y' \cap [z]|) - (|S| + |Z' \cap [z]|) \ge |T| - |S| - |Z' \setminus Y'| = 0$. Hence $\mathrm{bl}(S,Z) \le a(J(S,Z')) \le a(J(T,Y'))$, and taking the
minimum over $Y'$ gives (a).

(b) Let $Y' \sim Y$. Again initial segments inside the front are fine. For $x = M + z$ we compare $|S| + |Z \cap [z]|$ with
$|T| + |Y' \cap [z]| = |S| + N_0 + |Y' \cap [z]|$. If $z \le N_0$, then $|Z \cap [z]| \le N_0$. If $z > N_0$, then $|Y' \cap [z]| = |Y \cap [z]|$ and
$|Z \cap [z]| \le |Y \cap [z]| + |Z \setminus Y| = |Y \cap [z]| + N_0$. So $a(J(S,Z)) \le a(J(T,Y'))$ for all $Y' \sim Y$.

(c) Blindness holds because $\sim$ is an equivalence relation. Let $Z \subseteq [N]$, $z' \in Z$, $z \notin Z$, $z < z'$, and $W = (Z \setminus \{z'\}) \cup \{z\}$.
For $W' \sim W$ we find $Z' \sim Z$ with $a(J(S,Z')) \le a(J(S,W'))$: if $z' \le N_0$, then $W' \sim Z$ and we take $Z' = W'$; in the other two
cases $W'$ arises from $Z'$ by replacing a point by a smaller one, and shiftedness gives the inequality: if $z \le N_0 < z'$, then $W' \cap [N_0] \ne \emptyset$, and we take
$Z' = (W' \setminus \{w\}) \cup \{z'\}$ for some $w \in W' \cap [N_0]$; if $N_0 < z$, then $z \in W'$ and we take $Z' = (W' \setminus \{z\}) \cup \{z'\}$.
Hence $\mathrm{bl}(S,Z) \le \mathrm{bl}(S,W)$.

(d) If $j \in S$, $i \notin S$ and $i < j$, then $J(S,Z')$ is dominated by $J((S \setminus \{j\}) \cup \{i\}, Z')$ for every $Z'$, so
$\mathrm{bl}(S,\cdot) \le \mathrm{bl}((S \setminus\{j\}) \cup \{i\}, \cdot)$ and $g(S) \le g((S \setminus\{j\}) \cup \{i\})$. If $x \notin S$, then by (a)
$\mathrm{bl}(S,Z) \le \mathrm{bl}(S \cup \{x\}, Y)$ whenever $Y \subseteq Z$ and $|Z| = |Y| + 1$, and Lemma~\ref{lem:slice}(c) gives
$g(S) \le g(S \cup \{x\})$.

(e) This follows from (b) and Lemma~\ref{lem:slice}(c), since $|Z| - |Y| = N_0$ for $|Z| = r - |S|$ and $|Y| = r - |T|$.
\end{proof}

\subsection{The core of the proof}

\begin{proposition}\label{prop:core}
For every $\eta > 0$ there are $\theta > 0$ and $r_1$ with the following property. Let $r \ge r_1$, $c \in \{1,2,3\}$, $n = 3r + c$, and let
$\cU \subseteq 2^{[n]}$ be a shifted up-set with $\emptyset \notin \cU$ and $\nu(\cU) \le 2$. If $|\cU \cap \binom{[n]}{r}| \ge (\frac59 - \theta)\binom{n}{r}$,
then $|\cU \cap \binom{[3,n]}{r}| \le \eta \binom{n-2}{r}$.
\end{proposition}

\begin{proof}
\emph{Constants.} Let $t = \min(\frac{1}{20000}, \frac{\eta}{9})$, $\theta = t$, and $\varepsilon = t/L_0$, where $L_0$ is the Lipschitz constant of
$\tG$ from Section~\ref{sec:sliceend}. Let $\omega < \frac13$ be the constant of Lemma~\ref{lem:sliceend}, and let $N_0 = N_1$ be given by
Lemma~\ref{lem:sliceend} for $3\varepsilon$ in place of $\varepsilon$. Choose an integer $m \ge 1$ with $3N_0/\sqrt{2m} \le t$, and put $M = m + 2$.
Finally choose $r_1$ so large that every $r \ge r_1$ satisfies
\[
  r \ge M + N_0, \qquad 4M + 3 \le 6rt/M, \qquad M + 1 \le r(1 - 3\omega).
\]

\emph{Set-up.} Let $r \ge r_1$, $n = 3r + c$ and $N = n - M$; then $N \ge 2r \ge r$. Split $[n]$ into the front $[M]$ and the rest $[M+1,n] \cong [N]$, and
let $a = \ind_\cU$, $\mathrm{bl}$, $g$ and $d_a$ be as above. For $1 \le i \le M$ and $0 \le j \le M$,
\[
  \Bigl|\frac{r-j}{N+i} - \frac13\Bigr| = \frac{|M - c - i - 3j|}{3(N+i)} \le \frac{4M + 3}{6r} \le \frac{t}{M},
\]
so Lemma~\ref{lem:AvEx} applies with $\eta' = t/M$.

\emph{Dependence.} Let $(S_1,S_2,S_3)$ be a partition of $[M]$ and $k_j = r - |S_j|$, so $k_1 + k_2 + k_3 = 3r - M = N - c$. The functions
$f_j = \mathrm{bl}(S_j, \cdot)$ are shifted and blind on $[N_0]$ by Lemma~\ref{lem:blind}(c). They are $(k_1,k_2,k_3)$-dependent: for pairwise disjoint
$Z_j \in \binom{[N]}{k_j}$ the sets $J(S_j, Z_j)$ are pairwise disjoint non-empty members of $2^{[n]}$, so one of them is not in $\cU$, and the
corresponding $f_j(Z_j) = 0$ contributes $\eh(0) = -2$. Moreover $k_j \ge r - M \ge \omega N$, because $N \le 3r + 3$ and $r(1 - 3\omega) \ge M + 1 > M + 3\omega$.
Since $N \ge N_0$, Lemma~\ref{lem:sliceend} gives
\begin{equation}\label{eq:partition}
  \eh(g(S_1)) + \eh(g(S_2)) + \eh(g(S_3)) \le 3\varepsilon .
\end{equation}

\emph{Lowering the potential.} Let $g^-(S) = \tG\bigl(\max(-2, \eh(g(S)) - \varepsilon)\bigr)$. Then $g^-$ is shifted increasing with values in $[0,1]$,
and $g \le g^- + L_0\varepsilon = g^- + t$. We claim that $(g^-,g^-,g^-)$ is $\hH$-dependent. Let $S_1,S_2,S_3 \subseteq [M]$ be pairwise disjoint and
$S_1' = [M] \setminus (S_2 \cup S_3) \supseteq S_1$. By~\eqref{eq:partition} for the partition $(S_1', S_2, S_3)$, the three numbers
$\max(-2, \eh(g(\cdot)) - \varepsilon)$ have sum at most $0$ (if one of them is $-2$, because each is at most $1$). By (E3),
$\hH(g^-(S_1')) + \hH(g^-(S_2)) + \hH(g^-(S_3)) \le 0$, and $g^-(S_1) \le g^-(S_1')$.

\emph{The mean.} By Lemma~\ref{lem:AvEx}, Lemma~\ref{lem:blind}(e) with Lemma~\ref{lem:Exshift} (for $i = N_0$ on $2^{[M]}$), and $g \le g^- + t$,
\[
  \tfrac59 - t \le \Av_r a \le \E d_a + t \le \E g + \frac{3N_0}{\sqrt{2M}} + t \le \E g^- + 3t .
\]
So $\E g^- \ge \frac59 - 4t$ with $4t < \frac{1}{1250}$, and Corollary~\ref{cor:stab} gives $\E[g^-(X)] \le 6t$ for a $\mu$-random $X \subseteq [3,M]$.

\emph{The part avoiding $\{1,2\}$.} Let $a_{00}$ be the restriction of $a$ to $2^{[3,n]}$, a function on a ground set with front $[3,M]$ of size $m$ and the
same rest. Then $\Av_r a_{00} = |\cU \cap \binom{[3,n]}{r}| / \binom{n-2}{r}$, and $d_{a_{00}}(S) = d_a(S)$ for $S \subseteq [3,M]$. Lemma~\ref{lem:AvEx}
(the ratios are those for $i \le m$), Lemma~\ref{lem:blind}(e) with Lemma~\ref{lem:Exshift} on $2^{[3,M]}$, and $g \le g^- + t$ give
\[
  \Av_r a_{00} \le \E_{X \subseteq [3,M]} d_a(X) + t \le \E_X g(X) + \frac{3N_0}{\sqrt{2m}} + t \le \E_X g^-(X) + 3t \le 9t \le \eta. \qedhere
\]
\end{proof}

\subsection{Proof of Theorem~\ref{thm:U2}}

Let $\theta$ and $r_1$ be given by Proposition~\ref{prop:core} for $\eta = \frac{1}{40}$, let $\delta = \min(\frac13, \frac\theta2)$, and let
$r_0 \ge \max(625, r_1, (10/(9\delta))^2)$.

\begin{proposition}\label{prop:U2shifted}
Let $r \ge r_0$ and $n \ge 3r + 1$, and let $\cF \subseteq \binom{[n]}{r}$ be shifted with $\nu(\cF) \le 2$ and $|\cF| \ge \binom{n}{r} - \binom{n-2}{r}$.
Then $\cF$ is the $2$-star on $\{1,2\}$.
\end{proposition}

\begin{proof}
If $n \ge 3r + 10\sqrt r$, this is Proposition~\ref{prop:U1shifted}. Let $3r + 1 \le n < 3r + 10\sqrt r$, define $\cD$, $\cM_i$, $\varphi$, $e$ as in
Section~\ref{sec:nearstar}, and suppose $\cD \ne \emptyset$.

\emph{Many members avoid $\{1,2\}$.} By~\eqref{eq:bookkeeping}, $|\cM_1| + |\cM_2| \le |\cD|$, and by the Near-Star Lemma, $e > \frac{2}{25}$. With $N = n-2$,
\[
  \tfrac{2}{25} < e \le \frac{|\cD|}{\binom{N}{r-1}} = \varphi\,\frac{n - r - 1}{r} \le \frac{12}{5}\,\varphi,
\]
since $n - r - 1 < 2r + 10\sqrt r \le \frac{12}{5} r$ for $r \ge 625$. Hence $\varphi > \frac1{30}$.

\emph{Raising the level.} Let $r' = \lfloor (n-1)/3 \rfloor \ge r$ and $c = n - 3r' \in \{1,2,3\}$, and let $\cU = \cF^\uparrow$, a shifted up-set with
$\emptyset \notin \cU$ and $\nu(\cU) \le 2$. By local LYM (Lemma~\ref{lem:slice}(c)) applied to $\cU$ and to the up-set $\{X \subseteq [3,n] : X \in \cU\}$,
\[
  \frac{|\cU \cap \binom{[n]}{r'}|}{\binom{n}{r'}} \ge \frac{|\cF|}{\binom{n}{r}} \ge 1 - \frac{\binom{n-2}{r}}{\binom{n}{r}}, \qquad
  \frac{|\cU \cap \binom{[3,n]}{r'}|}{\binom{n-2}{r'}} \ge \frac{|\cD|}{\binom{n-2}{r}} = \varphi > \frac1{30}.
\]
Since $10\sqrt r \le 9\delta r$, we have $n \le 3r(1 + 3\delta)$, hence $r/n \ge \frac13 - \delta$, and
$\binom{n-2}{r}/\binom{n}{r} = \frac{(n-r)(n-r-1)}{n(n-1)} \le (\frac23 + \delta)^2 \le \frac49 + 2\delta$. So the first density is at least
$\frac59 - 2\delta \ge \frac59 - \theta$. Since $r' \ge r \ge r_1$ and $n = 3r' + c$, Proposition~\ref{prop:core} shows that the second density is at most
$\frac1{40}$, a contradiction. Hence $\cD = \emptyset$, and $\cF$ is the $2$-star on $\{1,2\}$.
\end{proof}

\begin{proof}[Proof of Theorem~\ref{thm:U2}]
As in the proof of Theorem~\ref{thm:U1}, with Proposition~\ref{prop:U2shifted} in place of Proposition~\ref{prop:U1shifted}; Lemma~\ref{lem:pullback}
applies since $n \ge 3r$.
\end{proof}

\begin{remark}
The constants above are computable in principle: $L_0$ and $L_1$ can be taken to be explicit bounds for $|\tG'|$ and $|\tG''|$ on $[-2,1]$ (for
instance, the sum of the absolute values of the coefficients of these polynomials in the variable $x = t + 2 \in [0,3]$, weighted by the powers of $3$),
and then $C$, $\omega$, $N_1$, $m$, $r_1$ and $r_0$ are determined by the explicit inequalities in the proofs. Hence $r_0$ is effective, but the resulting
value is far beyond any range where a direct verification could be attempted. Effectivity is not part of the formal statement: the formalisation obtains
these constants by compactness and limit arguments, and \texttt{UniformEMC.U2} asserts only the existence of $r_0$.
\end{remark}

\section{Concluding remarks}\label{sec:remarks}

\emph{Small and medium $r$.} Theorems~\ref{thm:U1} and~\ref{thm:U2} leave open the window $3r + 1 \le n < 3r + 10\sqrt r$ for $r < r_0$; the cases
$r \le 3$ are classical~\cite{EG1959,Frankl2017} and $r \in \{4,5,6\}$ are covered by~\cite{BenceMuk2026r456}. The window reduces to the single values
$n = 3r+1$. Indeed, let $m(n,r)$ be the largest size of a family in $\binom{[n]}{r}$ with $\nu \le 2$, and let $\cF$ be an extremal family, which we may
take shifted. The families $\{S \in \cF : n \notin S\}$ and $\{S \setminus \{n\} : n \in S \in \cF\}$ have matching number at most $2$; for the second
one this uses $n \ge 3r$: if it had three pairwise disjoint members, one of them could keep the point $n$ and the other two could receive two of the
$n - 1 - 3(r-1) \ge 2$ unused points, which by shiftedness gives three pairwise disjoint members of $\cF$. Hence $m(n,r) \le m(n-1,r) + m(n-1,r-1)$,
and since the star bound satisfies the same recursion with equality, \eqref{eq:EMC2} for $(n-1,r)$ and $(n-1,r-1)$ implies \eqref{eq:EMC2} for $(n,r)$ when
$r \ge 2$ and $n \ge 3r + 2$ (for $r = 1$, \eqref{eq:EMC2} holds trivially, since three distinct singletons are pairwise disjoint). By induction, \eqref{eq:EMC2} for all $r$ and $n$ follows from the cases $n = 3r+1$. An explicit, moderate value of $r_0$ would reduce the
conjecture for $s = 2$ to a finite (if large) computation.

\emph{The near-diagonal region of Cs\'oka's problem.} For $\frac13 < p < t < \frac12$ the bound $1 - (1-p)^2$ is false in general: at $(p,t) = (0.38, 0.4)$,
five stakes of $\frac15$ win with probability $\Prob(\Bin(5, 0.38) \ge 2) > 0.6276$, while $1 - 0.62^2 = 0.6156$.

\emph{More disjoint sets.} The potential lemma (Theorem~\ref{thm:potential}) extends verbatim to families without $s+1$ pairwise disjoint members, with
$s+1$ slots instead of three and $H: [0,1] \to [-s,1]$. Whether suitable potentials exist up to the sharp threshold $p = 1/(s+1)$ for $s \ge 3$ is open.

\emph{The role of the computer.} The numerical content of the proofs consists of the three potentials and the tables; all of them were found by numerical
optimisation and then rounded to rationals. We do not know a conceptual reason why a polynomial of degree~$8$ suffices for the closure inequality, nor
a hand proof of (K). It would be interesting to find one.

\appendix
\section{Certificate data}\label{app:data}

This appendix lists the numerical data used in the Facts. They are also contained, in machine-readable form, in the ancillary files
\texttt{cert\_main.json}, \texttt{cert\_gapped.json} and \texttt{cert\_end.json}, from which the tables below were generated by the script
\texttt{make\_tables.py}. The remaining parts of the certificates (the choice of a bound for each triangle and kind, the rectangles of
Fact~\ref{fact:small} and the segments of Fact~\ref{fact:seg}) are given in the Lean files \texttt{lean\_p\_biased/Certificate.lean}, \texttt{lean\_uniform/Certificate.lean} and
\texttt{lean\_uniform/EndCertificate.lean}, also among the ancillary files. The script \texttt{check\_onestep.py} re-checks Lemmas~\ref{lem:onestep} and~\ref{lem:rootbounds} in exact rational arithmetic
by enumerating the vertices of the polytopes of all kinds; it also confirms that the polytopes of the four kinds with two special children are empty.

\emph{One-step bounds.} Tables~\ref{tab:bounds} and~\ref{tab:hbounds} list, for each kind $\kappa_i$, the bounds of Lemma~\ref{lem:onestep} as integers
$(A',B',K')$, with $\alpha = A'/\mathsf N$, $\beta = B'/\mathsf N$, $\gamma = K'/(\mathsf N\mathsf D)$; the decimal columns are rounded and only for orientation.
Each row asserts~\eqref{eq:affine} for the plane named in the second column. The marked rows are the bounds $(\alpha_i,\beta_i,\gamma_i)$ of
Facts~\ref{fact:seg} and~\ref{fact:diag}. Table~\ref{tab:root} lists the root bounds of Lemma~\ref{lem:rootbounds}.

\emph{Large steps.} Tables~\ref{tab:phi} and~\ref{tab:hphi} list the integers $T_{a,k}$. For Fact~\ref{fact:cells} the certificate (in the
files \texttt{Certificate.lean}, lists \texttt{hU}, \texttt{hL}, \texttt{hE}) names, for each triangle of $\mathcal T$ and each kind, the index of a bound of the
list of that kind; for eight triangles of the main potential and two of the
gapped potential one of the kinds requires a subdivision of the triangle into two or three parts by cuts through a vertex, given by rational
parameters in the field \texttt{cuts} of the certificate files (the gapped certificate contains two further entries in this field, for the triangles
with $(a,k) = (8,12)$ and $(8,13)$, which are not used by the check).

\emph{Small steps.} Fact~\ref{fact:small} is checked on thirteen rectangles for the main potential and twelve for the gapped one. Each rectangle
is a product of an interval of $r$ (contained in $[0,\frac14]$ or in $[\frac14,\frac12]$) and an interval with integer end points for $8(s+2)$ (used
when $s \le 0$) or for $8(s+r+2)$ (used when $s \ge 0$); together they cover $\{(s,r) : 0 \le r \le \frac12,\ -2 \le s \le 1 - r\}$. On each rectangle
$3G(\lambda(r)(s + r/3)) - G(s+r) - 2G(s) \ge 0$ is a polynomial inequality in two variables.

\emph{The end potential.} Table~\ref{tab:E2} lists the six slabs of the certificate for (E2), and Table~\ref{tab:ZX} the tables for (E0) and (E3). For each
slab, the boxes and the affine functions $\ell(t) = (l_0 + l_1(t+2))/1000$ are given in the field \texttt{boxes} of \texttt{cert\_end.json}; there are
$32$ boxes in total.

\begin{table}[ht]
\centering\footnotesize
\begin{tabular}{@{}cc rrr rrr@{}}
\toprule
kind & plane & $A'$ & $B'$ & $K'$ & $\alpha = A'/\mathsf N$ & $\beta = B'/\mathsf N$ & $\gamma = K'/(\mathsf N \mathsf D)$ \\
\midrule
$\kappa_0$ (0,0) & $Y_0$ & 25600000 & 51200000 & 0 & 0.333333 & 0.666667 & 0.00000000 \\
$\kappa_0$ (0,0) & $Y_1$ & 18716160 & 87037440 & 29913410700000 & 0.243700 & 1.133300 & 0.04327750 \\
$\kappa_0$ (0,0) & $Y_2$ & 24076800 & 73290240 & 3677184000000 & 0.313500 & 0.954300 & 0.00532000 \\
\addlinespace[2pt]
$\kappa_1$ (0,1) & $Y_0$ & 25600000 & 70030848 & $-$27275501599302 & 0.333333 & 0.911860 & $-$0.03946108 \\
$\kappa_1$ (0,1) & $Y_0$ & 35326464 & 30118656 & $-$11728566479019 & 0.459980$^{*}$ & 0.392170 & $-$0.01696841 \\
$\kappa_1$ (0,1) & $Y_1$ & 18716160 & 119049984 & $-$16456264628391 & 0.243700 & 1.550130 & $-$0.02380825 \\
$\kappa_1$ (0,1) & $Y_2$ & 24076800 & 100247040 & $-$35368790986710 & 0.313500 & 1.305300 & $-$0.05117013 \\
\addlinespace[2pt]
$\kappa_2$ (0,2) & $Y_0$ & 25600000 & 54439680 & $-$2606571878400 & 0.333333 & 0.708850 & $-$0.00377108 \\
$\kappa_2$ (0,2) & $Y_0$ & 31453440 & 35768064 & $-$1712574904320 & 0.409550$^{*}$ & 0.465730 & $-$0.00247768 \\
$\kappa_2$ (0,2) & $Y_1$ & 18716160 & 92544000 & 25482403980000 & 0.243700 & 1.205000 & 0.03686690 \\
$\kappa_2$ (0,2) & $Y_2$ & 24076800 & 77927424 & $-$53981061120 & 0.313500 & 1.014680 & $-$0.00007810 \\
\addlinespace[2pt]
$\kappa_3$ (1,0) & $Y_0$ & 35016192 & 28582656 & $-$13638291930558 & 0.455940$^{*}$ & 0.372170 & $-$0.01973133 \\
$\kappa_3$ (1,0) & $Y_0$ & 15058944 & 51200256 & 37909085437944 & 0.196080 & 0.666670 & 0.05484532 \\
$\kappa_3$ (1,0) & $Y_1$ & 11009280 & 87037440 & 57632756236155 & 0.143350 & 1.133300 & 0.08338072 \\
$\kappa_3$ (1,0) & $Y_2$ & 14162688 & 73290240 & 39333859548813 & 0.184410 & 0.954300 & 0.05690663 \\
$\kappa_3$ (1,0) & $Y_2$ & 32932608 & 52018944 & $-$9149985642267 & 0.428810 & 0.677330 & $-$0.01323783 \\
\addlinespace[2pt]
$\kappa_4$ (2,0) & $Y_0$ & 27219456 & 42291456 & $-$1302962657280 & 0.354420$^{*}$ & 0.550670 & $-$0.00188507 \\
$\kappa_4$ (2,0) & $Y_0$ & 17883648 & 51200256 & 25487730524160 & 0.232860 & 0.666670 & 0.03687461 \\
$\kappa_4$ (2,0) & $Y_1$ & 13074432 & 87037440 & 48550962889440 & 0.170240 & 1.133300 & 0.07024156 \\
$\kappa_4$ (2,0) & $Y_2$ & 16819968 & 73290240 & 27644704220160 & 0.219010 & 0.954300 & 0.03999523 \\
\bottomrule
\end{tabular}
\caption{One-step bounds for the main potential $(G,Y)$: the list $\mathcal B_i$ of the kind $\kappa_i$ consists of the triples $(\alpha,\beta,\gamma)$ in its rows ($\mathsf N = 76800000$, $\mathsf D = 9\cdot 10^6$). The column `plane' names the plane $Y_i$ of the parent that the row bounds. Marked rows ($^*$) are the bounds of Facts~\ref{fact:seg} and~\ref{fact:diag}.}
\label{tab:bounds}
\end{table}

\begin{table}[ht]
\centering\footnotesize
\begin{tabular}{@{}cc rrr rrr@{}}
\toprule
kind & plane & $A'$ & $B'$ & $K'$ & $\alpha = A'/\mathsf N$ & $\beta = B'/\mathsf N$ & $\gamma = K'/(\mathsf N \mathsf D)$ \\
\midrule
$\kappa_0$ (0,0) & $\widehat Y_0$ & 100000 & 200000 & 0 & 0.333333 & 0.666667 & 0.00000000 \\
$\kappa_0$ (0,0) & $\widehat Y_1$ & 72994 & 353800 & 34728140000 & 0.243313 & 1.179333 & 0.03858682 \\
$\kappa_0$ (0,0) & $\widehat Y_0$ & 95523 & 209374 & 4341346900 & 0.318410 & 0.697913 & 0.00482372 \\
$\kappa_0$ (0,0) & $\widehat Y_2$ & 95906 & 285224 & 2700287200 & 0.319687 & 0.950747 & 0.00300032 \\
\addlinespace[2pt]
$\kappa_1$ (0,1) & $\widehat Y_0$ & 95523 & 273994 & $-$24345725800 & 0.318410 & 0.913313 & $-$0.02705081 \\
$\kappa_1$ (0,1) & $\widehat Y_0$ & 135413 & 118357 & $-$12391977900 & 0.451377$^{*}$ & 0.394523 & $-$0.01376886 \\
$\kappa_1$ (0,1) & $\widehat Y_1$ & 76416 & 453621 & $-$16084118700 & 0.254720 & 1.512070 & $-$0.01787124 \\
$\kappa_1$ (0,1) & $\widehat Y_0$ & 100000 & 261728 & $-$27402921600 & 0.333333 & 0.872427 & $-$0.03044769 \\
\addlinespace[2pt]
$\kappa_2$ (0,2) & $\widehat Y_0$ & 100000 & 208538 & $-$1876842000 & 0.333333 & 0.695127 & $-$0.00208538 \\
$\kappa_2$ (0,2) & $\widehat Y_1$ & 72994 & 368903 & 31408083000 & 0.243313 & 1.229677 & 0.03489787 \\
$\kappa_2$ (0,2) & $\widehat Y_0$ & 120525 & 142328 & $-$1280952000 & 0.401750 & 0.474427 & $-$0.00142328 \\
$\kappa_2$ (0,2) & $\widehat Y_0$ & 95523 & 218312 & 2376538900 & 0.318410 & 0.727707 & 0.00264060 \\
$\kappa_2$ (0,2) & $\widehat Y_0$ & 108900 & 179700 & $-$1498300000 & 0.363000$^{*}$ & 0.599000 & $-$0.00166478 \\
\addlinespace[2pt]
$\kappa_3$ (1,0) & $\widehat Y_0$ & 59178 & 200000 & 46925283000 & 0.197260 & 0.666667 & 0.05213920 \\
$\kappa_3$ (1,0) & $\widehat Y_0$ & 130864 & 118021 & $-$13701460800 & 0.436213$^{*}$ & 0.393403 & $-$0.01522385 \\
$\kappa_3$ (1,0) & $\widehat Y_2$ & 57938 & 281042 & 46702143000 & 0.193127 & 0.936807 & 0.05189127 \\
\addlinespace[2pt]
$\kappa_4$ (2,0) & $\widehat Y_0$ & 71164 & 200000 & 30147004000 & 0.237213 & 0.666667 & 0.03349667 \\
$\kappa_4$ (2,0) & $\widehat Y_0$ & 104269 & 168517 & $-$938421000 & 0.347563$^{*}$ & 0.561723 & $-$0.00104269 \\
\bottomrule
\end{tabular}
\caption{One-step bounds for the gapped potential $(\widehat G,\widehat Y)$ ($\mathsf N = 300000$, $\mathsf D = 3\cdot 10^6$). Marked rows ($^*$) are the bounds of Fact~\ref{fact:seg}.}
\label{tab:hbounds}
\end{table}

\begin{table}[ht]
\centering\footnotesize
\begin{tabular}{@{}c rrr rrr@{}}
\toprule
kind & $A'$ & $B'$ & $K'$ & $A = A'/\mathsf N$ & $B = B'/\mathsf N$ & $K = K'/(\mathsf N\mathsf D)$ \\
\midrule
$\kappa_0$ (0,0) & 102918 & 197015 & 201000000 & 0.343060 & 0.656717 & 0.00022333 \\
$\kappa_1$ (0,1) & 103124 & 116591 & 84209485415 & 0.343747 & 0.388637 & 0.09356609 \\
$\kappa_2$ (0,2) & 123203 & 140204 & $-$1260556000 & 0.410677 & 0.467347 & $-$0.00140062 \\
$\kappa_3$ (1,0) & 60906 & 197015 & 48491795800 & 0.203020 & 0.656717 & 0.05387977 \\
$\kappa_4$ (2,0) & 107526 & 164409 & $-$965592000 & 0.358420 & 0.548030 & $-$0.00107288 \\
\bottomrule
\end{tabular}
\caption{The root bounds of Lemma~\ref{lem:rootbounds} ($\mathsf N = 300000$, $\mathsf D = 3\cdot 10^6$).}
\label{tab:root}
\end{table}

\begin{table}[ht]
\centering\footnotesize
\begin{tabular}{@{}c c c c@{}}
\toprule
slab & $\rho \in$ & $k$ & $1000\,\nu(\rho)$ \\
\midrule
0 & $[0, 1/10]$ & $253/500$ & 0 \\
1 & $[1/10, 1/5]$ & $487/1000$ & 0 \\
2 & $[1/5, 2/5]$ & $57/125$ & 0 \\
3 & $[2/5, 3/5]$ & $553/1000$ & $98 - 464\rho + 714\rho^2$ \\
4 & $[3/5, 9/10]$ & $133/250$ & $231 - 925\rho + 1070\rho^2$ \\
5 & $[9/10, 6/5]$ & $261/500$ & $-1152 + 1911\rho - 395\rho^2$ \\
\bottomrule
\end{tabular}
\caption{The slabs of the certificate for (E2): $k$ and $\nu(\rho)$ in~\eqref{eq:good}.}
\label{tab:E2}
\end{table}

\begin{table}[ht]
\centering\scriptsize
\setlength{\tabcolsep}{2pt}
\begin{tabular}{@{}lrrrrrrrrrrrrr@{}}
\toprule
$i$ & 0 & 1 & 2 & 3 & 4 & 5 & 6 & 7 & 8 & 9 & 10 & 11 & 12 \\
\midrule
$Z_i$ & 0 & 1072 & 2048 & 2240 & 2640 & 3248 & 4160 & 5712 & 8512 & 13408 & 21328 & 33072 & 49088 \\
$X_i$ & 0 & 9824 & 14192 & 21040 & 32672 & 48192 & 67744 & 94144 & 130256 & 175472 & 225856 & 277792 & 329216 \\
\midrule
$i$ & 13 & 14 & 15 & 16 & 17 & 18 & 19 & 20 & 21 & 22 & 23 & 24 & \\
\midrule
$Z_i$ & 69312 & 93120 & 119344 & 146592 & 173104 & 197360 & 218032 & 234624 & 246944 & 255552 & 260656 & 262144 & \\
$X_i$ & 379680 & 428960 & 477696 & 524144 & 570560 & 614048 & 655840 & 693888 & 727488 & 754528 & 776528 & 786432 & \\
\bottomrule
\end{tabular}
\caption{The tables for (E0) and (E3).}
\label{tab:ZX}
\end{table}

\begin{table}[p]
\centering\tiny
\setlength{\tabcolsep}{1.6pt}
\resizebox{\textwidth}{!}{%
\begin{tabular}{@{}rrrrrrrrrrrrrrrrrrrrrr@{}}
\toprule
$a$ & \multicolumn{21}{l}{$T_{a,k}$ for $k = \min(a+4,24), \dots, 24$} \\
\midrule
0 & 72922 & 94415 & 123726 & 148864 & 172681 & 197513 & 220029 & 244059 & 262144 & 278680 & 296398 & 310960 & 328840 & 340252 & 356401 & 360318 & 368845 & 376689 & 382996 & 389234 & 393216 \\
1 & 98508 & 122215 & 152290 & 172747 & 197425 & 221378 & 252949 & 267983 & 279682 & 300470 & 315251 & 330880 & 345088 & 359871 & 368991 & 378866 & 385073 & 390650 & 393211 & 397187 &  \\
2 & 136309 & 156827 & 170055 & 199769 & 225167 & 246774 & 275094 & 286600 & 301471 & 322260 & 337041 & 347084 & 358274 & 373853 & 377497 & 390866 & 393211 & 395771 & 403425 &  &  \\
3 & 164814 & 189522 & 203327 & 231143 & 248386 & 283908 & 296883 & 308390 & 325942 & 342845 & 351290 & 368874 & 380056 & 389180 & 393211 & 395556 & 401348 & 409732 &  &  &  \\
4 & 191144 & 209306 & 240561 & 255372 & 288221 & 306348 & 313133 & 332861 & 348929 & 364634 & 373009 & 382316 & 393211 & 397242 & 408925 & 407555 & 417576 &  &  &  &  \\
5 & 222399 & 240030 & 260318 & 289876 & 312930 & 325289 & 337605 & 355847 & 369940 & 382316 & 393211 & 404106 & 406366 & 412568 & 417430 & 426103 &  &  &  &  &  \\
6 & 253653 & 270589 & 289978 & 310652 & 337823 & 349202 & 361578 & 381264 & 393211 & 404106 & 413413 & 417548 & 428148 & 426551 & 430020 &  &  &  &  &  &  \\
7 & 285072 & 301241 & 318884 & 339190 & 358168 & 373202 & 388518 & 404106 & 415000 & 421787 & 435132 & 439337 & 441334 & 446170 &  &  &  &  &  &  &  \\
8 & 316479 & 332648 & 348348 & 366321 & 384598 & 399559 & 415340 & 426948 & 436307 & 443577 & 449381 & 455542 & 457581 &  &  &  &  &  &  &  &  \\
9 & 347130 & 363001 & 379220 & 395408 & 411090 & 425146 & 439112 & 450553 & 457947 & 464162 & 471171 & 475461 &  &  &  &  &  &  &  &  &  \\
10 & 378321 & 392215 & 408135 & 424323 & 439504 & 451715 & 463565 & 474405 & 480576 & 485952 & 490023 &  &  &  &  &  &  &  &  &  &  \\
11 & 410094 & 422448 & 435916 & 451426 & 465800 & 478011 & 489538 & 499822 & 506740 & 507741 &  &  &  &  &  &  &  &  &  &  &  \\
12 & 440999 & 453354 & 465800 & 475626 & 489538 & 501065 & 511328 & 518439 & 524288 &  &  &  &  &  &  &  &  &  &  &  &  \\
13 & 471905 & 483237 & 494770 & 503918 & 512471 & 522750 & 530130 & 535976 &  &  &  &  &  &  &  &  &  &  &  &  &  \\
14 & 503160 & 512954 & 523464 & 531698 & 539573 & 547421 & 550012 &  &  &  &  &  &  &  &  &  &  &  &  &  &  \\
15 & 534429 & 543408 & 552380 & 560112 & 566675 & 570723 &  &  &  &  &  &  &  &  &  &  &  &  &  &  &  \\
16 & 565520 & 574060 & 581969 & 588418 & 593777 &  &  &  &  &  &  &  &  &  &  &  &  &  &  &  &  \\
17 & 596775 & 604783 & 611665 & 616832 &  &  &  &  &  &  &  &  &  &  &  &  &  &  &  &  &  \\
18 & 628181 & 635423 & 641254 &  &  &  &  &  &  &  &  &  &  &  &  &  &  &  &  &  &  \\
19 & 659600 & 666146 &  &  &  &  &  &  &  &  &  &  &  &  &  &  &  &  &  &  &  \\
20 & 690855 &  &  &  &  &  &  &  &  &  &  &  &  &  &  &  &  &  &  &  &  \\
21 & 717185 &  &  &  &  &  &  &  &  &  &  &  &  &  &  &  &  &  &  &  &  \\
22 & 740171 &  &  &  &  &  &  &  &  &  &  &  &  &  &  &  &  &  &  &  &  \\
23 & 764642 &  &  &  &  &  &  &  &  &  &  &  &  &  &  &  &  &  &  &  &  \\
24 & 786432 &  &  &  &  &  &  &  &  &  &  &  &  &  &  &  &  &  &  &  &  \\
\bottomrule
\end{tabular}}
\caption{The table $T_{a,k}$ of the main potential, row $a$, columns $k = \min(a+4,24), \dots, 24$; $T_{a,k} = 2^{18}(\varphi_T + 2)$.}
\label{tab:phi}
\end{table}

\begin{table}[p]
\centering\tiny
\setlength{\tabcolsep}{1.6pt}
\resizebox{\textwidth}{!}{%
\begin{tabular}{@{}rrrrrrrrrrrrrrrrrrrrrr@{}}
\toprule
$a$ & \multicolumn{21}{l}{$T_{a,k}$ for $k = \min(a+4,24), \dots, 24$} \\
\midrule
0 & 76978 & 90851 & 125014 & 153385 & 178017 & 202849 & 224616 & 252046 & 263886 & 280235 & 292613 & 310378 & 323846 & 343360 & 350720 & 367397 & 375373 & 382523 & 382953 & 390863 & 393212 \\
1 & 100864 & 125524 & 143802 & 177996 & 202761 & 225589 & 244512 & 268266 & 285055 & 301499 & 315385 & 327452 & 341775 & 358487 & 368641 & 379859 & 386360 & 387338 & 393212 & 395561 &  \\
2 & 136965 & 159468 & 177212 & 200126 & 226999 & 245908 & 275427 & 287428 & 306863 & 323916 & 334792 & 352595 & 363039 & 375854 & 381635 & 390287 & 393212 & 399087 & 403472 &  &  \\
3 & 164254 & 188901 & 205901 & 223572 & 250812 & 283007 & 296243 & 309235 & 329056 & 345397 & 356280 & 368816 & 373684 & 384172 & 393212 & 396138 & 400064 & 403902 &  &  &  \\
4 & 191542 & 209572 & 240838 & 254040 & 286782 & 306775 & 317909 & 332426 & 352995 & 366697 & 374436 & 386548 & 393212 & 402252 & 403420 & 406565 & 411052 &  &  &  &  \\
5 & 222808 & 240290 & 260530 & 290349 & 312432 & 317932 & 336974 & 350647 & 367573 & 386748 & 393212 & 397643 & 412741 & 410570 & 417784 & 419028 &  &  &  &  &  \\
6 & 253684 & 271263 & 290308 & 311719 & 339056 & 342124 & 357026 & 372037 & 385129 & 398872 & 409775 & 417609 & 423386 & 427938 & 435705 &  &  &  &  &  &  \\
7 & 285105 & 301560 & 319095 & 339221 & 352268 & 367698 & 382807 & 395648 & 406653 & 416472 & 430144 & 433829 & 444650 & 443064 &  &  &  &  &  &  &  \\
8 & 316806 & 332849 & 349248 & 366809 & 379560 & 393820 & 407257 & 419410 & 426955 & 434100 & 451633 & 455318 & 462579 &  &  &  &  &  &  &  &  \\
9 & 347503 & 362915 & 379314 & 395117 & 405425 & 418937 & 432309 & 442775 & 448032 & 458366 & 468236 & 474573 &  &  &  &  &  &  &  &  &  \\
10 & 378335 & 392893 & 408662 & 424464 & 439688 & 450897 & 462821 & 468611 & 472375 & 479801 & 487774 &  &  &  &  &  &  &  &  &  &  \\
11 & 409425 & 422427 & 435915 & 450729 & 465953 & 478179 & 490004 & 498997 & 501369 & 506190 &  &  &  &  &  &  &  &  &  &  &  \\
12 & 441100 & 453424 & 465953 & 477205 & 488567 & 500208 & 510997 & 518159 & 522538 &  &  &  &  &  &  &  &  &  &  &  &  \\
13 & 472097 & 483462 & 494377 & 504641 & 514055 & 522822 & 530412 & 534379 &  &  &  &  &  &  &  &  &  &  &  &  &  \\
14 & 503267 & 513287 & 523243 & 531894 & 540320 & 547339 & 549827 &  &  &  &  &  &  &  &  &  &  &  &  &  &  \\
15 & 534511 & 543302 & 552591 & 560201 & 566584 & 571856 &  &  &  &  &  &  &  &  &  &  &  &  &  &  &  \\
16 & 565394 & 573999 & 581939 & 588192 & 592849 &  &  &  &  &  &  &  &  &  &  &  &  &  &  &  &  \\
17 & 596659 & 604649 & 611603 & 616499 &  &  &  &  &  &  &  &  &  &  &  &  &  &  &  &  &  \\
18 & 628025 & 635282 & 640951 &  &  &  &  &  &  &  &  &  &  &  &  &  &  &  &  &  &  \\
19 & 659392 & 666009 &  &  &  &  &  &  &  &  &  &  &  &  &  &  &  &  &  &  &  \\
20 & 690657 &  &  &  &  &  &  &  &  &  &  &  &  &  &  &  &  &  &  &  &  \\
21 & 717946 &  &  &  &  &  &  &  &  &  &  &  &  &  &  &  &  &  &  &  &  \\
22 & 741434 &  &  &  &  &  &  &  &  &  &  &  &  &  &  &  &  &  &  &  &  \\
23 & 764625 &  &  &  &  &  &  &  &  &  &  &  &  &  &  &  &  &  &  &  &  \\
24 & 786432 &  &  &  &  &  &  &  &  &  &  &  &  &  &  &  &  &  &  &  &  \\
\bottomrule
\end{tabular}}
\caption{The table $T_{a,k}$ of the gapped potential (same layout).}
\label{tab:hphi}
\end{table}

\section{The formal verification}\label{app:lean}

The results of this paper (Theorems~\ref{thm:U1}, \ref{thm:U2}, \ref{thm:M}, Corollaries~\ref{cor:EMC2}, \ref{cor:csoka}, \ref{cor:frac}, the
lemmas on which they rely, the remark after the Slice End Lemma, and the reduction and the counterexample in Section~\ref{sec:remarks}) have been
formalised in Lean~4 (version \texttt{v4.37.0-rc1}) with Mathlib~\cite{Lean4,mathlib}, in two packages:
\texttt{lean\_p\_biased} (shifting, the potential method for families, the main potential, Section~\ref{sec:thmM},
Corollaries~\ref{cor:csoka} and~\ref{cor:frac}, and the counterexample of Section~\ref{sec:remarks} in the file \texttt{Remarks.lean}) and
\texttt{lean\_uniform} (the rest of Section~\ref{sec:prelim}, the potential method for functions, the gapped potential,
Sections~\ref{sec:stability}--\ref{sec:U2}, and, in the file \texttt{Corollary.lean}, Corollary~\ref{cor:EMC2}, the case $r = 1$ of
Theorem~\ref{thm:U1}, the remark after the Slice End Lemma and the reduction in Section~\ref{sec:remarks}). The reduction is formalised as the
inductive step \texttt{emc2\_step} and as \texttt{emc2\_of\_diagonal}, which derives \eqref{eq:EMC2} for all $r$ and $n$ from the cases $n = 3r+1$. Each
package is self-contained apart from Mathlib. Both are available at \url{https://github.com/bence-muk/emc-three-disjoint}, and a copy is included in the
ancillary files. The formal statements of the main results are displayed below. Theorems~\ref{thm:U1} and~\ref{thm:U2} are stated with Mathlib notions only (the
equality clause of \texttt{U2} has no guard $2 \le r$, which is automatic for large $r$), and so is Corollary~\ref{cor:EMC2}, which is
\texttt{UniformEMC.EMC\_all\_n}; for $n = 3r$ its proof formalises the averaging argument behind Kleitman's bound. Theorem~\ref{thm:M} is \texttt{FullEMC.emc\_p\_le\_third}
together with \texttt{FullEMC.emc\_eq\_iff}, and Corollaries~\ref{cor:csoka} and~\ref{cor:frac} are \texttt{csoka}, \texttt{csoka\_eq\_iff},
\texttt{csoka\_countable} and \texttt{fractional\_emc}. These use the short definitions \texttt{muP}, \texttt{NoThreeDisjoint}, \texttt{starOn},
\texttt{piP}, \texttt{IsFracMatching} and \texttt{nuStar}, which are displayed as well; in addition \texttt{FullEMC.muP\_eq\_setBernoulli} shows
that \texttt{muP} is Mathlib's law of a $p$-random subset, and \texttt{FullEMC.noThreeDisjoint\_iff\_nu} that \texttt{NoThreeDisjoint} means
$\nu \le 2$. In \texttt{csoka\_countable}, the random variables $\xi_i$ are independent and take the values $1$ and $0$ with probabilities $p$ and
$1-p$. (In the display, $\bigsqcup$ stands for Mathlib's indexed supremum. The section variables are \texttt{\{m : $\mathbb N$\}} for the declarations
on \texttt{Fin m}, \texttt{\{$\iota$ : Type*\} [Fintype $\iota$] [DecidableEq $\iota$]} for \texttt{IsFracMatching} and \texttt{nuStar}, and
\texttt{\{$\Omega$ : Type*\} [MeasurableSpace $\Omega$]} for \texttt{csoka\_countable}.)
\begin{alltt}\scriptsize
-- lean_uniform/Main.lean
theorem UniformEMC.U1 (r n : \(\mathbb{N}\)) (hr : 1 \(\le\) r) (hn : (3 * r : \(\mathbb{R}\)) + 10 * Real.sqrt r \(\le\) n)
    (F : Finset (Finset (Fin n))) (hF : \(\forall\) S \(\in\) F, S.card = r)
    (h : \(\neg\) \(\exists\) X \(\in\) F, \(\exists\) Y \(\in\) F, \(\exists\) Z \(\in\) F, X \(\ne\) Y \(\wedge\) X \(\ne\) Z \(\wedge\) Y \(\ne\) Z \(\wedge\)
          Disjoint X Y \(\wedge\) Disjoint X Z \(\wedge\) Disjoint Y Z) :
    F.card \(\le\) n.choose r - (n - 2).choose r \(\wedge\)
      (2 \(\le\) r \(\to\) (F.card = n.choose r - (n - 2).choose r \(\leftrightarrow\)
        \(\exists\) u v : Fin n, u \(\ne\) v \(\wedge\) F = univ.filter fun S => S.card = r \(\wedge\) (u \(\in\) S \(\vee\) v \(\in\) S)))

theorem UniformEMC.U2 : \(\exists\) r\(\sb{0}\) : \(\mathbb{N}\), \(\forall\) r \(\ge\) r\(\sb{0}\), \(\forall\) n \(\ge\) 3 * r + 1, \(\forall\) F : Finset (Finset (Fin n)),
    (\(\forall\) S \(\in\) F, S.card = r) \(\to\)
    (\(\neg\) \(\exists\) X \(\in\) F, \(\exists\) Y \(\in\) F, \(\exists\) Z \(\in\) F, X \(\ne\) Y \(\wedge\) X \(\ne\) Z \(\wedge\) Y \(\ne\) Z \(\wedge\)
          Disjoint X Y \(\wedge\) Disjoint X Z \(\wedge\) Disjoint Y Z) \(\to\)
    F.card \(\le\) n.choose r - (n - 2).choose r \(\wedge\)
      (F.card = n.choose r - (n - 2).choose r \(\leftrightarrow\)
        \(\exists\) u v : Fin n, u \(\ne\) v \(\wedge\) F = univ.filter fun S => S.card = r \(\wedge\) (u \(\in\) S \(\vee\) v \(\in\) S))

-- lean_uniform/Corollary.lean
theorem UniformEMC.EMC_all_n : \(\exists\) r\(\sb{0}\) : \(\mathbb{N}\), \(\forall\) r \(\ge\) r\(\sb{0}\), \(\forall\) n, \(\forall\) F : Finset (Finset (Fin n)),
    (\(\forall\) S \(\in\) F, S.card = r) \(\to\)
    (\(\neg\) \(\exists\) X \(\in\) F, \(\exists\) Y \(\in\) F, \(\exists\) Z \(\in\) F, X \(\ne\) Y \(\wedge\) X \(\ne\) Z \(\wedge\) Y \(\ne\) Z \(\wedge\)
          Disjoint X Y \(\wedge\) Disjoint X Z \(\wedge\) Disjoint Y Z) \(\to\)
    F.card \(\le\) max ((3 * r - 1).choose r) (n.choose r - (n - 2).choose r)

-- lean_p_biased/BiasedMeasure.lean and Main.lean (namespace FullEMC; variable \{m : \(\mathbb{N}\)\})
noncomputable def muP \{m : \(\mathbb{N}\)\} (p : \(\mathbb{R}\)) (A : Finset (Finset (Fin m))) : \(\mathbb{R}\) :=
  \(\sum\) S \(\in\) A, p ^ #S * (1 - p) ^ (m - #S)

def NoThreeDisjoint (A : Finset (Finset (Fin m))) : Prop :=
  \(\neg\) \(\exists\) X \(\in\) A, \(\exists\) Y \(\in\) A, \(\exists\) Z \(\in\) A, X \(\ne\) Y \(\wedge\) X \(\ne\) Z \(\wedge\) Y \(\ne\) Z \(\wedge\) Disjoint X Y \(\wedge\) Disjoint X Z \(\wedge\) Disjoint Y Z

def starOn (u v : Fin m) : Finset (Finset (Fin m)) := univ.filter fun S => u \(\in\) S \(\vee\) v \(\in\) S

theorem emc_p_le_third : \(\forall\) (m : \(\mathbb{N}\)) (A : Finset (Finset (Fin m))), \(\emptyset\) \(\notin\) A \(\to\) NoThreeDisjoint A \(\to\)
    \(\forall\) p \(\in\) Set.Ioc (0 : \(\mathbb{R}\)) (1 / 3), muP p A \(\le\) 1 - (1 - p) ^ 2

theorem emc_eq_iff \{A : Finset (Finset (Fin m))\} (h0 : \(\emptyset\) \(\notin\) A) (h : NoThreeDisjoint A) \{p : \(\mathbb{R}\)\}
    (hp : p \(\in\) Set.Ioc (0 : \(\mathbb{R}\)) (1 / 3)) :
    muP p A = 1 - (1 - p) ^ 2 \(\leftrightarrow\) \(\exists\) u v : Fin m, u \(\ne\) v \(\wedge\) A = starOn u v

-- lean_p_biased/Corollaries.lean
noncomputable def piP (p t : \(\mathbb{R}\)) : \(\mathbb{R}\) :=
  sSup \{q | \(\exists\) (n : \(\mathbb{N}\)) (c : Fin n \(\to\) \(\mathbb{R}\)), (\(\forall\) i, 0 \(\le\) c i) \(\wedge\) \(\sum\) i, c i = 1 \(\wedge\)
    q = muP p (univ.filter fun S : Finset (Fin n) => t \(\le\) \(\sum\) i \(\in\) S, c i)\}

theorem csoka \{p : \(\mathbb{R}\)\} (hp : p \(\in\) Set.Ioc (0 : \(\mathbb{R}\)) (1 / 3)) \{t : \(\mathbb{R}\)\} (ht : t \(\in\) Set.Ioc (1 / 3 : \(\mathbb{R}\)) (1 / 2)) :
    piP p t = 1 - (1 - p) ^ 2 \(\wedge\)
      muP p (univ.filter fun S : Finset (Fin 2) => t \(\le\) \(\sum\) i \(\in\) S, (![1 / 2, 1 / 2] : Fin 2 \(\to\) \(\mathbb{R}\)) i)
        = 1 - (1 - p) ^ 2

theorem csoka_eq_iff \{p : \(\mathbb{R}\)\} (hp : p \(\in\) Set.Ioc (0 : \(\mathbb{R}\)) (1 / 3)) \{t : \(\mathbb{R}\)\} (ht : 1 / 3 < t) \{n : \(\mathbb{N}\)\}
    \{c : Fin n \(\to\) \(\mathbb{R}\)\} (hc : \(\forall\) i, 0 \(\le\) c i) (hsum : \(\sum\) i, c i = 1) :
    muP p (univ.filter fun S : Finset (Fin n) => t \(\le\) \(\sum\) i \(\in\) S, c i) = 1 - (1 - p) ^ 2 \(\leftrightarrow\)
      \(\exists\) u v : Fin n, u \(\ne\) v \(\wedge\) t \(\le\) c u \(\wedge\) t \(\le\) c v

theorem csoka_countable (\(\mu\) : Measure \(\Omega\)) [IsProbabilityMeasure \(\mu\)] \{p : \(\mathbb{R}\)\}
    (hp : p \(\in\) Set.Ioc (0 : \(\mathbb{R}\)) (1 / 3)) \{\(\xi\) : \(\mathbb{N}\) \(\to\) \(\Omega\) \(\to\) \(\mathbb{R}\)\} (hm : \(\forall\) i, Measurable (\(\xi\) i))
    (hind : iIndepFun \(\xi\) \(\mu\)) (h1 : \(\forall\) i, \(\mu\).real \{\(\omega\) | \(\xi\) i \(\omega\) = 1\} = p)
    (h0 : \(\forall\) i, \(\mu\).real \{\(\omega\) | \(\xi\) i \(\omega\) = 0\} = 1 - p) \{t : \(\mathbb{R}\)\} (ht : 1 / 3 < t)
    \{c : \(\mathbb{N}\) \(\to\) \(\mathbb{R}\)\} (hc : \(\forall\) i, 0 \(\le\) c i) (hsum : HasSum c 1) :
    \(\mu\).real \{\(\omega\) | t \(\le\) \(\sum\)' i, c i * \(\xi\) i \(\omega\)\} \(\le\) 1 - (1 - p) ^ 2

def IsFracMatching (A : Finset (Finset \(\iota\))) (y : Finset \(\iota\) \(\to\) \(\mathbb{R}\)) : Prop :=
  (\(\forall\) S \(\in\) A, 0 \(\le\) y S) \(\wedge\) \(\forall\) i, \(\sum\) S \(\in\) A with i \(\in\) S, y S \(\le\) 1

noncomputable def nuStar (A : Finset (Finset \(\iota\))) : \(\mathbb{R}\sb{\ge0}^{\infty}\) :=
  \(\bigsqcup\) (y : Finset \(\iota\) \(\to\) \(\mathbb{R}\)) (_ : IsFracMatching A y), ENNReal.ofReal (\(\sum\) S \(\in\) A, y S)

theorem fractional_emc \{p : \(\mathbb{R}\)\} (hp : p \(\in\) Set.Ioc (0 : \(\mathbb{R}\)) (1 / 3)) (A : Finset (Finset (Fin m)))
    (h\(\nu\) : nuStar A < 3) : muP p A \(\le\) 1 - (1 - p) ^ 2
\end{alltt}

The formalisation contains no \texttt{sorry} and no \texttt{native\_decide}, and the main theorems depend only on the three standard axioms
\texttt{propext}, \texttt{Classical.choice} and \texttt{Quot.sound}. The large finite computations (the Bernstein checks and the integer inequalities of the Facts) are carried out by the kernel with
\texttt{decide +kernel}, by programs on lists of integers whose soundness (Bernstein's criterion and the polynomial arithmetic) is proved in Lean; the
remaining evaluations and identities, such as $G(0) = 5/9$ and~\eqref{eq:plaindiag}, are proved with \texttt{norm\_num} and \texttt{ring}. The
compiled declarations were replayed with Lean's \texttt{leanchecker} and checked by the independent kernel \texttt{nanoda}.

Table~\ref{tab:lean} relates the results of the paper to the formal statements (namespaces \texttt{FullEMC} for the first package and \texttt{UniformEMC}
for the second).

\begin{table}[htbp]
\centering
\scriptsize
\begin{tabular}{@{}>{\raggedright\arraybackslash}p{0.4\textwidth}>{\raggedright\arraybackslash}p{0.56\textwidth}@{}}
\toprule
Paper & Lean \\
\midrule
Lemma~\ref{lem:shift} & \texttt{shift\_preserves\_muP}, \texttt{shift\_preserves\_nu}, \texttt{card\_shift}, \texttt{weight\_shift\_lt} \\
Lemma~\ref{lem:dominate} & \texttt{SI.dominate} \\
Lemma~\ref{lem:chain} & \texttt{shifted\_chain}, \texttt{state\_chain}, \texttt{SI.middle} \\
Theorem~\ref{thm:potential} & \texttt{lemma1} (families), \texttt{lemma1\_fun} (functions) \\
Fact~\ref{fact:G}, Lemma~\ref{lem:root} & \texttt{gd\_pos}, \texttt{runG}, \texttt{root} \\
Theorem~\ref{thm:K} & \texttt{closure} (both packages) \\
Lemma~\ref{lem:onestep}, Fact~\ref{fact:seg} & \texttt{slot\_of\_children}, \texttt{runD}, \texttt{plain\_of\_bd} \\
Lemma~\ref{lem:lammono} & \texttt{lam\_mono} \\
Lemma~\ref{lem:slotsmall}, Fact~\ref{fact:small}, Proposition~\ref{prop:small} & \texttt{slot\_small}, \texttt{small\_step}, \texttt{slot\_step\_small} \\
Facts~\ref{fact:cells}, \ref{fact:sums}, Proposition~\ref{prop:large} & \texttt{cell\_sound}, \texttt{F3\_le}, \texttt{Fm\_le}, \texttt{table\_step} \\
Proposition~\ref{prop:third}, Fact~\ref{fact:diag}, Lemma~\ref{lem:diag} & \texttt{shifted\_third}, \texttt{crossDep\_third}, \texttt{runEq}, \texttt{chkEq\_sound}, \texttt{plain\_diag}, \texttt{diag} \\
Proposition~\ref{prop:shiftedeq}, Theorem~\ref{thm:third-eq} & \texttt{shifted\_eq}, \texttt{emc\_third\_eq\_iff} \\
Inequality~\eqref{eq:BT}, Theorem~\ref{thm:M} & \texttt{bollobas\_thomason}, \texttt{emc\_p\_le\_third}, \texttt{emc\_eq\_iff} \\
Corollaries~\ref{cor:csoka}, \ref{cor:frac} & \texttt{csoka}, \texttt{csoka\_eq\_iff}, \texttt{csoka\_countable}, \texttt{fractional\_emc} \\
Proposition~\ref{prop:stab}, Corollary~\ref{cor:stab} & \texttt{stability\_S'}, \texttt{stability\_cor} \\
Lemmas~\ref{lem:Ybounds}, \ref{lem:rootbounds} & \texttt{Y\_ge\_top}, \texttt{Y\_ge\_bot}, \texttt{root\_kind} \\
Fact~\ref{fact:stab} & \texttt{gdd\_nonpos}, \texttt{runConc}, \texttt{tip}, \texttt{runTip}, \texttt{runRoot}, \texttt{chkRt\_sound} \\
Lemmas~\ref{lem:mgf}, \ref{lem:contract}, Corollary~\ref{cor:segtail} & \texttt{slice\_mgf}, \texttt{slice\_contract}, \texttt{Av\_tail} \\
Lemma~\ref{lem:level1} & \texttt{level\_one} \\
Lemma~\ref{lem:nearstar} & \texttt{near\_star\_lemma}, \texttt{card\_bookkeeping} \\
Lemmas~\ref{lem:KK}, \ref{lem:tails}, \ref{lem:KKmeasure} & \texttt{co\_le\_choose}, \texttt{tail\_A}, \texttt{tail\_B}, \texttt{tail\_C}, \texttt{measure\_upC} \\
Proposition~\ref{prop:U1shifted}, Lemma~\ref{lem:pullback} & \texttt{shifted\_star}, \texttt{star\_of\_shift} \\
Theorem~\ref{thm:U1} & \texttt{emc\_uniform\_10sqrt}, \texttt{emc\_uniform\_10sqrt\_eq\_iff}, \texttt{U1}; case $r = 1$: \texttt{emc\_one}, \texttt{U1\_all} \\
Fact~\ref{fact:Gend} & \texttt{ed\_ge}, \texttt{runGh}, \texttt{rho\_bound}, \texttt{runR} \\
Proposition~\ref{prop:E} & \texttt{E0}, \texttt{E2\_margin}, \texttt{E3}, \texttt{E3'} \\
Lemmas~\ref{lem:weights}, \ref{lem:onestep-slice}, \ref{lem:sliceend} & \texttt{weights}, \texttt{slice\_step}, \texttt{slice\_core}, \texttt{slice\_end} \\
Lemmas~\ref{lem:Exshift}, \ref{lem:AvEx} & \texttt{Ex\_step}, \texttt{Ex\_shift}, \texttt{Av\_le\_Ex} \\
Lemma~\ref{lem:blind} & \texttt{bl\_trade}, \texttt{le\_bl\_of\_more}, \texttt{bl\_shift}, \texttt{SI\_gB}, \texttt{dB\_le\_gB} \\
Proposition~\ref{prop:core} & \texttt{front\_dep}, \texttt{hdep\_lo}, \texttt{core\_large} \\
Proposition~\ref{prop:U2shifted}, Theorem~\ref{thm:U2} & \texttt{shifted\_star\_large}, \texttt{emc\_large\_r}, \texttt{emc\_large\_r\_eq\_iff}, \texttt{U2} \\
Corollary~\ref{cor:EMC2} and the comparisons in Section~\ref{sec:intro} & \texttt{emc\_diagonal}, \texttt{star\_lt\_clique}, \texttt{clique\_lt\_star}, \texttt{EMC\_all\_n} \\
Remark after Lemma~\ref{lem:sliceend} ($c = 0$) & \texttt{slice\_end\_fails\_c\_zero} \\
Section~\ref{sec:remarks}: reduction to $n = 3r+1$ & \texttt{EMC2}, \texttt{split\_last}, \texttt{emc2\_step}, \texttt{emc2\_of\_diagonal} \\
Section~\ref{sec:remarks}: Cs\'oka's problem at $(0.38, 0.4)$ & \texttt{csoka\_near\_diagonal} \\
\bottomrule
\end{tabular}
\caption{Results of the paper and the corresponding Lean declarations.}
\label{tab:lean}
\end{table}

The hypotheses of the formal lemmas agree with those of the paper up to inessential strengthenings (for example, \texttt{co\_le\_choose}
assumes $M < n$, and \texttt{slice\_core} assumes $N_0 \ge 4$, which \texttt{slice\_end} provides). The package \texttt{lean\_uniform} also contains a file \texttt{EndLemma.lean} with a version of the end lemma on the cube; it is imported by \texttt{LargeR.lean}, but none of its declarations is used in the
proofs of the theorems of this paper. The formal proofs follow the structure of the arguments of this paper, but in a number of places they use a different elementary argument for the
same statement: an induction on the ground set for Lemma~\ref{lem:mgf}; a direct moment computation for the Chernoff bound in
Lemma~\ref{lem:tails}; differently organised case distinctions in Lemma~\ref{lem:pullback}, Proposition~\ref{prop:large} and
Lemma~\ref{lem:Exshift}; an induction on the weight of the family in Theorem~\ref{thm:third-eq}; linear arithmetic on the polytope of each kind,
instead of an enumeration of its vertices, in Lemmas~\ref{lem:onestep} and~\ref{lem:rootbounds}; an algebraic factorisation instead of the
derivative argument in Lemma~\ref{lem:lammono}; the colex form of the Kruskal--Katona theorem from Mathlib, instead of Lov\'asz's form, in
Lemma~\ref{lem:KK}; a version of Lemma~\ref{lem:level1} that keeps the parameter of the moment generating function free, which is optimised where
the lemma is applied; and, for families, a base case of Theorem~\ref{thm:potential} on the empty ground set phrased via
the empty family. The vertex enumerations are reproduced by the ancillary script \texttt{check\_onestep.py}.

\section*{Statements and declarations}

\emph{Use of AI tools.} The research leading to this paper was carried out with substantial use of AI systems (our internal kogaion harness
running on Opus 5.5 and Fable 5.2 (Anthropic) and Gemini 4 Neon (Google)) under the direction of the author. They were used to search for the numerical certificates, to develop and check proofs, to
write the Lean formalisation and the scripts in the ancillary files, and in drafting the text. Theorems~\ref{thm:U1}, \ref{thm:U2} and~\ref{thm:M}, Corollaries~\ref{cor:EMC2}, \ref{cor:csoka} and~\ref{cor:frac}, the lemmas and
propositions on which their proofs rely, the remark after the Slice End Lemma, and the reduction and the counterexample in
Section~\ref{sec:remarks}, have been verified in the Lean~4 proof assistant as described in Appendix~\ref{app:lean} (the effectivity of $r_0$ and a
few side remarks are not formalised; see Section~\ref{sec:intro}); the correctness of these results therefore does not
depend on trusting AI-generated proofs, provided that the formal statements, listed in Appendix~\ref{app:lean}, are checked to express the
theorems, and given the soundness of the Lean kernel and of Mathlib. The author takes full responsibility for the content of the paper.

\emph{Data and code availability.} The Lean~4 formalisation is available at \url{https://github.com/bence-muk/emc-three-disjoint}. The certificate
data, the scripts \texttt{check\_onestep.py} and \texttt{make\_tables.py}, and a copy of the formalisation are provided as ancillary files of this
submission.

\end{document}